\documentclass{article}

\usepackage[english]{babel}

\usepackage[letterpaper,top=2cm,bottom=2cm,left=3cm,right=3cm,marginparwidth=1.75cm]{geometry}

\usepackage{amsmath}
\usepackage{amsthm}
\usepackage{amssymb}
\usepackage{graphicx}
\usepackage{algorithm}
\usepackage{algpseudocode}
\usepackage{enumitem}
\usepackage{caption}
\usepackage{subcaption}

\usepackage{booktabs}
\usepackage{multirow}
\usepackage{siunitx}
\usepackage{comment}
\usepackage[normalem]{ulem}

\usepackage[colorlinks=true, allcolors=blue]{hyperref}

\newtheorem{assumption}{Assumption}[section]
\newtheorem{theorem}{Theorem}[section]
\newtheorem{lemma}{Lemma}[section]
\newtheorem{rmk}{Remark}[section]
\newtheorem{cor}{Corollary}[section]
\newtheorem{prop}{Proposition}[section]

\newcommand{\rd}{\mathrm{d}}
\newcommand{\mR}{\mathbb{R}}

\newcommand{\ip}[2]{{\langle #1, \, #2 \rangle}}

\title{Strongly Monotone Polygonal Euler Schemes: Asymptotic and MLMC Analysis }

\author{Dong-Young Lim\footnote{Department of Industrial Engineering, Artificial Intelligence Graduate School, UNIST, Ulsan, South Korea}, 
Danqi Zhuang\footnote{Department of Mathematics and Statistics, University of Strathclyde, Glasgow, UK},
Sotirios Sabanis\footnote{School of Mathematics, University of Edinburgh, Peter Guthrie Tait Road, Edinburgh, EH9 3FD, UK}, Tim Johnston\footnote{CEREMADE, Universit\'e Paris Dauphine-PSL, Paris, France}, Yue Wu\footnote{Corresponding Author; Department of Mathematics and Statistics, University of Strathclyde, Glasgow, UK; yue.wu@strath.ac.uk}}

\begin{document}
\maketitle

\begin{abstract}
We investigate the asymptotic behavior of strongly monotone polygonal (tamed) Euler schemes (pEuler), a class of explicit numerical methods for stochastic differential equations (SDEs) whose drift coefficients satisfy strong monotonicity and local Lipschitz conditions with polynomial growth. Unlike standard taming techniques, the pEuler scheme preserves the monotonicity structure of the drift while controlling its superlinear growth.

We establish temporal-uniform moment bounds and prove strong convergence of the pEuler scheme to the solution of the underlying ergodic SDE uniformly over an infinite time horizon. The estimates yield order $1/2$ under a sufficient initial-moment condition. Under additional regularity and moment assumptions, an improved rate is obtained. As a consequence, the numerical laws approximate the invariant measure of the SDE in the $2$-Wasserstein distance.

We then develop a multilevel Monte Carlo (MLMC) estimator, based on the pEuler scheme, for computing expectations with respect to the invariant measure. The construction employs level- dependent terminal times and a shifted fine–coarse coupling tailored to the infinite-horizon setting. We explain an obstruction to direct coupling and establish variance and complexity bounds for locally Lipschitz test functions with polynomial growth.

Numerical experiments compare pEuler-based and tamed-adaptive Euler-based estimators for globally Lipschitz and polynomial-growth test functions.
\end{abstract}

\section{Introduction}
 We consider $\mathbb{R}^d$-valued ergodic SDEs driven by additive noise:
  \begin{align}\label{eqn:SDEspecial}
     \mathrm{d} X(t)=b(X(t))\,\mathrm{d} t+\sigma\,\mathrm{d}W_t, \quad X(0)=\eta\in L^{p_0}(\Omega, \mathbb{R}^d), t\in (0,\infty),
 \end{align}
where $\sigma \in \mathbb{R} \backslash\{0\}$, $p_0\geq 2$, and $W$ is a standard $d$-dimensional Wiener process on a filtered probability space $(\Omega, \mathcal{F}, (\mathcal{F}_t)_{t\geq0},\mathbb{P})$ satisfying the usual conditions. The initial value $\eta$ is $\mathcal{F}_0$-measurable.
The drift $b:\mathbb{R}^d \to \mathbb{R}^d$ satisfies strong monotonicity: for some $L>0$,
\begin{equation}\label{eqn:strongmonotone0}
     \ip{b(x)-b(y)}{x-y}\leq -L |x-y|^2, \qquad x,y \in \mathbb{R}^d.
 \end{equation}
Additionally, $b$ satisfies a local Lipschitz continuity condition with a polynomial growth: for some $H>0$ and $q>1$,
 \begin{equation}
     |b(x)-b(y)|\leq H(|x|^{q-1} +|y|^{q-1} + 1)|x-y|, \qquad x,y \in \mathbb{R}^d.
 \end{equation}
This class includes overdamped Langevin dynamics when $b(x)=-\nabla U(x)$, where $U$ is strongly convex. In the case
the invariant density is proportional to $\exp\left(-\frac{2}{\sigma^2}U(x)\right)$ \cite{chiang:87}. In general, closed-form solutions for SDE \eqref{eqn:SDEspecial} and their invariant measures are unavailable. Consequently, our focus lies in employing efficient numerical methods to simulate the long-term dynamics of such SDEs. To be more specific, we consider in this paper a novel and explicit numerical method, called strongly monotonic polygonal tamed Euler scheme (pEuler) \cite{johnston2021strongly2}, with its multilevel Monte Carlo (MLMC) estimator and investigate two different computational challenges for SDEs with monotone coefficients: 
 \begin{enumerate}
     \item[(1)] approximation of the associated invariant measure and
     \item[(2)] efficient computation of expectations with respect to the given invariant measure.
 \end{enumerate}

When the drift coefficient $b$ satisfies a global monotonicity condition as in \eqref{eqn:strongmonotone0} and grows super-linearly, it is well-known that explicit numerical discretizations such as the Euler-Maruyama may diverge in $L^p$, $p\geq 2$,  as the stepsize tends to zero, even on a finite time interval \cite{hutz:11, roberts:96}. Implicit methods are commonly used to handle such equations \cite{higham2002strong, mattingly2002ergodicity}. However, when the dimension $d$ is large, such as in the case of large-scale interacting particle systems and high-dimensional optimization problems, the computational cost of implicit methods becomes prohibitively high, as they require solving a nonlinear problem at each iteration. To address this issue, special forward methods have been developed, including the tamed Euler scheme \cite{hutzenthaler2015numerical, hutzenthaler2012strong, sabanis2013, Sabanis2016} and its variants \cite{lovas2020taming, lim2024non, lim2024polygonal, lim2025langevin}, for optimizing deep learning models. It turns out that these forward methods achieve reasonable convergence over finite time horizon. However, the tamed method, which involves curbing the growth of the coefficients as a function of stepsize, fails to preserve the strong monotonicity of the coefficients. This has arisen as an issue particularly discussed in \cite{gyongy2016convergence}, where the lack of a strongly monotonic tamed scheme forces strong conditions on the setting, and further limits its ability to approach the solution of the SDE in the long run. Thus, for an infinite-time-horizon approximation problem, such as simulating the invariant measure of a monotone SDE, we extend the pEuler scheme developed in \cite{johnston2021strongly2}. This explicit method preserves the monotonicity of its drift coefficient and controls its growth to prevent the numerical solution from exploding. The pEuler method is developed based on Euler-Krylov polygonal approximations for SDEs with strongly monotone coefficients, which have been extensively studied, see for example \cite{Krylov:85} and \cite{Krylov:90}. The scheme used in this paper separates the drift $b$ into two parts: one preserves the magnitude of the drift within a ball of a suitable radius, and the other replaces the drift in the remaining space with a linear function, whose coefficient depends on the stepsize. This approach introduces a new drift that grows at most linearly and effectively controls the numerical solution for each given stepsize.

Although \cite{johnston2021strongly2} analyses the pEuler method as an explicit approximation to nonlinear SDEs over finite time horizons, its performance in simulating long-time behavior of ergodic SDEs has not yet been explored. To this end, we proceed as follows: the uniform boundedness of moments of pEuler is established in Section \ref{sec:strongweak}, followed by strong convergence estimates of pEuler to the true solution of the associated ergodic SDE \eqref{eqn:SDEspecial} with an explicit order. As a consequence, convergence estimate of pEuler to the invariant measure of \eqref{eqn:SDEspecial} can be obtained in $2$-Wasserstein distance. Under stronger regularity and sufficient initial-moment integrability, the improved estimate yields strong order one, matching the classical Milstein order for additive noise.

The application of the MLMC approach under the pEuler method is also examined for the calculation of
expected functionals of the invariant measure $\pi$ of \eqref{eqn:SDEspecial}. It is well-known that the standard Monte Carlo method is a popular and easy-to-implement approach for approximating expectations arising from stochastic simulation. However, the corresponding computational cost can be high, particularly when it requires heavy computational effort to generate individual stochastic samples. The recently-developed MLMC method \cite{giles2008, heinrich2001multilevel} is shown to greatly ease the computational burden by performing most simulations with low accuracy at a correspondingly low cost (large stepsize), with relatively few simulations being performed at high accuracy and a high cost (small stepsize). To be more precise, a MLMC estimator is usually formed as a sum of MC estimators of different accuracy levels (characterized by a sequence of decreasing stepsizes), each consisting of simulations at consecutive stepsizes except for the level of the lowest accuracy. Despite their great applicability and efficiency, most existing MLMC methods have focused on SDEs over finite time intervals, see for example, \cite{giles2008,  anderson:16,  martin:18,  kahale:20, he:22, Guo02092018} and references therein. More recently, MLMC estimates for expectations with respect to invariant measures of Langevin dynamics have been investigated in \cite{giles2020multi}, encompassing inaccurate drift as a special case. Subsequently, an alternative formulation of MLMC for the invariant distribution of Markovian-switching Levy-driven SDEs has been proposed in \cite{nguyen2024multi}. In this paper, we focus on approximating expected functionals of the invariant measure of SDEs whose drift satisfies a strong monotonicity condition. 
To this end, we build a pEuler-based MLMC framework for invariant-measure approximation. While \cite{giles2020multi} develops a long-time MLMC methodology for globally Lipschitz observables, our framework combines the monotonicity-preserving pEuler scheme with a shifted fine--coarse coupling, explains why the natural direct coupling fails in the invariant-measure setting, and extends the complexity analysis to locally Lipschitz observables with polynomial growth.

\subsection{Comparison to related work and our contributions}

This subsection provides a comprehensive comparison with closely related works, including \cite{johnston2021strongly2, giles2008, giles2020multi, nguyen2024multi}, and highlights the novel contributions of our study. In \cite{johnston2021strongly2}, the authors introduced the pEuler method for approximating SDEs with superlinear coefficients. This method, based on a polygonal Euler scheme, primarily offers a key advantage of preserving strong monotonicity of drift coefficients, which has not been attained by other taming methods. However, its analysis has been limited to SDEs over finite time horizons, leaving its extension over infinite time horizons unexplored in the literature. Our work significantly extends the pEuler method into two key directions. Firstly, we prove that the numerical solutions obtained by the pEuler converge to the true solutions of SDEs when an infinite time horizon is considered, as stated in Theorems~\ref{thm:convergencerate} and~\ref{thm:convergenceratestronger}. Secondly, we incorporate the MLMC method to efficiently compute expectations of interest with respect to the invariant measure of the associated SDE.

The MLMC approach, as introduced in \cite{giles2008}, can reduce the computational complexity associated with estimating expected values of functionals of solutions of SDEs over finite intervals. Despite this progress, it is not directly applicable to approximating expected values with respect to invariant measures, which are crucial for various applications, including statistical calibration of SDE models and stochastic optimal control for long time horizons, as discussed in \cite{sirig2023continuous}.

Recently, \cite{giles2020multi} extended the MLMC methodology of
\cite{giles2008} to the approximation of expectations with respect to invariant
measures of ergodic SDEs. Their analysis relies on suitable contracting couplings
and, in the variance estimate for the level differences, on the global Lipschitz
continuity of the test function. Although \cite{giles2020multi} discusses
non-globally Lipschitz drift coefficients through implicit discretisations, the
treatment of locally Lipschitz observables with polynomial growth is not developed
there. In the present work, we build an invariant-measure MLMC estimator based on
the monotonicity-preserving pEuler scheme. We also make explicit, through an
obstruction result, why the direct coupling of consecutive levels is unsuitable
when level-dependent terminal times are used, and then employ a shifted
fine--coarse coupling adapted to this long-time setting. Finally, we extend the
complexity analysis to locally Lipschitz test functions with polynomial growth,
thereby covering non-globally Lipschitz functionals such as moment-type
observables.

A further relevant comparison is with the tamed adaptive Euler--Maruyama (TAEM) based MLMC method proposed in \cite{nguyen2024multi}, which serves as an important benchmark in our numerical study. That work also considers MLMC approximation for invariant-measure-related quantities, but is based on the TAEM discretisation. In contrast, our approach is built on the pEuler scheme, whose main structural advantage is the preservation of strong monotonicity. This property is central to our long-time analysis and underpins the temporal-uniform moment bounds, the strong convergence results on $[0,\infty)$, and the subsequent convergence to the invariant measure established in this paper. Therefore, the distinction between \cite{nguyen2024multi} and the present work is not only algorithmic, but also theoretical, as our framework is developed around a monotonicity-preserving explicit scheme. In addition, the numerical experiments in Section~\ref{sec:exp} illustrate more concretely how the two MLMC settings differ in practice. Unlike the TAEM-based MLMC method with a fixed terminal time, our pEuler-based construction uses increasing level-dependent terminal times together with the shifted coupling mentioned above, leading to faster variance decay in our experiments. Correspondingly, pEuler-MLMC shows lower computational cost than TAEM-MLMC at the more stringent target accuracies in the deterministic drift setting, and the
comparison is reported for globally Lipschitz and polynomial-growth observables; see Section~\ref{sec:exp}.

In summary, our contributions are given and organized as follows:
\begin{itemize}
    \item temporal-uniform boundedness for the high-order moments of the numerical approximation of the pEuler method over $[0,\infty)$ (Theorem \ref{thm:uniformspecial});
    \item order-half strong convergence of the pEuler method to the true solution \eqref{eqn:SDEspecial}, uniformly in $t$ over $[0,\infty)$, under strong monotonicity, local Lipschitz continuity and polynomial growth of the drift, with sufficient initial-moment integrability (Theorem \ref{thm:convergencerate});
    \item improved uniform-in-time strong convergence under the Jacobian condition and sufficient initial moments (Theorem\ref{thm:convergenceratestronger}; full order one requires its exponent $\bar{p} = 2$);
    \item weak convergence estimates of the pEuler method to the invariant measure of \eqref{eqn:SDEspecial} in $2$-Wasserstein distance (Corollary \ref{cor:invariant});
    \item justification of the shifted fine--coarse coupling for the infinite-horizon MLMC estimator, including an obstruction result for the direct coupling and a variance decay estimate for the coupled level differences (Proposition~\ref{prop:direct_coupling_tradeoff} and Lemma~\ref{lem:variance});
    \item algorithm of pEuler-based MLMC estimator for approximating expected functionals of the invariant measure of \eqref{eqn:SDEspecial} (Algorithm \ref{alg:MLMC});
    \item extension of the infinite-horizon pEuler-based MLMC estimator to locally Lipschitz test functions with polynomial growth, together with the corresponding variance and complexity estimates (Lemma~\ref{lem:gpoly_variance} and Corollary~\ref{cor:gpoly_mlmc});
    \item numerical comparisons with TAEM-based MLMC for globally Lipschitz and polynomial-growth observables (Section \ref{sec:exp}).
\end{itemize}

 \section{The set-up}\label{sec;setup}
 Throughout this paper, we shall use $|\cdot|$ for the Euclidean norm and $\langle\cdot,\cdot\rangle$ for the inner product in the Euclidean space. For a random vector $v$, we define $\|v\|:=\sqrt{\mathbb{E}[|v|^2]}$ and $\|v\|_p:=\sqrt[p]{\mathbb{E}[|v|^p]}$. We denote by $\alpha\vee \beta$ the larger number between scalars $\alpha$ and $\beta$, and by $\alpha\wedge \beta$ the smaller one. Further, $\lfloor t \rfloor$ denotes the largest integer which is smaller or equal to $t\in \mR$, and $\lceil t \rceil$ the smallest integer that is larger or equal to $t$. The family of all probability measures on $\mathbb{R}^d$ is denoted by $\mathcal{P} (\mathbb{R}^d)$ and $\mathcal{B}(\mathbb{R}^d)$ denotes the family of all Borel sets in $\mathbb{R}^d$.

 Given a time-homogeneous Markov process $Z:=\{Z(t)\}_{t\geq 0}$ on $(\Omega, \mathcal{F}, \mathbb{P})$, the associated transition probability kernel is given by $\mathbb{P}_t (z,B)$, for any $t>0$, $z\in \mathbb{R}^d$ and $B \in \mathcal{B}(\mathbb R^d)$, characterising the probability of $Z(t)$ reaching region $B$ after time $t$ from initial state $Z(0)=z$. A probability measure $\pi(\cdot) \in \mathcal{P} (\mathbb{R}^d)$ is called an \emph{invariant measure} of $Z$, if
$$ \pi(B) = \int_{\mathbb{R}^d} \mathbb{P}_t (x,B) \pi(\mathrm{d} x)
$$
holds for any $t > 0$ and any $B \in \mathcal{B} (\mathbb{R}^d)$. Finally, the $p$-Wasserstein distance is defined as
\begin{equation*}
W_p(\mu_1,\mu_2)
=
\inf_{\gamma\in\Gamma(\mu_1,\mu_2)}
\left(
\int_{\mathbb R^d\times\mathbb R^d}
|x-y|^p\,\gamma(dx,dy)
\right)^{1/p}.
\end{equation*}
where $\Gamma(\mu_1,\mu_2)$ is the set of probability measures on
$\mathbb{R}^d \times \mathbb{R}^d$ with marginals $\mu_1$ and $\mu_2$.
Here $p \geq 1$ and $\mu_1,\mu_2 \in \mathcal{P}_p(\mathbb{R}^d)$,
the probability measures with finite $p$-th moment. Throughout, $C > 0$ is a generic constant whose value may change.
We next state the assumptions on $b$.

\begin{assumption}\label{ass:strong_monotone}
    There exists a positive constant $L>0$ such that for all $x,y \in \mathbb{R}^d$,
     \begin{equation}\label{eqn:strongmonotone}
     \ip{b(x)-b(y)}{x-y}\leq -L |x-y|^2.
 \end{equation}
\end{assumption}

Next, we state the local Lipschitz continuity assumption, which implies polynomial growth of $b$.

\begin{assumption}\label{ass:polynomial_growth}
There exist  $H>0$ and $q> 1$ such that
 \begin{equation}\label{eqn:polynomialgrowth}
     |b(x)-b(y)|\leq H(|x|^{q-1}+|y|^{q-1}+1)|x-y|,
 \end{equation}    
for all $x,y\in\mR^d$.
\end{assumption}
Finally, we assume a suitable integrability condition on the initial data. 
 \begin{assumption}\label{ass:initial}
It holds that $X(0)\in L^{p_0}(\Omega,\mathbb{R}^d)$ for some $p_0\in \mathbb{N}$ satisfying $2(q+1)< p_0$. 
\end{assumption}

Under Assumptions~\ref{ass:strong_monotone} and
\ref{ass:polynomial_growth}, the SDE~\eqref{eqn:SDEspecial}
admits a unique global strong solution and possesses a unique invariant
measure $\pi$. Moreover, the strong monotonicity condition implies
exponential contraction in the $2$-Wasserstein distance \cite{mattingly2002ergodicity}.

We shall also repeatedly use the temporal-uniform moment bounds of the
exact solution. Indeed, taking $y=0$ in
Assumption~\ref{ass:strong_monotone} and applying Young's inequality
gives
\begin{equation}\label{eqn:exact_dissipativity}
    \langle x,b(x)\rangle
    \leq
    -\frac{L}{2}|x|^2
    +
    \frac{|b(0)|^2}{2L}.
\end{equation}
Since $b$ is locally Lipschitz and the diffusion coefficient is
constant, the Lyapunov estimate in \cite[Section~2]{mattingly2002ergodicity}, applied to $(1+|x|^2)^{r/2}$, yields, for every
$r\in[2,p_0]$,
\begin{equation}\label{eqn:exact_uniform_moment}
    \sup_{t\geq0}
    \mathbb{E}\big[|X(t)|^r\big]
    <\infty.
\end{equation}
The argument therein extends directly from a deterministic initial
condition to $\eta\in L^r(\Omega,\mathbb R^d)$.

To simulate the long-term dynamics of \eqref{eqn:SDEspecial} at a stepsize
$h\in(0,1)$, we introduce
\begin{equation}\label{eqn:f}
  f(x):=b(0)-b(x)-Lx, \qquad x\in\mathbb{R}^d,
\end{equation}
and, for a pre-determined $\alpha\in(0,1/2)$, the cut-off radius
\begin{equation}\label{eqn:sh}
  s_h^\alpha:=\inf\Big\{r>0\ :\ \sup_{|x|=r}|f(x)|\ \geq\ h^{-\alpha}\Big\}
  \ \in\ (0,+\infty],
\end{equation}
with the convention $\inf\emptyset=+\infty$.

Writing $s:=s_h^\alpha$ for brevity, we define
\begin{equation}\label{eqn:thrh}
t_h^\alpha(x) := \begin{cases}
1, & \lvert x\rvert \leq s-1 \\[2pt]
s-\lvert x\rvert, & s-1 < \lvert x \rvert < s\\[2pt]
0, & \lvert x \rvert \geq s
\end{cases}
\qquad\text{and}\qquad
r_h^\alpha(x) := \begin{cases}
0, & \lvert x\rvert \leq s-2\\[2pt]
\lvert x\rvert -s+2, & s-2 < \lvert x\rvert < s-1 \\[2pt]
1, & s-1 \leq \lvert x\rvert
\end{cases}
\end{equation}
together with
\begin{equation}\label{eqn:fn}
  \bar{f}_{h}^{\alpha}(x):= t_h^\alpha(x)f(x) + h^{-\alpha}r_h^\alpha(x)\,x,
  \qquad
  b_h^\alpha(x):=b(0)-Lx-\bar{f}_h^\alpha(x).
\end{equation}
Note that it is easy to verify that $b_h^\alpha(0)=b(0)$ regardless of the choice of $h$, $\alpha$ and $b$.
\begin{rmk}\label{rem:sh}
Since $f(0)=0$ and $f$ is continuous by Assumption~\ref{ass:polynomial_growth},
the map $h\mapsto s_h^\alpha$ is non-increasing in $h$ and satisfies
$s_h^\alpha\uparrow\infty$ as $h\downarrow0$ where $\infty$ is allowed by convention. This covers both bounded and unbounded $f$ at once.
Consequently there exists $\bar{h}=\bar{h}(\alpha,b,L)>0$ such that
$s_h^\alpha>2$ for every $0<h<1\wedge\bar{h}$; an explicit choice is given in
\eqref{eqn:h0}. We restrict attention to such stepsizes throughout. If $f$ is bounded then $s_h^\alpha=+\infty$ for all $h$ small, in
which case we set $t_h^\alpha\equiv1$, $r_h^\alpha\equiv0$ and
$b_h^\alpha\equiv b$, so that no modification of the drift occurs. 
\end{rmk}

\begin{rmk}\label{rem:shlower} One further notes that combining \eqref{eqn:sh} with Assumption~\ref{ass:polynomial_growth} yields the
lower bound
\begin{equation*}
  s_h^\alpha\ \geq\ c\,h^{-\alpha/q}
\end{equation*}
where $c:=(2H+L)^{-1/q}>0$ and is independent of $h$.
To see this, set $0<h<1\wedge\bar{h}$ and suppose $s:=s_h^\alpha<\infty$. Taking $y=0$ in
Assumption~\ref{ass:polynomial_growth} and using $q>1$,
\[
  |b(x)-b(0)|\leq H\big(|x|^{q-1}+1\big)|x|=H|x|^{q}+H|x|,
\]
so that, by the definition \eqref{eqn:f} of $f$,
\[
  |f(x)|\leq|b(x)-b(0)|+L|x|\leq H|x|^{q}+(H+L)|x|
  \leq (2H+L)\,|x|^{q},\qquad |x|\geq1 .
\]
Set $K := 2H + L$ and $\varphi(r) := \sup_{|x|=r} |f(x)|.$
The function $\varphi$ is continuous with $\varphi(0^+) = 0$.
Since $s < \infty$, the definition of $s$ and continuity give
$\varphi(s) \ge h^{-\alpha}$.
As $s > 2$, $h^{-\alpha} \le \varphi(s) \le K s^q.$
Therefore
\begin{equation}
s_h^\alpha \ge c h^{-\alpha/q},
\qquad
c = (2H + L)^{-1/q} > 0,
\end{equation}
where $c$ is independent of $h$.
\end{rmk}
\begin{rmk}
By continuity and compactness, $s_h^\alpha > 2$ if and only if $M_2 := \sup_{|x|\leq 2} |f(x)| < h^{-\alpha}.$ With the convention $0^{-1/\alpha} = +\infty$, this is equivalent to $h < M_2^{-1/\alpha}.$
Since 
\[M_2 \leq H2^q + 2(H+L) \leq (2H+L)2^q,
\]
a sufficient condition, in addition to $h<1$, is
\begin{equation}\label{eqn:h0}
h < \bar{h} := 2^{-q/\alpha}(2H+L)^{-1/\alpha}.
\end{equation}
\end{rmk}

\begin{figure}[hbt!]
    \centering
    \begin{subfigure}{0.7\textwidth}
        \includegraphics[width=\textwidth]{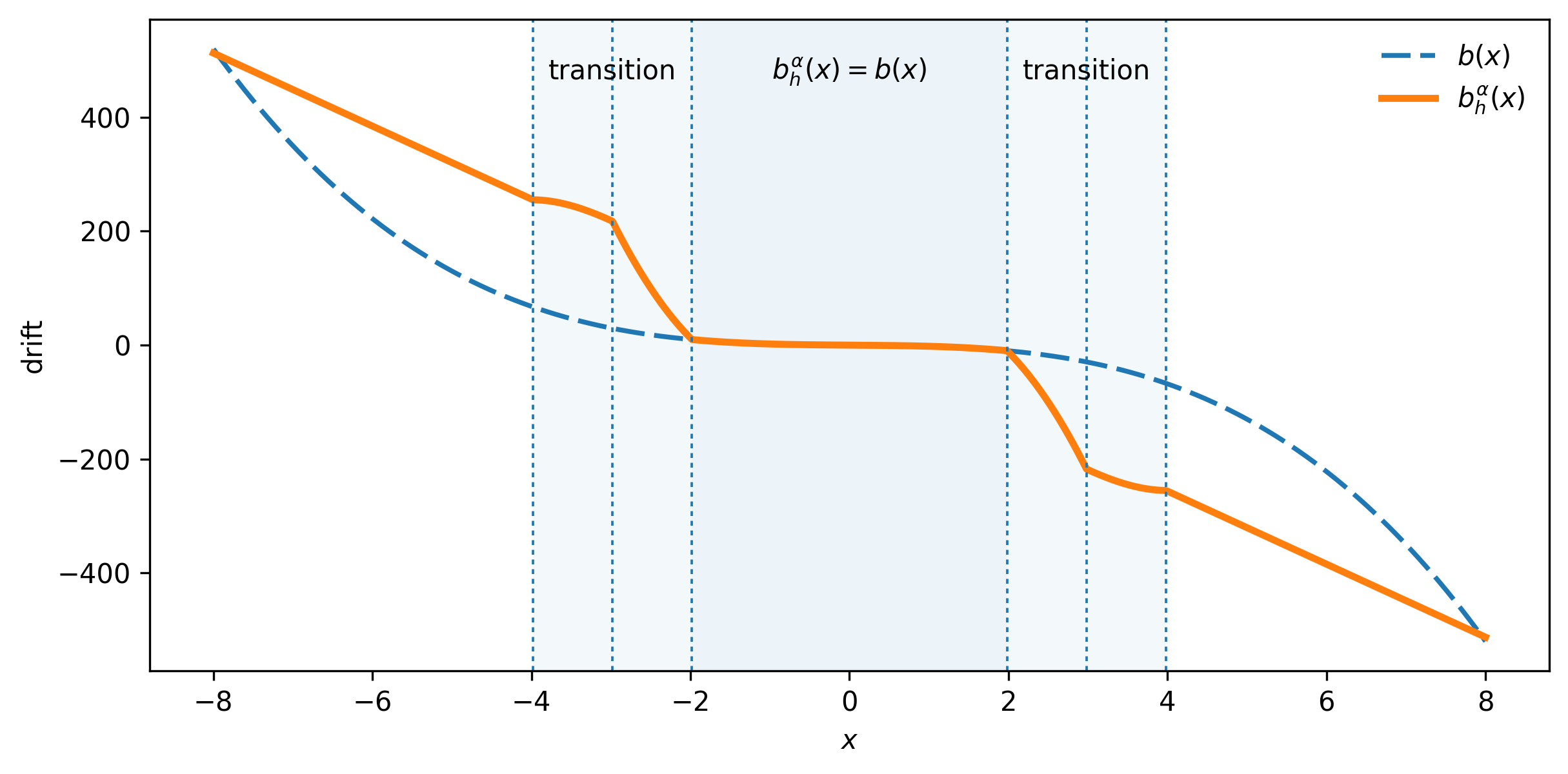}
        \caption{ $b(x)=b_1(x)\quad  (L=1)$ with $\alpha=0.45$.\label{fig:drift1}}
    \end{subfigure}
    \begin{subfigure}{0.47\textwidth}
        \includegraphics[width=\textwidth]{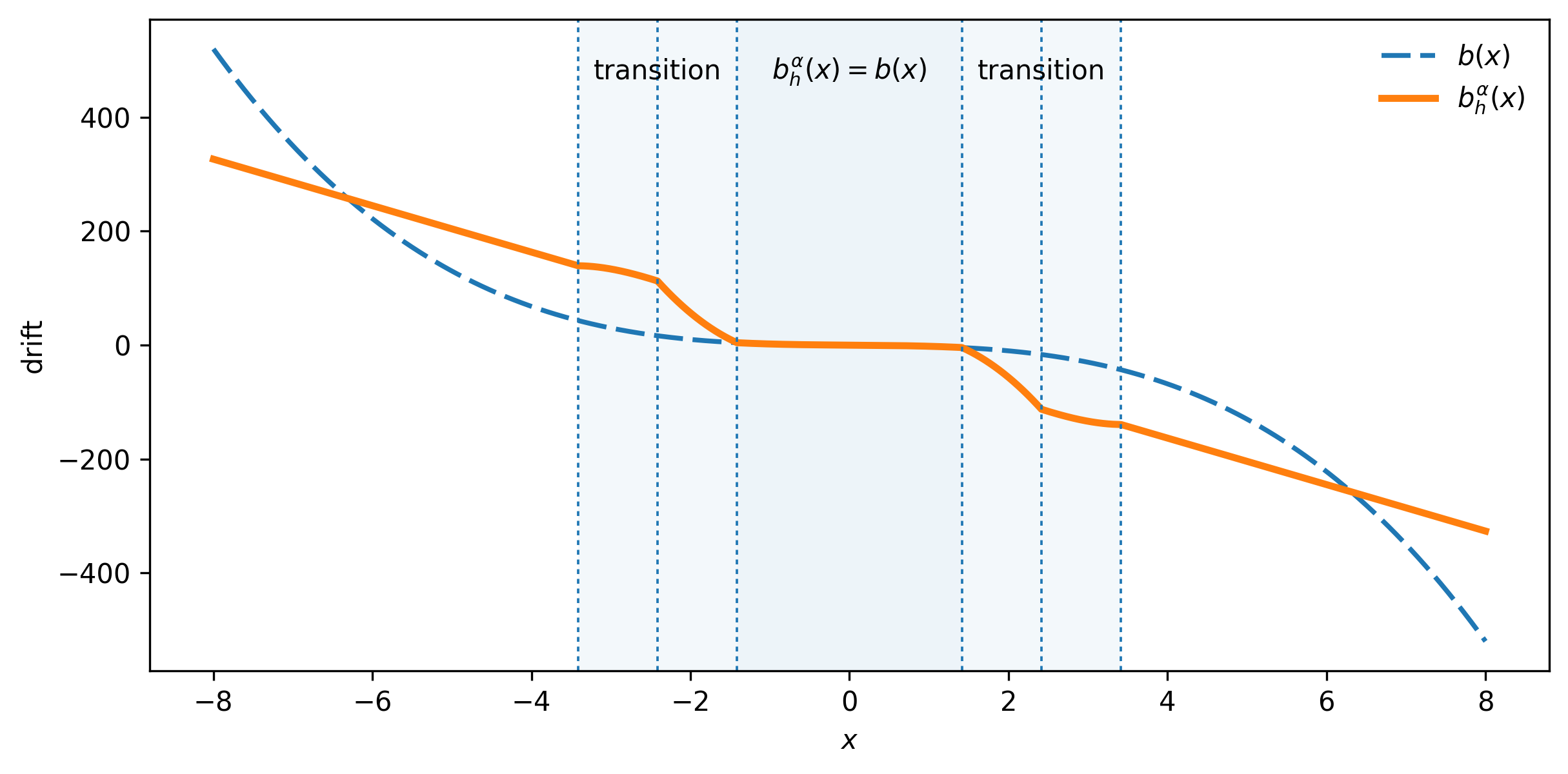}
        \caption{$b(x)=b_1(x)\quad (L=1)$ with $\alpha=0.40$.\label{fig:drift2}}
    \end{subfigure}\hfill
    \begin{subfigure}{0.47\textwidth}
        \includegraphics[width=\textwidth]{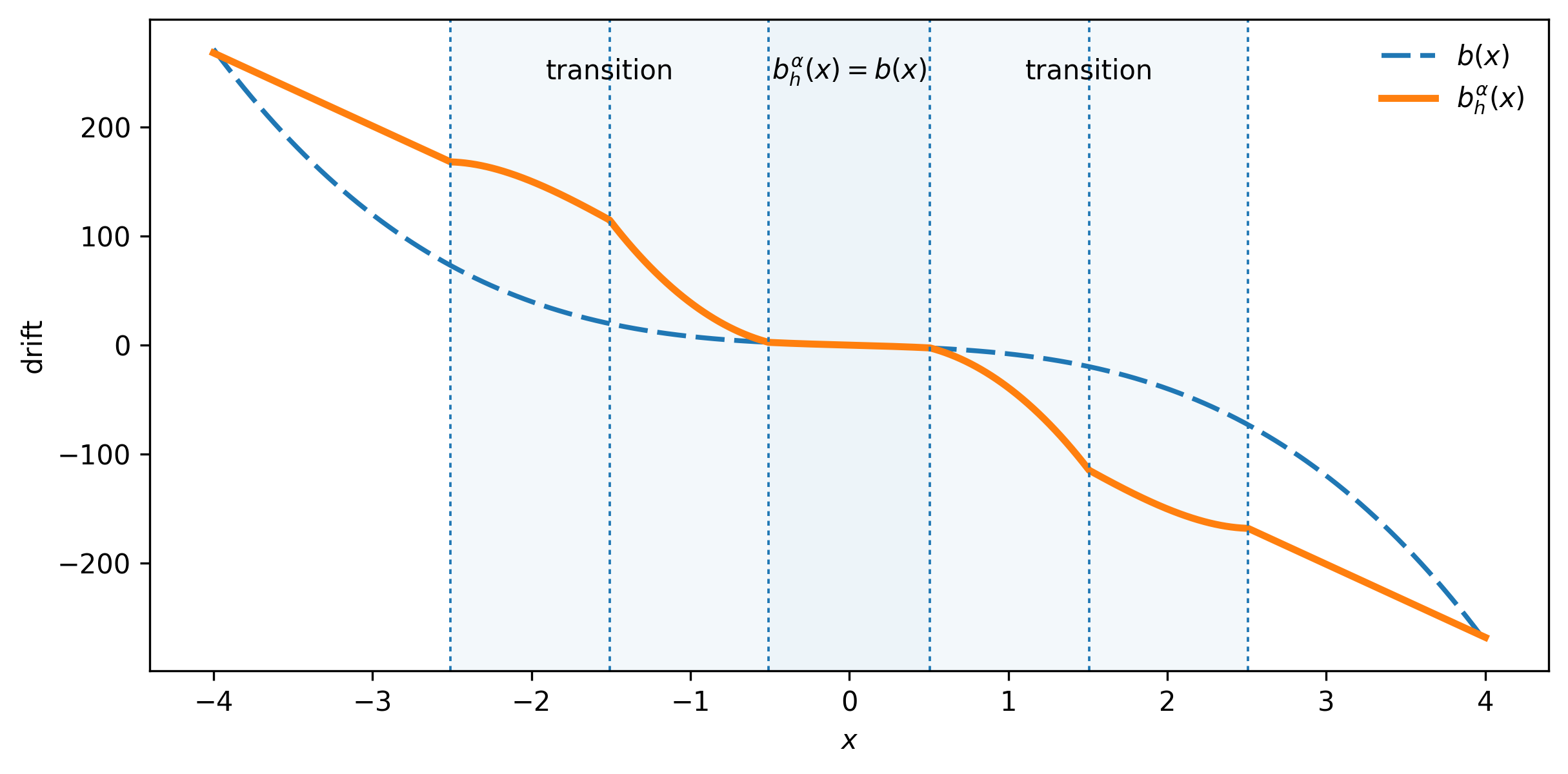}
        \caption{$b(x)=b_2(x)\quad (L=4)$ with $\alpha=0.45$.\label{fig:drift3}}
    \end{subfigure}
\caption{Illustration of $b_h^\alpha(x)$ for $h=0.0001$.
Panel (a) shows the baseline drift $b_1(x)=-x-x^3$ with
$L=1$ and $\alpha=0.45$. In panel (b), the drift is unchanged and
$\alpha$ is reduced to $0.40$, which lowers the threshold
$h^{-\alpha}$ and hence reduces the region where
$b_h^\alpha(x)=b(x)$. In panel (c), the drift is rescaled to
$b_2(x)=4b_1(x)$, with corresponding monotonicity constant $L=4$.
This rescaling also changes the nonlinear remainder from
$f_1(x)=x^3$ to $f_2(x)=4x^3$, so that the cut-off threshold is
reached at a smaller radius. The dotted lines indicate the boundaries
of the regions entering the polygonal modification.}
\label{fig:drift}
\end{figure}

In Figure~\ref{fig:drift}, we illustrate how the cut-off construction
modifies the drift under changes in the exponent $\alpha$ and under a
rescaling of the drift. Panel~\ref{fig:drift1} gives the baseline case
$b_1(x)=-x-x^3$ with $L=1$ and $\alpha=0.45$. Comparing
Figures~\ref{fig:drift1} and~\ref{fig:drift2}, the drift is kept fixed
while $\alpha$ is decreased from $0.45$ to $0.40$. Since $h\in(0,1)$,
this decreases the threshold $h^{-\alpha}$ and hence the cut-off radius
$s_h^\alpha$, resulting in a smaller region on which
$b_h^\alpha(x)=b(x)$.

Figure~\ref{fig:drift3} instead illustrates the effect of rescaling the
drift, with $b_2=4b_1$ and $\alpha=0.45$. In this case the strong
monotonicity constant changes from $L=1$ to $L=4$, but the nonlinear
remainder entering the cut-off construction is also rescaled:
$f_1(x)=x^3$ whereas $f_2(x)=4x^3$. Consequently the fixed threshold
$h^{-\alpha}$ is reached at a smaller radius, and the region where
$b_h^\alpha$ agrees with the original drift becomes narrower. Thus,
Figures~\ref{fig:drift1} and~\ref{fig:drift3} should be interpreted as
a comparison under a rescaling of the whole drift, rather than as
isolating the effect of the monotonicity constant $L$ alone.

Consider the following continuous version of the strongly monotonic polygonal Euler construction of \cite{johnston2021strongly2}, with the linear outer extension in \eqref{eqn:thrh} 
 \begin{align}\label{eqn:polygonalEuler}
     \mathrm{d} X_h(t)=b_{h}^\alpha\big(X_h(\kappa_h(t))\big)\,\mathrm{d} t+\sigma\,\mathrm{d} W_t, \quad X_h(0)=\eta\in L^{p_0}(\Omega, \mathbb{R}^d), \quad t\in (0,\infty),
 \end{align}
 where $\kappa_h(t):=h\lfloor t/h\rfloor$. On the time grid of $(0,\infty)$
 \begin{align}\label{def:grid}
     \Pi^h:=\{t_0=0<t_1<\cdots<t_j<\cdots \} \text{ with\  } t_j=jh,
 \end{align}
the discrete version is as follows
  \begin{align}\label{eqn:discretepolygonal}
     X_h(t_{j+1})=X_h(t_{j})+h b_{h}^\alpha \big(X_h(t_{j})\big)+\sigma\sqrt{h}\xi^h_{j}, \quad X_h(0)=\eta,\quad j\in \mathbb{N},
 \end{align}
where, for each fixed $h$, the variables $\{\xi_j^h\}_{j\geq 0}$ are iid
$N(0,I_d)$. Their marginal distribution does not depend on $h$; variables on
different grids will be coupled through Brownian increments in the MLMC
construction. We introduce the one-step map$\Phi : \mathbb{R}^d \times \mathbb{R}_+ \times \mathbb{R}^d \to \mathbb{R}^d$ by
 \begin{align}\label{eqn:onestep}
     \Phi_{h,\xi^h_j}\big(X_h(t_{j})\big):=\Phi\big(X_h(t_{j}),h,\xi^h_j\big):=X_h(t_{j})+h b_{h}^\alpha\big(X_h(t_{j})\big)+\sigma{\sqrt{h}}\xi^h_{j}.
 \end{align}
 Thus through \eqref{eqn:discretepolygonal} we have constructed a dynamical system through
 \begin{equation}\label{eqn:dynamics}
    X_h(t_{j+1})=\Phi_{h,\xi^h_j}\circ \Phi_{h,\xi^{h}_{j-1}}\cdots\circ \Phi_{h,\xi^{h}_{0}}(\eta). 
 \end{equation}
 The monotonicity argument of \cite{johnston2021strongly2} also applies to
our linear outer extension. Indeed, for $s=s_h^\alpha<\infty$, let
$\widetilde f_h^\alpha$ denote the truncation with the same inner pieces
as in \eqref{eqn:thrh}, but with outer radial factor $s/|x|$ for $|x|\geq s$.
Writing $\Pi_s$ for the Euclidean projection onto the closed ball of radius
$s$ centred at zero, one has
\begin{equation*}
    \bar f_h^\alpha(x)=\widetilde f_h^\alpha(x)
       +h^{-\alpha}\bigl(x-\Pi_s x\bigr).
\end{equation*}
The first term is monotone by that construction, and the added term is
monotone because $x-\Pi_sx$ is the gradient of one half of the squared
distance to the ball. When $s=\infty$, $b_h^\alpha=b$.
Thus $b_h^\alpha$ has the following properties; the second follows from
the first by Young's inequality, and the third follows directly from
\eqref{eqn:fn}:
  \begin{equation}\label{eqn:strongmonotonebn}
     \ip{b_h^\alpha(x)-b_h^\alpha(y)}{x-y}\leq -L |x-y|^2, \qquad x,y \in \mathbb{R}^d,
 \end{equation}
 \begin{align}\label{eqm:bncross}
     \ip{x}{b_{h}^\alpha(x)}\leq -(L-\epsilon/2)|x|^2+\frac{1}{2\epsilon}|b_{h}^\alpha(0)|^2,
 \end{align}
 with $\epsilon \in (0,2L)$ and 
  \begin{align}\label{eqm:bnbounded}
     |b_{h}^\alpha(x)|\leq (|b(0)|+1)h^{-\alpha}+(L+1)h^{-\alpha}|x|.
 \end{align}
 
We shall also use the following bound, with $C$ independent of $h$:
\begin{equation*}
    |b_h^\alpha(x)|\leq C(1+|x|^{q+1}),
    \qquad x\in\mathbb R^d,
    \quad 0<h<1,\quad s_h^\alpha>2.
\end{equation*}
To see this, suppose $s=s_h^\alpha<\infty$. Continuity at the first
threshold in \eqref{eqn:sh} gives
$h^{-\alpha}=\sup_{|z|=s}|f(z)|\leq C(1+s^q)$.
On the modified region $|x|>s-2$, one has $s<|x|+2$, and hence
$h^{-\alpha}\leq C(1+|x|^q)$. Substitution into \eqref{eqn:fn} proves
the bound there. On $|x|\leq s-2$, and also when $s=\infty$, use
$b_h^\alpha(x)=b(x)$ and Assumption~\ref{ass:polynomial_growth}.

\section{Strong and weak convergence estimates on $[0,\infty)$}\label{sec:strongweak}
In this section, we establish uniform-in-time moment and strong-error estimates
for the pEuler approximation of \eqref{eqn:SDEspecial}. Under sufficient initial integrability,
Theorem \ref{thm:convergencerate} yields strong order $1/2$ and approximation of the invariant measure
in $2$-Wasserstein distance. Under Assumption \ref{ass:jacobian_growth} and stronger moment conditions,
Theorem \ref{thm:convergenceratestronger} gives an improved error exponent. The rates depend on $\alpha$, $p_0$
and the polynomial-growth exponent $q$.

We first establish uniform boundedness of the $2p$-th moment for every real
$p \in [1,p_0/2]$.

\begin{theorem}\label{thm:uniformspecial}Let Assumptions~\ref{ass:strong_monotone}, \ref{ass:polynomial_growth} and \ref{ass:initial} hold. Then, there exists $h^*\in \mathbb{R}^+$ satisfying
\begin{equation}\label{eqn:condN}
    h^*= \left(\dfrac{L}{4(L+1)^2}\right)^{\frac{1}{1-2\alpha}}  \wedge \bar{h},
\end{equation}
where $\bar{h}$ is defined in \eqref{eqn:h0}, 
 such that the $2p$-th moment of the numerical solution of the proposed polygonal Euler scheme defined in \eqref{eqn:polygonalEuler} is uniformly bounded,
for any real $p\in [1,p_0/2]$,
\begin{align*}
     \sup_{h\leq h^*}\sup_{t>0}\mathbb{E}[|X_h(t)|^{2p}]<\infty.
 \end{align*}
\end{theorem}
\begin{proof}
We begin by introducing an auxiliary equation for each $h$:
\begin{equation}
    \mathrm{d}Y_h(t)=h  b_{h}^\alpha \big(Y_h(\lfloor t\rfloor)\big)\,\mathrm{dt}+\sigma \sqrt{h}\,\mathrm{d}B^h_t,
\end{equation}
where $B_t^h := W_{ht}/\sqrt{h}$ is a standard Wiener process, with $Y_h(0)=\eta\in L^{p_0}(\Omega, \mathbb{R}^d)$. With this coupling, $Y_h(t)=X_h(ht)$ for every $t\geq0.$ Define
\begin{equation}
    D_j^h(t):=Y_h({j}) + hb_{h}^\alpha\big(Y_h(j)\big)(t-j),
\end{equation}
thus,
\begin{equation*}
Y_h(t)=D_j^h(t)+\sigma\sqrt{h}(B^h(t)-B^h(j)).
\end{equation*}
Then, the uniform in time boundedness of the second moment is derived, for $t\in (j,j+1]$. One observes that
\begin{equation*}
    \mathbb{E}\big[|Y_h(t)|^2 \mid Y_h({j})\big]=|D_j^h(t)|^2+\sigma^2 (t-j)hd.
\end{equation*}

We first establish the following growth estimate. By the definition of
$s_h^\alpha$, one has $|f(x)|<h^{-\alpha}$ when $|x|<s_h^\alpha$,
whereas $t_h^\alpha(x)=0$ when $|x|\geq s_h^\alpha$.
Since $0\leq t_h^\alpha(x),r_h^\alpha(x)\leq1$, this gives
$|t_h^\alpha(x)f(x)|\leq h^{-\alpha}$, also under the convention
for $s_h^\alpha=+\infty$. Thus, for $0<h<1$,
\begin{align*}
    |b_h^\alpha(x)|
    &\leq |b(0)|+h^{-\alpha}+(L+h^{-\alpha})|x|\\
    &\leq (|b(0)|+1)h^{-\alpha}+(L+1)h^{-\alpha}|x|,
\end{align*}
and consequently
\begin{equation*}
    |b_h^\alpha(x)|^2
    \leq 2h^{-2\alpha}
    \big((|b(0)|+1)^2+(L+1)^2|x|^2\big).
\end{equation*}
Keeping the constant term and the coefficient of \(|x|^2\) separate allows us to obtain the stability restriction in \eqref{eqn:condN}.

More specifically, using \eqref{eqm:bncross} and
the preceding squared growth estimate, and recalling that
$\alpha\in(0,1/2)$, it holds that for any $\epsilon>0$
\begin{align}\label{eqn:Djn}
\begin{split}
       |D_j^h(t)|^2&= |Y_h({j})|^2 + 2h(t-j) \big\langle Y_h({j}), b_{h}^\alpha\big(Y_h(j)\big)\big\rangle+h^2(t-j)^2| b_{h}^\alpha\big(Y_h(j)\big)|^2\\
   &\leq  |Y_h({j})|^2 -2h(t-j)(L-\epsilon/2) |Y_h({j})|^2+h(t-j)\epsilon^{-1}|b(0)|^2\\
   &\qquad +2h^2(t-j)^2h^{-2\alpha}\big((|b(0)|+1)^2+(L+1)^2|Y_h(j)|^2\big)\\
   &\leq \big(1-h(t-j)(2L-\epsilon-2(L+1)^2h^{1-2\alpha})\big)|Y_h({j})|^2\\
   &\qquad+h(t-j)\big(\epsilon^{-1}|b(0)|^2+2h^{1-2\alpha}(|b(0)|+1)^2\big).
\end{split}
\end{align}
Choosing $\epsilon=L/2$ and a stepsize $h$ such that
$2(L+1)^2h^{1-2\alpha}\leq L/2$, i.e.,
$h\leq\left(\frac{L}{4(L+1)^2}\right)^{1/(1-2\alpha)}$,
and using $h^{1-2\alpha}\leq1$,
\eqref{eqn:Djn} becomes
\begin{equation}\label{eqn:Djn2}
     |D_j^h(t)|^2\leq \big(1-h(t-j)L\big)|Y_h({j})|^2+h(t-j)C_0.
\end{equation}
Here we set
\begin{equation*}
    C_0:=\frac{2|b(0)|^2}{L}+2(|b(0)|+1)^2,
\end{equation*}
which is independent of $h$. The stability factor in \eqref{eqn:condN}
is strictly smaller than $1\wedge L^{-1}$, so $h\leq h^*$ indeed
implies $0<h<1\wedge L^{-1}$. The cutoff condition also holds at the
endpoint $h=\bar h$ for the specific value in \eqref{eqn:h0}, since
$q>1$ gives
\begin{equation*}
    \sup_{|x|\leq2}|f(x)|
    \leq H2^q+2(H+L)
    <(2H+L)2^q
    =\bar h^{-\alpha}
    \leq h^{-\alpha},\qquad 0<h\leq\bar h.
\end{equation*}
Thus $s_h^\alpha>2$ throughout $0<h\leq h^*$.
Now denote by $\beta_j:= \|Y_h(j)\|^2$, and we achieve $\beta_{j+1}\leq (1-hL)\beta_j+h\big(\sigma^2d+C_0\big)$,
which is equivalent to
\begin{align*}
    \beta_{j+1}-c_\beta\leq \big(1-hL\big)(\beta_{j}-c_\beta),
\end{align*}
where $c_{\beta}=(\sigma^2d+C_0)/L$. As long as the stepsize satisfies $h<L^{-1}$, we have that 
\begin{equation*}
    \|Y_h(j+1)\|^2=\beta_{j+1}\leq \big(1-hL\big)^{j+1}\|Y_h(0)\|^2+c_\beta \big(1-\big(1-hL\big)^{j+1}\big)\leq \|Y_h(0)\|^2+c_\beta,
\end{equation*}
where $\|Y_h(0)\|^2<\infty$ because of $Y_h(0)=\eta\in L^{p_0}(\Omega, \mathbb{R}^d)$.
As the right-hand side (RHS) is independent of $j$ and $h$, we have shown the uniform boundedness of the numerical scheme in $L^2$ sense.
Applying \eqref{eqn:Djn2} and the conditional second-moment
identity once more yields the same uniform boundedness between grid points.

For higher moments, we show in fact that
\begin{equation}\label{eqn:uniform_general_moment}
    \sup_{h\leq h^*}\sup_{t>0}
    \mathbb{E}\big[|Y_h(t)|^r\big]<\infty,
    \qquad
    r\in[2,p_0].
\end{equation}
The case $r=2$ has already been proved. Fix a real $r \in (2,p_0]$, let $\Delta = h(t-j)$ for
$t \in (j,j+1]$, and retain the constant $C_0$ defined in \eqref{eqn:Djn2}.
By \eqref{eqn:Djn2},
\begin{equation}\label{eqn:Djn2_r}
    |D_j^h(t)|^2
    \leq
    (1-L\Delta)|Y_h(j)|^2+C_0\Delta.
\end{equation}
Since $h\leq h^*<L^{-1}$ and $0<t-j\leq1$, one has
$0\leq L\Delta<1$. 
Since the map $x\mapsto x^{r/2}$ is convex on $[0,\infty)$ for
$r\geq2$, it follows that
\begin{align}\label{eqn:D_r_bound}
\begin{split}
     |D_j^h(t)|^r
    &\leq
    \left(
        (1-L\Delta)|Y_h(j)|^2+L\Delta C_0/L
    \right)^{r/2}
   \\
    &\leq
    (1-L\Delta)|Y_h(j)|^r
    +
    L\Delta (C_0/L)^{r/2}
    \\
    &=
    (1-L\Delta)|Y_h(j)|^r
    +
    C_r\Delta,
\end{split}
\end{align}
Here $C_r = L(C_0/L)^{r/2}$ is independent of $h,j,t$.
Set $\delta B_{j,t}^h
= \sigma \sqrt{h}\bigl(B^h(t)-B^h(j)\bigr).$
This increment is independent of $Y_h(j)$, centred Gaussian with covariance
$\sigma^2\Delta I_d$. Let $G\sim N(0,I_d)$ and define, for every
$m>0$,
\begin{equation*}
    C_{m,d}:=\mathbb{E}|G|^m
    =2^{m/2}\frac{\Gamma((m+d)/2)}{\Gamma(d/2)},
    \qquad C_{m,d,\sigma}:=|\sigma|^m C_{m,d}.
\end{equation*}
Since $\delta B_{j,t}^h$ has the same distribution as
$|\sigma|\sqrt{\Delta}\,G$,
\begin{equation}\label{eq:gaussian-increment-moment}
\begin{aligned}
    \mathbb{E}\big[|\delta B_{j,t}^h|^m\mid Y_h(j)\big]
    &=\mathbb{E}|\delta B_{j,t}^h|^m\\
    &=|\sigma|^m C_{m,d}\Delta^{m/2}
      =C_{m,d,\sigma}\Delta^{m/2}.
\end{aligned}
\end{equation}
In particular, $C_{2,d}=d$, and the corresponding Brownian
increment moment is
\begin{equation*}
    \mathbb{E}|B^h(t)-B^h(j)|^m=C_{m,d}(t-j)^{m/2}.
\end{equation*}

Consider the function
\begin{equation}
    V(x):=|x|^r,
    \qquad
    x\in\mathbb{R}^d.
\end{equation}
For $r>2$, $V$ is $C^2$ on $\mathbb{R}^d$; its Hessian satisfies
\begin{equation}\label{eqn:hessian_V}
    \|\nabla^2 V(x)\|_\mathrm{op}
    \leq
    r(r-1) |x|^{r-2}.
\end{equation}
For $r=2$, $\nabla^2 V = 2I_d$; for $r>2$, the Hessian at the origin is zero.
Taylor's formula with integral remainder gives
\begin{equation*}
\begin{aligned}
\left|D_j^h(t)+\delta B_{j,t}^h\right|^r
&=
\left|D_j^h(t)\right|^r
+
\left\langle
\nabla V\!\left(D_j^h(t)\right),
\delta B_{j,t}^h
\right\rangle
\\
&\quad
+
\int_0^1 (1-\theta)
\left\langle
\delta B_{j,t}^h,\,
\nabla^2 V\!\left(D_j^h(t)+\theta\delta B_{j,t}^h\right)
\delta B_{j,t}^h
\right\rangle
\,d\theta .
\end{aligned}
\end{equation*}
The first-order term has zero conditional expectation because $D_j^h(t)$
is a function of $Y_h(j)$ and the increment is independent and centred.
Using
$|u+v|^{r-2}\leq 2^{\max\{r-3,0\}}(|u|^{r-2}+|v|^{r-2})$
and $\int_0^1(1-\theta)\,\mathrm{d}\theta=1/2$, set
\begin{equation*}
    K_r:=\frac{r(r-1)}{2}\,2^{\max\{r-3,0\}}.
\end{equation*}
Using \eqref{eqn:hessian_V}, we obtain
\begin{equation}\label{eqn:Taylor_moment}
\begin{aligned}
\mathbb{E}\!\left[
|Y_h(t)|^r \mid Y_h(j)
\right]
&\leq
|D_j^h(t)|^r
+
K_r |D_j^h(t)|^{r-2}
\mathbb{E}|\delta B_{j,t}^h|^2
\\
&\quad
+
K_r \mathbb{E}|\delta B_{j,t}^h|^r .
\end{aligned}
\end{equation}

By \eqref{eq:gaussian-increment-moment},
$\mathbb{E}\big[|\delta B_{j,t}^h|^2\big]=\sigma^2d\Delta$ and
$\mathbb{E}\big[|\delta B_{j,t}^h|^r\big]
=|\sigma|^r C_{r,d}\Delta^{r/2}$. Thus the Gaussian
contributions in \eqref{eqn:Taylor_moment} are explicitly
\begin{align*}
    \mathbb{E}\big[|Y_h(t)|^r\mid Y_h(j)\big]
    &\leq |D_j^h(t)|^r
      +K_r\sigma^2d\,\Delta\,|D_j^h(t)|^{r-2}\\
    &\quad+K_r|\sigma|^r C_{r,d}\Delta^{r/2}.
\end{align*}
Since $r\geq2$ and $\Delta\leq1$, $\Delta^{r/2}\leq\Delta$.

Moreover, \eqref{eqn:Djn2_r} implies
$    |D_j^h(t)|^2
    \leq
    |Y_h(j)|^2+C_0$,
and hence
\begin{equation}\label{eqn:D_r_minus_2}
    |D_j^h(t)|^{r-2}
    \leq
    C_r\big(1+|Y_h(j)|^{r-2}\big).
\end{equation}
Combining \eqref{eqn:D_r_bound},
\eqref{eqn:Taylor_moment} and \eqref{eqn:D_r_minus_2} yields
\begin{align}\label{eqn:conditional_r_preyoung}
    \mathbb{E}\big[
        |Y_h(t)|^r
        \mid Y_h(j)
    \big]
    \leq
    (1-L\Delta)|Y_h(j)|^r
   \quad+
    C_r\Delta |Y_h(j)|^{r-2}
    +
    C_r\Delta.
\end{align}
For every $\varepsilon>0$, Young's inequality gives
\begin{equation}\label{eqn:young_rminus2}
    x^{r-2}
    \leq
    \varepsilon x^r+C_{r,\varepsilon},
    \qquad
    x\geq0.
\end{equation}
Choosing $\varepsilon>0$ sufficiently small so that
$C_r\varepsilon\leq\frac{L}{2}$,
we deduce from \eqref{eqn:conditional_r_preyoung} that
\begin{equation}\label{eqn:conditional_r}
    \mathbb{E}\big[
        |Y_h(t)|^r
        \mid Y_h(j)
    \big]
    \leq
    \left(1-\frac{L}{2}\Delta\right)
    |Y_h(j)|^r
    +
    C_r\Delta,
\end{equation}
where, as usual, the value of $C_r$ may change from line to line but
is independent of $h$, $j$ and $t$.
These generic constants may depend on $r,d,\sigma,L$ and
$b(0)$; the explicitly defined constants $C_{m,d}$, $C_{m,d,\sigma}$
and $K_r$ remain fixed.

Taking $t=j+1$ in \eqref{eqn:conditional_r} gives
\begin{equation}\label{eqn:r_recursion}
    \mathbb{E}\big[|Y_h(j+1)|^r\big]
    \leq
    \left(1-\frac{Lh}{2}\right)
    \mathbb{E}\big[|Y_h(j)|^r\big]
    +
    C_rh.
\end{equation}
Iterating \eqref{eqn:r_recursion}, we obtain
\begin{align}
    \mathbb{E}\big[|Y_h(j)|^r\big]
    &\leq
    \left(1-\frac{Lh}{2}\right)^j
    \mathbb{E}\big[|Y_h(0)|^r\big]
    +
    C_rh
    \sum_{\ell=0}^{j-1}
    \left(1-\frac{Lh}{2}\right)^\ell
  \leq
    \mathbb{E}\big[|Y_h(0)|^r\big]
    +
    \frac{2C_r}{L}.
\end{align}
Since $Y_h(0)=\eta\in L^{p_0}(\Omega,\mathbb{R}^d)$ and
$r\leq p_0$, one has
$\mathbb{E}\big[|Y_h(0)|^r\big]<\infty$.
Therefore
\begin{equation}\label{eqn:grid_uniform_r}
    \sup_{h\leq h^*}\sup_{j\in\mathbb{N}}
    \mathbb{E}\big[|Y_h(j)|^r\big]
    <\infty.
\end{equation}
Finally, applying \eqref{eqn:conditional_r} for
$t\in(j,j+1]$ and using \eqref{eqn:grid_uniform_r} gives
\begin{equation*}
    \sup_{h\leq h^*}\sup_{t>0}
    \mathbb{E}\big[|Y_h(t)|^r\big]
    <\infty,
    \qquad
    r\in[2,p_0].
\end{equation*}
Since $Y_h(t)=X_h(ht)$ for every $t\geq0$, this yields
\begin{equation}
    \sup_{h\leq h^*}\sup_{t>0}
    \mathbb{E}\big[|X_h(t)|^r\big]
    <\infty,
    \qquad
    r\in[2,p_0].
\end{equation}
Taking $r=2p$ completes the proof for every real $p\in[1,p_0/2]$.
\end{proof} 
\begin{rmk}
For $\alpha = 1/2$, the factor $h^{1-2\alpha}$ in \eqref{eqn:Djn} is one.
The coefficient of $|Y_h(j)|^2$ becomes $1 - \Delta(2L - \epsilon - 2(L+1)^2) > 1.$
Thus this argument does not prove a uniform moment bound at the endpoint.
This does not, by itself, prove instability of the scheme.
\end{rmk}
So far we have shown the well-posedness of the numerical solution of pEuler. To show its weak convergence to the invariant measure $\pi$, we choose to consider its strong convergence to the underlying SDE over $[0,\infty)$ first. The order of strong convergence of the proposed pEuler method over an infinite time horizon also relies on the polynomial growth of $b$, via the following Lemma.
\begin{lemma}[Uniform local increment estimate]
\label{lem:uniform_local_increment}
Let Assumptions~\ref{ass:strong_monotone}-- \ref{ass:initial} hold, $0<h\leq h^*$, and let $X_h$ be defined in \eqref{eqn:polygonalEuler}.
For $p\geq 2$ with $pq\leq p_0$, there exists $C>0$, independent of $h$ and $t$,
such that
\[
    \sup_{t\geq0}
    \mathbb{E}\big[
    |b(X_h(t))-b(X_h(\kappa_h(t)))|^p
    \big]
    \leq C h^{p/2},
\]
where $\kappa_h(t)=h\lfloor t/h\rfloor$ denotes the previous grid point.
\end{lemma}
The proof, deferred to Appendix \ref{appendix Sec3}, follows the local argument of
\cite[Lemma 3.6]{johnston2021strongly2}, but with the finite-time moment
bound there replaced by the temporal-uniform moment estimate in
Theorem~\ref{thm:uniformspecial}.

\begin{theorem}\label{thm:convergencerate}
Let Assumptions~\ref{ass:strong_monotone}--\ref{ass:initial} hold. Consider the solution of \eqref{eqn:SDEspecial} and its approximation
\eqref{eqn:polygonalEuler} with $0<h\leq h^*$ from \eqref{eqn:condN}. For every
$p\in[2,p_0/(q+1))$,
\[
\sup_{t>0}\mathbb{E}\lvert X_h(t)-X(t)\rvert^p
\leq C h^{\hat{p}/2},
\]
where $\hat{p}=\big(2\alpha(p_0-(q+1)p)/q \big)\wedge p$. 
\end{theorem}
 
\begin{proof}
Define $e_h(t)=X(t)-X_h(t)$ and $\kappa_h(t)=h\lfloor t/h\rfloor$.
Theorem \ref{thm:uniformspecial} and \eqref{eqn:exact_uniform_moment} give uniform $L^p$ integrability.
For $\gamma,\epsilon>0$, It\^{o}'s formula gives
\begin{align}\label{eqn:errorterms}
 \begin{split}
      &e^{p\gamma  t}|e_h(t)|^p\leq  p\gamma \int_0^t e^{p\gamma  s}|e_h(s)|^p \mathrm{d}s+ p\int_0^t e^{p\gamma  s}
      \ip{e_h(s)}{b(X(s))-b_{h}^\alpha\big(X_h(\kappa_h(s)))}|e_h(s)|^{p-2}\mathrm{d}s\\
     &= p\gamma \int_0^t e^{p\gamma  s}|e_h(s)|^p \mathrm{d}s+ p\int_0^t e^{p\gamma  s}
     \ip{e_h(s)}{b(X(s))-b(X_h(s))}|e_h(s)|^{p-2} \mathrm{d}s\\
     &\quad+p\int_0^t e^{p\gamma  s}
     \ip{e_h(s)}{b(X_h(s))-b\big(X_h(\kappa_h(s))\big)}|e_h(s)|^{p-2}\mathrm{d}s\\
     &\quad+p\int_0^t e^{p\gamma  s}
     \ip{e_h(s)}{b\big(X_h(\kappa_h(s))\big)-b_{h}^\alpha\big(X_h(\kappa_h(s))\big)}
     |e_h(s)|^{p-2}\mathrm{d}s\\
     &\leq (\gamma p-Lp+2(p-1)\epsilon )\int_0^t e^{p\gamma  s}|e_h(s)|^p \mathrm{d}s+\epsilon^{1-p}\int_0^t e^{p\gamma  s}|b(X_h(s))-b\big(X_h(\kappa_h(s))\big)|^p\mathrm{d}s\\
     &\qquad+\epsilon^{1-p}\int_0^t e^{p\gamma  s}\big|b\big(X_h(\kappa_h(s))\big)-b_{h}^\alpha\big(X_h(\kappa_h(s))\big)\big|^p\mathrm{d}s,    
 \end{split}
 \end{align}
where we use strong monotonicity of $b$ in  \eqref{eqn:strongmonotone} and Young's inequality 
  \begin{equation}\label{eqn:young2}
  AB^{p-1}\leq \frac{\epsilon^{1-p}}{p} A^p + \frac{(p-1)\epsilon}{p}B^p \qquad \text{for }\epsilon,A,B>0.    
  \end{equation}
For the truncation term, put
$A_h=\{x:|x|>s_h^\alpha-2\}$ when $s_h^\alpha<\infty$.
By \eqref{eqn:fn} and the uniform polynomial bound recorded in
Section~\ref{sec;setup},
\begin{equation*}
    |b(x)-b_h^\alpha(x)|^p
    \leq C(1+|x|)^{p(q+1)}\mathbf 1_{A_h}(x).
\end{equation*}
On $A_h$, Remark~\ref{rem:shlower} gives
$1+|x|\geq s_h^\alpha/2\geq(c/2)h^{-\alpha/q}$.
Since $(q+1)p<p_0$, it follows that, for any $Z\in L^{p_0}$,
\begin{equation*}
    \mathbb E|b(Z)-b_h^\alpha(Z)|^p
    \leq C h^{\frac{\alpha}{q}(p_0-(q+1)p)}
         \mathbb E(1+|Z|)^{p_0}.
\end{equation*}
When $s_h^\alpha=\infty$, the left-hand side is zero.
This verifies directly the truncation estimate for the present outer
extension. Combining it with Lemma~\ref{lem:uniform_local_increment}
and Theorem~\ref{thm:uniformspecial}, we obtain
\[
\int_0^t e^{p\gamma s}
\left\|b(X_h(s))-b\bigl(X_h(\kappa_h(s))\bigr)\right\|_p^p\,ds
\leq
C h^{p/2}
\int_0^t e^{p\gamma s}\,ds,
\]
\[
\int_0^t e^{p\gamma s}
\left\|b\bigl(X_h(\kappa_h(s))\bigr)
-
b_h^\alpha\bigl(X_h(\kappa_h(s))\bigr)\right\|_p^p\,ds
\leq
C h^{\alpha(p_0-(q+1)p)/q}
\int_0^t e^{p\gamma s}\,ds.
\]
\newpage

Taking the expectation on both sides of \eqref{eqn:errorterms} yields that,

\begin{align}\label{eqn:p0_estimate}
  \begin{split}
     e^{p\gamma  t}\|e_h(t)\|^p_p&\leq 
   (\gamma p-Lp+2(p-1)\epsilon )\int_0^t e^{p\gamma  s}\|e_h(s)\|^p_p\,\mathrm{d}s\\
   &\quad+\epsilon^{1-p}\int_0^t e^{p\gamma  s}\big\|b(X_h(s))-b\big(X_h(\kappa_h(s))\big)\big\|^p_p\,\mathrm{d}s\\
     &\quad+\epsilon^{1-p}\int_0^t e^{p\gamma  s}\big\|b\big(X_h(\kappa_h(s))\big)-b_{h}^\alpha\big(X_h(\kappa_h(s))\big)\big\|^p_p\mathrm{d}s\\
     &\leq   (\gamma p-Lp+2(p-1)\epsilon )\int_0^t e^{p\gamma  s}\|e_h(s)\|^p_p \mathrm{d}s\\
     &\qquad +C\epsilon^{1-p} \big(h^{p/2}\int_0^t e^{p\gamma  s}\mathrm{d}s+h^{\frac{\alpha}{q}\left(p_0-(q+1) p\right)} \int_0^t e^{p \gamma s}\, \mathrm{d} s\big)\\
     &\leq (\gamma p-Lp+2(p-1)\epsilon )\int_0^t e^{p\gamma  s}\|e_h(s)\|^p_p \mathrm{d}s\\
          &\qquad +C\epsilon^{1-p} \big(h^{p/2}+h^{\frac{\alpha}{q}\left(p_0-(q+1) p\right)} \big)(p\gamma)^{-1}e^{p\gamma  t}.
  \end{split}
 \end{align}
 Carefully choosing 
 $\gamma,\epsilon>0$ such that
$p(\gamma -L)+2\epsilon(p-1)\leq 0$ results in
$$   e^{p\gamma  t}\|e_h(t)\|^p_p\leq 
   C\epsilon^{1-p} \big(h^{p/2}+h^{\frac{\alpha}{q}\left(p_0-(q+1) p\right)} \big)(p\gamma)^{-1}e^{p\gamma  t}.$$
By now the desired result follows.

\end{proof}

\begin{rmk}\label{rmk:p0}
The exponent supplied by Theorem~\ref{thm:convergencerate} is
\[
\mathcal{R}(p)
=
\frac{\hat{p}}{2p}
=
\frac{1}{2}
\wedge
\frac{\alpha\bigl(p_0-(q+1)p\bigr)}{pq},
\qquad
\sup_{t\geq 0}
\|X_h(t)-X(t)\|_p
\leq
C h^{\mathcal{R}(p)}.
\]

This bound yields order $1/2$ precisely when
\begin{equation}
p
\leq
p_{\mathrm{crit}}(\alpha)
:=
\frac{2\alpha p_0}
{q+2\alpha(q+1)}.
\end{equation}

This is a criterion for the \emph{stated upper bound}; it does not rule out
faster convergence for a particular drift or initial distribution.

For $p=2$, the sufficient moment condition is $p_0
\geq
\frac{q}{\alpha}
+
2(q+1).$
An admissible $\alpha\in(0,1/2)$ satisfying this condition exists if and only if
$p_0>4q+2$, in which case one may take
\begin{equation}
\frac{q}{p_0-2(q+1)}
\leq
\alpha
<
\frac{1}{2}.
\end{equation}

For $p>p_{\mathrm{crit}}(\alpha)$, the exponent in the bound is
$\alpha(p_0-(q+1)p)/(pq)$ and tends to zero as
$p\uparrow p_0/(q+1)$.
Increasing $\alpha$ improves this exponent until it reaches $1/2$, but tightens
the stability restriction
\begin{equation}
h
\leq
\left(
\frac{L}{4(L+1)^2}
\right)^{1/(1-2\alpha)}.
\end{equation}

Under the sufficient moment condition for $p=2$, this gives the following
invariant-measure approximation result.
\end{rmk}
\begin{cor}\label{cor:invariant}
Let Assumptions~\ref{ass:strong_monotone}--\ref{ass:initial} hold and assume $
p_0 \geq \frac{q}{\alpha} + 2(q+1).$
For each $0<h\leq h^*$ from \eqref{eqn:condN}, there exists $T_h>0$ such that

\begin{equation}
    \mathcal W_2\bigl(\mathcal L(X_h(t)),\pi\bigr)
    \leq C h^{1/2},
    \qquad t\geq T_h .
\end{equation}
More precisely, if $\lambda>0$ denotes the exponential convergence rate of the
exact solution to the invariant measure, then one may choose $T_h$ such that
\begin{equation}
    e^{-\lambda T_h}\mathcal W_2\bigl(\mathcal L(X_0),\pi\bigr)
    \leq C h^{1/2}.
\end{equation}
Consequently, the law of the numerical solution $X_h(t)$ defined in
\eqref{eqn:polygonalEuler} converges to the invariant measure $\pi$ of
\eqref{eqn:SDEspecial} in the $2$-Wasserstein distance as $h\to0$ and
$t\geq T_h$.
\end{cor}
\begin{proof}
Define the law of a random variable $X$ as $\mathcal{L}(X)$. By the triangle
inequality, for every $t>0$,
\begin{align*}
    \mathcal W_2\bigl(\mathcal L(X_h(t)),\pi\bigr)
    &\leq
    \mathcal W_2\bigl(\mathcal L(X_h(t)),\mathcal L(X(t))\bigr)
    +
    \mathcal W_2\bigl(\mathcal L(X(t)),\pi\bigr) \notag \\
    &\leq
    \left(\mathbb E\bigl[|X_h(t)-X(t)|^2\bigr]\right)^{1/2}
    +
    \mathcal W_2\bigl(\mathcal L(X(t)),\pi\bigr).
\end{align*}
The first term is bounded by $C h^{1/2}$ uniformly in $t$ by
Theorem~\ref{thm:convergencerate}. For the second term, the exponential
convergence of the exact solution to its invariant measure
\cite{zhang2023nonasymptotic} implies that there exists $\lambda>0$ such that
\begin{equation*}
    \mathcal W_2\bigl(\mathcal L(X(t)),\pi\bigr)
    \leq
    C e^{-\lambda t}
    \mathcal W_2\bigl(\mathcal L(X_0),\pi\bigr).
\end{equation*}
Combining the two estimates gives
\begin{equation*}
    \mathcal W_2\bigl(\mathcal L(X_h(t)),\pi\bigr)
    \leq
    C h^{1/2}
    +
    C e^{-\lambda t}
    \mathcal W_2\bigl(\mathcal L(X_0),\pi\bigr).
\end{equation*}
Now fix $h\leq h^*$. Choose $T_h>0$ such that
\begin{equation*}
    C e^{-\lambda T_h}
    \mathcal W_2\bigl(\mathcal L(X_0),\pi\bigr)
    \leq
    C h^{1/2}.
\end{equation*}
Then, for every $t\geq T_h$,
\begin{equation*}
    \mathcal W_2\bigl(\mathcal L(X_h(t)),\pi\bigr)
    \leq
    C h^{1/2},
    \qquad t\geq T_h,
\end{equation*}
where the generic constant $C$ may change from line to line. Hence, as $h\to0$
and $t\geq T_h$, the law of $X_h(t)$ converges to $\pi$ in the
$2$-Wasserstein distance.
\end{proof}

\subsection{Improved rate of convergence}\label{sec:improvedrate}
In this subsection,  it is assumed that the Jacobian matrix of $b$ satisfies a polynomial growth condition in place of Assumption~\ref{ass:polynomial_growth}.  
\begin{assumption}\label{ass:jacobian_growth}
Suppose that $b$ is continuously differentiable on $\mR^d$. There exists a positive constant $L_D>0$ and $q> 1$ such that for all $x,y\in \mR^d$
\begin{equation}\label{eqn:jacobian}
    |\mathcal{J}b(x)y|\leq L_D(1+|x|^{q-1})|y|,
\end{equation}
and
\begin{equation}\label{eqn:jacobian1}
    |\mathcal{J}b(x)-\mathcal{J}b(y)|
    \leq
    L_D(1+|x|+|y|)^{q-1}|x-y|,
\end{equation}
where $\mathcal{J}b$ is the Jacobian matrix of $b$.
\end{assumption}
\begin{rmk}\label{rmk:assum31}
Assumption~\ref{ass:jacobian_growth} implies Assumption~\ref{ass:polynomial_growth}.
Indeed, by the fundamental theorem of calculus,
\[
    b(x)-b(y)
    =
    \int_0^1
    \mathcal J b\big(y+\theta(x-y)\big)(x-y)\,\mathrm d\theta ,
\]
and hence
\[
    |b(x)-b(y)|
    \leq
    C L_D
    \big(1+|x|^{q-1}+|y|^{q-1}\big)|x-y|,
\]
where $C$ depends on $q$ only.
\end{rmk}

Under the additional regularity condition in
Assumption~\ref{ass:jacobian_growth}, we establish an improved
uniform-in-time mean-square convergence estimate for the pEuler
scheme. In particular, the estimate yields strong order one in
$L^2$ provided that $p_0\geq 2q/\alpha+2(q+1)$.
This coincides with the classical strong convergence order of the
Euler--Maruyama method for sufficiently regular SDEs with additive
noise, for which the Milstein correction vanishes.
We first establish the following Taylor-remainder estimate.

\begin{lemma}
\label{lem:uniform_taylor_increment}
Let Assumptions~\ref{ass:strong_monotone}, \ref{ass:initial} and ~\ref{ass:jacobian_growth} hold. 
Let $X_h$ be the polygonal Euler approximation defined in \eqref{eqn:polygonalEuler}. Let $0<h\leq h^*$ and $p\geq2$ satisfy $p(q+1)\leq p_0$.
Then there exists a constant $C>0$, independent of $h$, $t$ and the terminal time,
such that
\[
\sup_{t\geq0}
\mathbb{E}\big[
|b(X_h(t))-b(X_h(\kappa_h(t)))
-\mathcal{J}b(X_h(\kappa_h(t)))(X_h(t)-X_h(\kappa_h(t)))|^p
\big]
\leq
C h^p .
\]
\end{lemma}
The proof, deferred to Appendix \ref{appendix Sec3}, follows the local Taylor-remainder argument of
\cite[Lemma 4.3]{johnston2021strongly2}, but with the finite-time moment
bound there replaced by the temporal-uniform moment estimate in
Theorem~\ref{thm:uniformspecial}. 

\begin{theorem}\label{thm:convergenceratestronger}
Let Assumptions~\ref{ass:strong_monotone}, \ref{ass:initial} and ~\ref{ass:jacobian_growth} hold and assume $p_0\geq 4q$. Consider the solution $X(t)$ of SDE \eqref{eqn:SDEspecial} and its numerical scheme $X_h(t)$ as given in \eqref{eqn:polygonalEuler} with stepsize  $0<h\leq h^*$ as defined in \eqref{eqn:condN}. Then
$$\sup_{t>0}\mathbb{E}[|X_h(t)-X(t)|^2]\leq Ch^{\bar p},$$ where $\bar{p}=\left(\dfrac{\alpha}{q}(p_0-(q+1)2) \right)\wedge 2$.
\end{theorem}

\begin{proof}Retain $e_h(t)=X(t)-X_h(t)$ and
$\kappa_h(t)=h\lfloor t/h\rfloor$.
We re-examine the third integral in the first equality of \eqref{eqn:errorterms} with $\gamma>0$:
 \begin{align}\label{eqn:longexpand}
 \begin{split}
&2\int_0^t e^{2\gamma  s}\ip{e_h(s)}{b(X_h(s))-b(X_h(\kappa_h(s)))}\mathrm{d}s\\
&=2\int_0^t e^{2\gamma  s}
\ip{e_h(s)-e_h(\kappa_h(s))}{b(X_h(s))-b\big(X_h(\kappa_h(s))\big)}\mathrm{d}s\\
&\quad+2\int_0^t e^{2\gamma  s}
\ip{e_h(\kappa_h(s))}{b(X_h(s))-b\big(X_h(\kappa_h(s))\big)}\mathrm{d}s\\
&\leq 2\int_0^t e^{2\gamma  s}
\ip{\int_{\kappa_h(s)}^s b(X(u))-b_{h}^\alpha\big(X_h(\kappa_h(u))\big)\,\mathrm{d} u}{b(X_h(s))-b\big(X_h(\kappa_h(s))\big)}\mathrm{d}s\\
&\quad+2\int_0^t e^{2\gamma  s}
\ip{e_h(\kappa_h(s))}{b(X_h(s))-b\big(X_h(\kappa_h(s))\big)-\mathcal{J}b\big(X_h(\kappa_h(s))\big)\big(X_h(s)-X_h(\kappa_h(s))\big)}\mathrm{d}s \\
&\quad+2\int_0^t e^{2\gamma  s}
\ip{e_h(\kappa_h(s))}{\mathcal{J}b\big(X_h(\kappa_h(s))\big)\big(X_h(s)-X_h(\kappa_h(s))\big)}\mathrm{d}s \\
&\leq 2\int_0^t e^{2\gamma  s}
\ip{\int_{\kappa_h(s)}^s b(X(u))-b_{h}^\alpha\big(X_h(\kappa_h(u))\big)\,\mathrm{d} u}{b(X_h(s))-b\big(X_h(\kappa_h(s))\big)}
\mathrm{d}s\\
&\quad+\epsilon_1 \int_0^t e^{2\gamma  s}|e_h(\kappa_h(s))|^2 \mathrm{d}s\\
&\quad+\epsilon_1^{-1}\int_0^t e^{2\gamma  s}\Big|b(X_h(s))-b\big(X_h(\kappa_h(s))\big)-\mathcal{J}b\big(X_h(\kappa_h(s))\big)\big(X_h(s)-X_h(\kappa_h(s))\big)\Big|^2\mathrm{d}s\\
&\quad+2\int_0^t e^{2\gamma  s}
\ip{e_h(\kappa_h(s))}{\mathcal{J}b\big(X_h(\kappa_h(s))\big)\left(b_{h}^\alpha\big(X_h(\kappa_h(s))\big)(s-\kappa_h(s))+\sigma\big(W_{s}-W_{\kappa_h(s)}\big)\right)}\mathrm{d}s,     
 \end{split}
    \end{align}
        where we use \eqref{eqn:young2} with 
        $p=2$ and
        $\epsilon=\epsilon_1$ to deduce the first two terms in the last line and expand $X_h(s)-X_h(\kappa_h(s))$ via \eqref{eqn:polygonalEuler} to obtain the very last term. 
        
Note that $e_h(\kappa_h(s))$ and $\mathcal{J}b(X_h(\kappa_h(s)))$ are
$\mathcal{F}_{\kappa_h(s)}$-measurable, while
$W_s-W_{\kappa_h(s)}$ is centered and independent of
$\mathcal{F}_{\kappa_h(s)}$. Hence the expectation of the Brownian-increment
part in the last term is zero.  Thus, by considering
 \begin{align*}
     b(X(u))-b_{h}^\alpha\big(X_h(\kappa_h(u))\big)=&\big[b(X(u))-b(X_h(u))\big]+\big[b(X_h(u))-b\big(X_h(\kappa_h(u))\big)\big]\\
     &+\big[b\big(X_h(\kappa_h(u))\big)-b_{h}^\alpha\big(X_h(\kappa_h(u))\big)\big],
 \end{align*}
 
 and by taking expectations on both sides of \eqref{eqn:longexpand}, one obtains   
 \begin{align*}
     & 2\mathbb{E}\int_0^t e^{2\gamma  s}
     \ip{e_h(s)}{b(X_h(s))-b\big(X_h(\kappa_h(s))\big)}\mathrm{d}s\\
     &\leq 2\mathbb{E}\int_0^t e^{2\gamma  s}
     \ip{\int_{\kappa_h(s)}^s b(X(u))-b(X_h(u))\,\mathrm{d} u}{b(X_h(s))-b\big(X_h(\kappa_h(s))\big)}    
     \mathrm{d}s\\
     &\quad+2\mathbb{E}\int_0^t e^{2\gamma  s}
     \ip{\int_{\kappa_h(s)}^s b(X_h(u))-b(X_h(\kappa_h(u)))\,\mathrm{d} u}{b(X_h(s))-b\big(X_h(\kappa_h(s))\big)}\mathrm{d}s\\
          &\quad+2\mathbb{E}\int_0^t e^{2\gamma  s}
          \ip{\int_{\kappa_h(s)}^s b(X_h(\kappa_h(u)))-b_{h}^\alpha(X_h(\kappa_h(u)))\,\mathrm{d} u}{b(X_h(s))-b\big(X_h(\kappa_h(s))\big)}
          \mathrm{d}s\\
     &\quad+\epsilon_1 \int_0^t e^{2\gamma  s}\sup_{0\leq u\leq s}\|e_h(u)\|^2 \mathrm{d}s\\
&\quad+\epsilon^{-1}_1\int_0^t e^{2\gamma  s}\big\|b(X_h(s))-b\big(X_h(\kappa_h(s))\big)-\mathcal{J}b\big(X_h(\kappa_h(s))\big)\big(X_h(s)-X_h(\kappa_h(s))\big)\big\|^2\mathrm{d}s\\
&\quad+2\mathbb{E}\int_0^t e^{2\gamma  s}
\ip{e_h(\kappa_h(s))}{\mathcal{J}b\big(X_h(\kappa_h(s))\big)b_{h}^\alpha\big(X_h(\kappa_h(s))\big)(s-\kappa_h(s))}\mathrm{d}s\\
&=:\sum_{i=1}^6 I_i.
 \end{align*}
 For $I_1$, set
\begin{equation*}
    D_h(s):=b(X_h(s))-b(X_h(\kappa_h(s))),\qquad
    A_h(u):=1+|X_h(u)|^{q-1}+|X(u)|^{q-1}.
\end{equation*}
By Remark~\ref{rmk:assum31}, Young's inequality and H\"older's inequality,
for every $\epsilon_2>0$,
\begin{align*}
 I_1
 &\leq 2CL_D\int_0^t e^{2\gamma s}\int_{\kappa_h(s)}^s
        \mathbb E\bigl[|D_h(s)|\,|e_h(u)|A_h(u)\bigr] \,\mathrm du\,\mathrm ds\\
 &\leq \frac{2L_D\epsilon_2}{h}
       \int_0^t e^{2\gamma s}\int_{\kappa_h(s)}^s
          \|e_h(u)\|^2\,\mathrm du\,\mathrm ds\\
 &\quad+C_{\epsilon_2}h\int_0^t e^{2\gamma s}
       \int_{\kappa_h(s)}^s
       \bigl(\mathbb E|D_h(s)|^4\bigr)^{1/2}
       \bigl(\mathbb E A_h(u)^4\bigr)^{1/2}
       \,\mathrm du\,\mathrm ds\\
 &\leq 2L_D\epsilon_2\int_0^t e^{2\gamma s}
        \sup_{0\leq u\leq s}\|e_h(u)\|^2\,\mathrm ds
       +C_{\epsilon_2,\gamma}h^2e^{2\gamma t}.
\end{align*}
Here the Young parameter is chosen to give the coefficient
$2L_D\epsilon_2/h$. Lemma~\ref{lem:uniform_local_increment} with $p=4$
gives $\mathbb E|D_h(s)|^4\leq Ch^2$ because $4q\leq p_0$.
Theorem~\ref{thm:uniformspecial} and \eqref{eqn:exact_uniform_moment}
give $\sup_{0<h\leq h^*}\sup_{u\geq0}\mathbb E A_h(u)^4<\infty$ because
$4(q-1)\leq p_0$. Thus the last remainder is bounded by
$C_{\epsilon_2,\gamma}h^3e^{2\gamma t}$, which is at most the displayed
$C_{\epsilon_2,\gamma}h^2e^{2\gamma t}$ for $h<1$.

For the term $I_2$, one calculates that
\begin{align*}
    I_2&\leq 2\int_0^t e^{2\gamma  s}\int_{\kappa_h(s)}^s\mathbb{E}\big[\big|b(X_h(s))-b\big(X_h(\kappa_h(s))\big)\big|\big|b(X_h(u))-b\big(X_h(\kappa_h(u))\big)\big|\big]\,\mathrm{d} u\mathrm{d}s\\
   & \leq 2\int_0^t e^{2\gamma  s}\int_{\kappa_h(s)}^s \big\|b(X_h(s))-b\big(X_h(\kappa_h(s))\big)\big\|\big\|b(X_h(u))-b\big(X_h(\kappa_h(u))\big)\big\| \,\mathrm{d}u\mathrm{d}s\\
   &\leq C_{\gamma} h^2  e^{2\gamma t},
\end{align*}
where Lemma \ref{lem:uniform_local_increment} is used
to deduce the last line. Note that $C_{\gamma}$ is a generic constant that depends on $\gamma$. 

Similarly, for the term $I_3$, 
\begin{align*}
    I_3&\leq 2\int_0^t e^{2\gamma  s}\int_{\kappa_h(s)}^s\mathbb{E}\big[\big|b(X_h(\kappa_h(u)))-b_{h}^\alpha\big(X_h(\kappa_h(u))\big)\big|\big|b(X_h(s))-b\big(X_h(\kappa_h(s))\big)\big|\big]\,\mathrm{d} u\mathrm{d}s\\
   & \leq 2\int_0^t e^{2\gamma  s}\int_{\kappa_h(s)}^s \big\|b\big(X_h(\kappa_h(u))\big)-b_{h}^\alpha\big(X_h(\kappa_h(u))\big)\big\|\big\|b(X_h(s))-b\big(X_h(\kappa_h(s))\big)\big\| \,\mathrm{d}u\mathrm{d}s\\
   &\leq C_{\gamma} h^{2\wedge \left(\frac{\alpha}{q}(p_0-2(q+1))\right)}  e^{2\gamma t},
\end{align*}
where Lemma~\ref{lem:uniform_local_increment}, the truncation estimate established in the proof of
Theorem~\ref{thm:convergencerate}, and the temporal-uniform moment bounds are used to deduce the
last line.
For the term $I_5$, we use 
Lemma \ref{lem:uniform_taylor_increment}
to deduce
\begin{align*}
    I_5\leq C_{\epsilon_1,\gamma} h^{2} e^{2\gamma t},
\end{align*}
where $C_{\epsilon_1,\gamma} $ is a constant that depends on $\epsilon_1$ and $\gamma$, but not on $h$ or $t$.
For the last term $I_6$, the uniform polynomial bound from
Section~\ref{sec;setup} and Assumption~\ref{ass:jacobian_growth} imply
\begin{equation*}
    |\mathcal Jb(x)b_h^\alpha(x)|^2
    \leq C(1+|x|^{q-1})^2(1+|x|^{q+1})^2
    \leq C(1+|x|^{4q}).
\end{equation*}
Consequently, Theorem~\ref{thm:uniformspecial} applies since $p_0\geq4q$.
Young's inequality and $s-\kappa_h(s)\leq h$ therefore give
\begin{align*}
 I_6
 &\leq \epsilon_3\int_0^t e^{2\gamma s}
          \sup_{0\leq u\leq s}\|e_h(u)\|^2\,\mathrm ds\\
 &\quad+\epsilon_3^{-1}h^2\int_0^t e^{2\gamma s}
       \mathbb E\left|
          \mathcal Jb(X_h(\kappa_h(s)))
          b_h^\alpha(X_h(\kappa_h(s)))
       \right|^2\,\mathrm ds\\
 &\leq \epsilon_3\int_0^t e^{2\gamma s}
          \sup_{0\leq u\leq s}\|e_h(u)\|^2\,\mathrm ds
       +C_{\epsilon_3,\gamma}h^2e^{2\gamma t}.
\end{align*}
This is also bounded by the same expression with $h^2$ replaced by
$h^{2\wedge(\alpha(p_0-2(q+1))/q)}$, since $h<1$.

Note that in the estimate \eqref{eqn:p0_estimate}, the terms correspond to the third integral of the first equality of \eqref{eqn:errorterms} include 
\begin{equation}\label{eqn:termstoreplace}
    \epsilon \int_0^t e^{2\gamma  s}\|e_h(s)\|^2\,\mathrm{d}s+\epsilon^{-1}\int_0^t e^{2\gamma  s}\big\|b(X_h(s))-b\big(X_h(\kappa_h(s))\big)\big\|^2\,\mathrm{d}s
\end{equation}
Substituting the estimates of $I_1$ to $I_6$ into the preceding
It\^o error estimate, we obtain
\begin{align}\label{eqn:thm33_supremum_separated}
    e^{2\gamma t}\|e_h(t)\|^2
    &\leq (2\gamma-2L+\epsilon)
       \int_0^t e^{2\gamma s}\|e_h(s)\|^2\,\mathrm{d}s
       \nonumber\\
    &\quad +(2L_D\epsilon_2+\epsilon_1+\epsilon_3)
       \int_0^t e^{2\gamma s}
       \sup_{0\leq u\leq s}\|e_h(u)\|^2\,\mathrm{d}s
       \\
    &\quad + C_{\gamma,\epsilon,\epsilon_1,\epsilon_2,\epsilon_3,q}
       h^{\,2\wedge\frac{\alpha}{q}(p_0-2(q+1))}
       e^{2\gamma t}. \nonumber
\end{align}
Here, the first integral retains the current-time error
$\|e_h(s)\|^2$, rather than its running supremum.

Set
\begin{equation}\label{eqn:thm33_A_B_theta}
    A:=2\gamma-2L+\epsilon,
    \qquad
    B:=2L_D\epsilon_2+\epsilon_1+\epsilon_3,
    \qquad
    \theta:=2\wedge\frac{\alpha}{q}\bigl(p_0-2(q+1)\bigr).
\end{equation}
Choose $\gamma=L/2$ and $\epsilon=L/2$, so that $A=-L/2<0$.
Next choose $\epsilon_1,\epsilon_2,\epsilon_3>0$ sufficiently small
that $B<2\gamma$. Since $\|e_h(s)\|^2\geq0$, the term with
coefficient $A<0$ can be discarded from the right-hand side of
\eqref{eqn:thm33_supremum_separated}.

Define
\begin{equation*}
    w_h(t):=\|e_h(t)\|^2,
    \qquad
    M_h(t):=\sup_{0\leq u\leq t}w_h(u).
\end{equation*}
Theorem~\ref{thm:uniformspecial} and \eqref{eqn:exact_uniform_moment}
ensure that $M_h(t)<\infty$ for every $t\geq0$. Dividing the resulting estimate by $e^{2\gamma t}$ and using the
monotonicity of $M_h$, we have
\begin{align}
    w_h(t)
    &\leq B\int_0^t e^{-2\gamma(t-s)}M_h(s)\,\mathrm{d}s
           +Ch^\theta
       \nonumber\\
    &\leq BM_h(t)\int_0^t e^{-2\gamma(t-s)}\,\mathrm{d}s
           +Ch^\theta \label{eqn:thm33_volterra_absorption}
       \\
    &\leq \frac{B}{2\gamma}M_h(t)+Ch^\theta.
        \nonumber
\end{align}
Taking the supremum of \eqref{eqn:thm33_volterra_absorption}
over $0\leq u\leq t$ yields
\begin{equation*}
    M_h(t)
    \leq \frac{B}{2\gamma}M_h(t)+Ch^\theta.
\end{equation*}
Since $B/(2\gamma)<1$, we deduce that
\begin{align*}
    M_h(t)
    &\leq \frac{C}{1-B/(2\gamma)}h^\theta
    \leq Ch^\theta,
    \qquad t\geq0,
\end{align*}
where the generic constant $C$ is independent of $h$ and $t$.
Consequently,
\begin{equation*}
    \sup_{t\geq0}\mathbb{E}\bigl[|X_h(t)-X(t)|^2\bigr]
    \leq Ch^{\,2\wedge\frac{\alpha}{q}(p_0-2(q+1))},
\end{equation*}
which is the required result.

\end{proof}
\begin{rmk}
Higher $L^p$ versions can be obtained by adapting the higher-moment
arguments of \cite[Theorem 4.2]{johnston2021strongly2}. For the improved variance estimate with globally Lipschitz observables, only the \(L^2\) estimate of Theorem \ref{thm:convergenceratestronger} is needed. The polynomial-growth observable analysis in Section 4.4 uses the higher-moment strong-error estimates of Theorem~\ref{thm:convergencerate}; no higher-moment extension of the improved estimate is required for the results stated here.
\end{rmk}
 \section{A MLMC estimator for polygonal Euler}\label{sec:mlmc}
This section develops a MLMC estimator based on the pEuler scheme for approximating expectations with respect to the invariant measure of the ergodic SDE \eqref{eqn:SDEspecial}. We begin in Section \ref{sec:mlmcfinite} by recalling the standard MLMC construction over a finite time horizon. We then extend this framework in Section \ref{sec:mlmcinfinite} to the infinite-horizon setting relevant for invariant measure approximation, where the terminal time depends on the discretization level and a modified coupling between consecutive levels is required. On this basis, Section \ref{sec:polygonalmlmc} introduces the pEuler-based MLMC estimator and establishes its computational complexity. As a motivating example, our framework also covers Langevin SDEs of the form
\begin{equation}\label{eqn:langevin}
\mathrm{d}X(t)=-\nabla U(X(t))\, \mathrm{d}t+\sqrt{2}\, \mathrm{d}W(t), \qquad X(0)=X_0\in \mathbb{R}^d,
\end{equation}
which correspond to the special case of \eqref{eqn:SDEspecial} with $b(x)=-\nabla U(x)$, where $U$ is assumed to be strongly convex.

 \subsection{MLMC over finite time horizon}\label{sec:mlmcfinite}
Under conditions ensuring existence and uniqueness, consider the solution $X(t)$ of a general SDE over $[0,T]$ with an initial condition $X_0\in\mathbb{R}^d$.  We are interested in approximating $\mathbb{E}[g(X(T))]$, where $g$ is Lipschitz. Such a Lipschitz payoff function is widely considered in the analysis of MLMC estimator \cite{Collier2015, FERREIROCASTILLA2014985}. For globally Lipschitz $g$, the variance estimate follows immediately from the strong error of the coupled schemes. For locally Lipschitz observables with polynomial growth, this direct Lipschitz argument is not available. In Section 4.4, following the strategy of Giles, Higham and Mao \cite{giles2009analysing}, we instead estimate the mean-square observable difference $\mathbb{E}|g(X_f)-g(X_c)|^2$ directly. Without ambiguity, $X(T)$ denotes the solution of the SDE at time $T$ with initial condition $X(0)=X_0$. Assume that there is a numerical scheme to approximate $X$ over $[0,T]$. Following  standard notation as in \cite{giles2008} we define $P:=g(X(T))$, and denote $X_h(T)$ the numerical evaluation with stepsize $h$, and $\hat{P}_k:=g\big(X_{h_k}(T)\big)$ its approximation through the numerical simulation with stepsize $h_k:=T 2^{-k}$ so that $h_k$ decreases with $k$.\footnote{Indeed $h_k$ can be chosen as $TM^{-k}$ for any $M\in \mathbb{N}$ and $M\geq 2$. In this paper, we consider the case $M=2$ only.} It holds that
\begin{equation}\label{eqn:evaluation2ways}
 \mathbb{E}[P]\approx    \mathbb{E}[\hat{P}_K]=\mathbb{E}[\hat{P}_0]+\sum_{k=1}^K \mathbb{E}[\hat{P}_{k}-\hat{P}_{k-1}].
\end{equation}
A conventional way to evaluate $\mathbb{E}[P]$ is via \eqref{eqn:evaluation2ways} by constructing a Monte-Carlo (MC) estimator with $N$ independent and identically distributed (iid) samples to directly evaluate $\mathbb{E}[\hat{P}_K]$ by the (unbiased) sum $\hat{\hat{P}}_K:=N^{-1}\sum_{i=1}^N g\big(X^{(i)}_{h_K}(T)\big)$, where $X^{(i)}_{h_K}$ represents the $i$th realization of the numerical scheme with stepsize $h_K$. This results in two types of errors: the variance of the MC estimator,  $\mathbb{E}\big[\big(\hat{\hat{P}}_K-\mathbb{E}[\hat{P}_K]\big)^2\big]$, and its squared bias, $\big(\mathbb{E}[g(X(T))]-\mathbb{E}[\hat{P}_K]\big)^2$. Assuming a bias of order $h_K$ and a uniformly bounded payoff variance, at a given mean square error level $\epsilon^2$, the computational cost is $\mathcal{O}(\epsilon^{-3})$, proportional to $Nh_{K}^{-1}$, with $N=\mathcal{O}(\epsilon^{-2})$ and $h_K=\mathcal{O}(\epsilon)$ \cite{EfficientMC}.

Alternatively, let $Z_0$ be the MC estimator for $\mathbb{E}[\hat{P}_0]$ with $N_0$
 samples and $Z_k$ be the MC estimator for $\mathbb{E}[\hat{P}_{k}-\hat{P}_{k-1}]$ with $N_k$ samples such that
 \begin{equation}\label{eqn:Yl}
     Z_k=\frac{1}{N_k} \sum_{i=1}^{N_k} \big(\hat{P}_{k}^{(i)}-\hat{P}_{k-1}^{(i)}\big)=\frac{1}{N_k} \sum_{i=1}^{N_k} \left(g\big(X^{(i)}_{h_k}(T)\big)-g\big(X^{(i)}_{h_{k-1}}(T)\big)\right).
 \end{equation}
Based on \eqref{eqn:evaluation2ways}, we define the \emph{MLMC estimator} for $\mathbb{E}[P]$ by $Z:=\sum_{k=0}^K Z_k$. In the implementation, the Wiener process realisation generated on the finer grid with stepsize $h_k$ is reused on the coarser grid with stepsize $h_{k-1}$. Consequently, the pair $\big(\hat{P}^{(i)}_k,\hat{P}^{(i)}_{k-1}\big)$ of $Z_k$ is constructed using the same realisation of the Wiener process. The MLMC estimator $Z$ has a computational cost proportional to $\sum_{k=0}^K N_k 2^k$. By wisely choosing a large number of samples on coarser grids and fewer samples on finer grids, the total computational cost required to achieve
a prescribed accuracy can be reduced as follows.
 \begin{theorem}[Complexity Theorem in \cite{giles2008}] \label{thm:complexity}
Let $P$ denote a functional of the solution of a general SDE driven by a given Brownian path $W(t)$ and let $\hat{P}_k$
denote the corresponding approximation using a numerical discretization with timestep $h_k =M^{-k}T$. 

If there exist independent estimators $Z_k$ based on $N_k$ Monte Carlo samples ($k \geq 0$), and positive constants $\rho\geq 0.5$, $\beta$, $c_1$ and $c_2, c_3$ such that
\begin{enumerate}
    \item $|\mathbb{E}[P-\widehat{P}_k]|
    \leq c_1 h_k^{\rho}$, where $h_k$ is the step size for $\widehat{P}_k$;
    \item $Z_k$ is unbiased for $\mathbb{E}[\hat{P}_{0}]$ ($k=0$) or  $\mathbb{E}[\hat{P}_{k}-\hat{P}_{k-1}]$ ($k\geq 1$); 
    \item $\text{Var}(Z_k)\leq c_2 N_k^{-1} h_k^\beta$;
    \item $C_k\leq c_3 N_k h_k^{-1}$, where $C_k$ the computational complexity of $Z_k$,
 \end{enumerate}
then for every $0<\epsilon<e^{-1}$ one can choose $K\geq 0$ and positive integers
$N_k$ so that $Z=\sum_{k=0}^{K} Z_k$ satisfies $\mathbb{E}\lvert Z-\mathbb{E}P\rvert^2 \leq \epsilon^2$,
with computational cost bounded, for some $c_4>0$ independent of $\epsilon$, by
\[
\mathcal{C}\leq
\begin{cases}
c_4\epsilon^{-2}, & \beta>1,\\[4pt]
c_4\epsilon^{-2}(\log(\epsilon))^2, & \beta=1,\\[4pt]
c_4\epsilon^{-2-(1-\beta)/\rho}, & 0<\beta<1.
\end{cases}
\]

In particular, one may choose
\[
K=
\max\left\{
0,\,
\left\lceil
\frac{\log\!\left(\sqrt{2}c_1T^\rho/\epsilon\right)}
{\rho\log M}
\right\rceil
\right\},
\]
and
\[
N_k=
\begin{cases}
\left\lceil
2\epsilon^{-2}c_2T^{(\beta-1)/2}
\left(1-M^{-(\beta-1)/2}\right)^{-1}
h_k^{(\beta+1)/2}
\right\rceil,
& \beta>1,
\\[8pt]
\left\lceil
2\epsilon^{-2}(K+1)c_2h_k
\right\rceil,
& \beta=1,
\\[8pt]
\left\lceil
2\epsilon^{-2}c_2h_K^{(\beta-1)/2}
\left(1-M^{-(1-\beta)/2}\right)^{-1}
h_k^{(\beta+1)/2}
\right\rceil,
& 0<\beta<1.
\end{cases}
\]
 
\end{theorem}

 \subsection{MLMC over infinite time horizon}\label{sec:mlmcinfinite}
 
 Consider the SDE~\eqref{eqn:SDEspecial} with solution $X$ and initial condition $X(0)=X_0$, which admits a unique invariant measure $\pi$. The MLMC method can be generalized to approximate expected functionals of the invariant measure of \eqref{eqn:SDEspecial}. For a Lipschitz function $g:\mathbb{R}^d\to \mathbb{R}$, the target is to approximate $$\pi(g):=\int_{\mathbb{R}^d} g(x)\pi(\rd x)$$ using a numerical approximation $X_h$ with stepsize $h$. 
 
 Conventionally, this is achieved by choosing a sufficiently large time horizon $T$
and applying Monte Carlo simulation to estimate $\mathbb{E}[g(X(T))]$ as an
approximation of $\pi(g)$. This approach introduces three sources of error: the truncation error $|\mathbb{E}[g(X(T))]-\pi(g)|$, the variance of the MC estimator and the bias induced by the numerical discretisation. Note that, under Assumption \ref{ass:strong_monotone}, the truncation error decays at an exponential rate, i.e., $\mathcal{O}(e^{-LT})$. This exponential decay follows from a standard ergodicity result for \eqref{eqn:SDEspecial} which we recall
below for completeness.
 \begin{prop}\label{prop:exponential}
 Consider the ergodic SDE \eqref{eqn:SDEspecial} under Assumption \ref{ass:strong_monotone}.
Let $X^{s,t}(x,\omega)$ denote its solution at time $t$ with starting time $s\in[0,\infty)$
and initial condition $x\in\mathbb{R}^d$, driven by the same Brownian path $\omega$.
Let $\pi$ denote its invariant measure. Then, for any $T\ge 0$ and any square-integrable
initial conditions $X_0,Y_0$ that are $\mathcal F_0$-measurable,
 $$\|X^{0,T}(X_0,\omega)-X^{0,T}(Y_0,\omega)\|\leq e^{-LT}\|X_0-Y_0\|.$$
Moreover, for 1-Lipschitz functions $g:\mathbb{R}^d\to \mathbb{R}$, it holds that
$$\sup_{\text{Lip}(g)\le1}\left|
\pi(g)-\mathbb{E}\bigl[g(X^{0,T}(X_0))\bigr]
\right|
\le e^{-LT}\mathcal{W}_1\bigl(\mathcal{L}(X_0),\pi\bigr),$$
where $\mathcal{W}_1(\cdot,\cdot)$ is the 1-Wasserstein distance.
 \end{prop}
\begin{rmk}
    For the unique solution of \eqref{eqn:SDEspecial}, we write $X(t)$ for
the solution at time $t$ starting from the initial condition $X_0$ at time $0$. When emphasising the flow property, we alternatively use the notation
$X^{0,t}(X_0,\omega)$. Whenever no ambiguity arises, we use these notations interchangeably. The same convention applies to the numerical approximation.
We write $X_h(t)$ for the value at time $t$ of the numerical scheme with step size $h$,
and $X^{0,t}_h(X_0,\omega)$ to explicitly indicate the dependence on the initial condition
and the underlying realisation.
\end{rmk}

To construct an MLMC estimator for $\pi(g)$ over an infinite time horizon, we introduce an increasing sequence of terminal times $\{T_k\}_{k\geq 0}$ such that $T_k \uparrow \infty$ as $k$ increases. The level-dependent terminal times $T_k$ are introduced to balance two sources of bias simultaneously: the discretisation error and the truncation error toward the invariant measure. In particular, while smaller step sizes reduce the discretisation error, one must also let the simulation time increase with the level so that the truncation error from stopping at time $T_k$ decays at a comparable rate.

By ergodicity, $\pi(g)=\lim_{k\to\infty}\mathbb{E}[g(X(T_k))]$, and 
for a finite truncation level $K$ we approximate $\pi(g)$ by
$\mathbb{E}[g(X(T_K))]$.
Using the telescoping identity, we obtain
\begin{align*}
\mathbb{E}[g(X(T_K))]
&= \sum_{k=1}^{K}
\mathbb{E}\big[g(X(T_k)) - g(X(T_{k-1}))\big]
+ \mathbb{E}[g(X(T_0))].
\end{align*}
Replacing the exact solution by its numerical counterpart yields 
\begin{align}\label{eqn:telescope}
 \begin{split}
    \mathbb{E}[g(X(T_K))]&\approx\sum_{k=1}^{K}\left(\mathbb{E}[g(X_{h_k}(T_k))-g(X_{h_{k-1}}(T_{k-1}))]\right)+\mathbb{E}[g(X_{h_0}(T_0))]\\
   &=\sum_{k=1}^{K}\mathbb{E}[\hat{P}_k-\hat{P}_{k-1}]+\mathbb{E}[\hat{P}_0],
 \end{split}
 \end{align}
here $\widehat{P}_k = g\bigl(X_{h_k}(T_k)\bigr)$ and
$h_k = h_0 2^{-k}$, $h_0 \in (0,1)$.
Direct coupling remains possible for different terminal times, but it need not
give a decaying variance. The next proposition identifies a specific
obstruction.

\begin{prop}[Obstruction for the direct coupling]
\label{prop:direct_coupling_tradeoff}
Let $X$ be the solution of \eqref{eqn:SDEspecial} under
Assumption~\ref{ass:strong_monotone}, and let $\pi$ be its invariant measure.
Let $g:\mathbb{R}^d\to\mathbb{R}$ be continuous and square-integrable
with respect to $\pi$. Let $h_k=h_0 2^{-k}$ with $h_0\in(0,1)$, and let
$T_k\uparrow\infty$. Set $\Delta T_k:=T_k-T_{k-1}$.
Under the direct coupling, the fine and coarse trajectories start from the
same initial value and use the same Brownian path on $[0,T_{k-1}]$.
Only the fine trajectory is continued on $[T_{k-1},T_k]$.

Suppose that $\Delta T_{k_j}\to\delta\in(0,\infty)$ along a subsequence.
Let $Y$ be a stationary solution of \eqref{eqn:SDEspecial} and assume that
\begin{equation}\label{eqn:nondegenerate}
    v_\delta:=\operatorname{Var}\bigl(g(Y(\delta))-g(Y(0))\bigr)>0.
\end{equation}
Set $D_k:=g(X(T_k))-g(X(T_{k-1}))$.
Assume that $\{|D_{k_j}|^2\}_{j\geq1}$ is uniformly integrable and that,
under the direct coupling with the exact solution,
\begin{equation*}
    \|\widehat P_{k_j}-g(X(T_{k_j}))\|_2
    +\|\widehat P_{k_j-1}-g(X(T_{k_j-1}))\|_2
    \longrightarrow 0.
\end{equation*}
Then
\begin{equation*}
    \lim_{j\to\infty}
    \operatorname{Var}\bigl(\widehat P_{k_j}-\widehat P_{k_j-1}\bigr)
    =v_\delta>0.
\end{equation*}
Consequently, no bound of the form
$\operatorname{Var}(\widehat P_k-\widehat P_{k-1})\leq C h_k^\beta$
can hold for all sufficiently large $k$ with $\beta>0$ and $C$ independent of $k$.
\end{prop}

For the terminal times in \eqref{eq:terminal-time}, we have
$\Delta T_k=\tau\log(2)/(2L)>0$ for every $k\geq1$.
If \eqref{eqn:nondegenerate} holds at this lag and the integrability and
consistency assumptions hold for the full sequence, we may take $k_j=j$.
The variance of the direct level difference then converges to a positive limit.
We therefore use an equal-in-law copy of the coarse approximation on
the common final interval $[T_k-T_{k-1},T_k]$. This preserves the
telescoping identity in expectation and allows contraction to control
the discrepancy between the two initial states.

\begin{lemma}\label{lem:variance}
Under Assumptions \ref{ass:strong_monotone}--\ref{ass:initial}, let a time-homogeneous numerical scheme satisfy 
\begin{equation*}
    \sup_{t\geq0}\|X_h(t)-X(t)\|_2\leq Ch^\nu
\end{equation*}
for $\nu>0$ and every stepsize $h$ in the hierarchy. Choose
\begin{equation}
T_k
:=
\frac{\tau}{2L}
\bigl(k\log(2)-\log(h_0)\bigr)
\label{eq:terminal-time}
\end{equation}
for $\tau>1$ and $h_0\in(0,1)$. With the shifted synchronous coupling, for every $k\geq1$,
$$\mathbb{E}[\hat{P}_k-\hat{P}_{k-1}]=\mathbb{E}[\hat{P}_k-\hat{P}_{k-1}^{k-1,k}] \text{ and }\text{Var}(\hat{P}_k-\hat{P}_{k-1}^{k-1,k})\leq C h_k^{2\nu \wedge \tau},$$
    where $h_k:=h_0 2^{-k}$ with $h_0\in (0,1)$, $\hat{P}_k=g\big(X_{h_k}(T_k)\big)$, $\hat{P}_{k-1}^{k-1,k}:=g\big(X^{T_k-T_{k-1},T_k}_{h_{k-1}}(X_0)\big)$  as the approximation over $[T_k-T_{k-1},T_k]$ with initial condition $X_0$ at $T_k-T_{k-1}$, and $g$ is globally Lipschitz continuous.
\end{lemma}

The proof is postponed to Appendix \ref{append:A}. 

Since the terminal time $T_k$ varies with the level, the usual MLMC correction $\hat P_k-\hat P_{k-1}$ is not naturally coupled over a common time interval. For this reason, we introduce the auxiliary quantity $\hat P_{k-1}^{k-1,k}$, which rewrites the coarse approximation on the shared final window $[T_k-T_{k-1},\,T_k]$. This preserves the telescoping identity at the level of expectations,
$\mathbb{E}[\hat P_k-\hat P_{k-1}]
=
\mathbb{E}[\hat P_k-\hat P_{k-1}^{k-1,k}],$
while providing a coupling for which the variance can be estimated sharply. 
The choice of
$T_k$
ensures that the exponential contraction term satisfies $e^{-2LT_k}=h_k^\tau$, so that the truncation error is matched to the discretisation scale. As a result, one obtains
$$\operatorname{Var}\bigl(\hat P_k-\hat P_{k-1}^{k-1,k}\bigr)\le C h_k^{2\nu\wedge\tau}.$$
The shifted coupling gives variance decay also when $\nu \leq 1/2$;
the regime $\beta > 1$ requires $\nu > 1/2$ and $\tau > 1$.

\begin{align}\label{eqn:Zbar}
\begin{split}
        &\mathbb{E}\big[g\big(X_{h_k}(T_k)\big)-g\big(X_{h_{k-1}}(T_{k-1})\big)\big]\\
    &\quad=\mathbb{E}\big[g\big(X^{0,T_{k}}_{h_{k}}(X_0)\big)-g\big(X_{h_{k-1}}^{0, T_{k-1}}(X_0)\big)\big]\\
&\quad=\mathbb{E}\big[g\big(X^{0,T_{k}}_{h_{k}}(X_0)\big)-g\big(X_{h_{k-1}}^{T_{k}-T_{k-1},T_{k}}(X_0)\big)\big]\\
    &\quad\approx  \frac{1}{N^{k}} \sum_{i=1}^{N_k} \left(g\big(X^{0,T_{k}}_{h_{k}}(X_0,\omega^{(i)})\big)-g\big(X_{h_{k-1}}^{T_{k}-T_{k-1},T_{k}}(X_0,\omega^{(i)})\big)\right)=:\bar{Z}_k,
\end{split}
\end{align}

where we use the notation $\bar{Z}$ instead of $Z$ in the infinite time horizon case, and $\omega^{(i)}$ represents the $i$th realisation.
For random initial data, each realisation includes an independent copy of $X_0$, shared within its fine--coarse pair; distinct samples and levels are independent. For a fixed-step scheme, the following pathwise composition is used when $T_k-T_{k-1}$ lies on the fine grid, as ensured by the common-grid rounding in Section~\ref{sec:polygonalmlmc}.
In this construction, the fine trajectory is evolved independently over $[0,T_k-T_{k-1}]$, while over $[T_k-T_{k-1},T_k]$ both the fine and coarse trajectories are driven by the same Brownian increments:
\begin{align}\label{eqn:gYl}
    \begin{split}
       &g\Big(X^{0,T_{k}}_{h_{k}}(X_0,\omega^{(i)})\Big)-g\Big(X_{h_{k-1}}^{T_{k}-T_{k-1},T_{k}}(X_0,\omega^{(i)})\Big)\\
       &=g\Big(X^{T_{k}-T_{k-1},T_{k}}_{h_{k}}\big(X^{0,T_{k}-T_{k-1}}_{h_{k}}(X_0,\omega^{(i)}),\omega^{(i)}\big)\Big)-g\Big(X_{h_{k-1}}^{T_{k}-T_{k-1},T_{k}}(X_0,\omega^{(i)})\Big).      
    \end{split}
\end{align}

Comparing the implementation of $\bar Z_k$ in \eqref{eqn:gYl} with the
finite-horizon MLMC estimator $Z_k$, we observe two key differences:
\begin{enumerate}
    \item in the infinite-horizon setting, the fine and coarse trajectories
over $[T_k-T_{k-1},T_k]$ start from different initial conditions, whereas
in the finite-horizon case both trajectories evolve over the same time
interval with a common initial condition;
    \item the variance constant $c_2$ in the finite-horizon complexity bound may
depend on the terminal time $T$, whereas in the infinite-horizon setting
we require a uniform variance bound for $\bar Z_k$ that is independent of
$T_k$, since $T_k$ may grow arbitrarily large.
\end{enumerate}

\subsubsection{The complexity analysis}\label{sec:complexity}
As we consider varying terminal time $T_k$ for $h_k$, the complexity analysis is somehow different from Theorem \ref{thm:complexity} but the proof is similar so we postpone it to Appendix \ref{append:A}.

  \begin{theorem}[Complexity Theorem] \label{thm:complexity1} Let $h_k = h_0 2^{-k}$, $h_0 \in (0,1)$, and choose $T_k$ as in \eqref{eq:terminal-time},
with $\tau > 1$. Let the scalar target be $Q = \pi(g)$ and let
$\widehat{P}_k$ denote its numerical approximation at time $T_k$.
Suppose independent level estimators $\bar{Z}_k$ based on $N_k$ samples
satisfy the following conditions for constants
$\rho \geq 1/2$, $\beta$, $c_1,c_2,c_3 > 0$
independent of $k$ and $T_k$:

\begin{enumerate}
    \item $| Q - \mathbb{E}[\widehat{P}_k] |\leq c_1 h_k^\rho;$
    \item $\bar{Z}_k$ is an unbiased estimator of $\mathbb{E}[\hat{P}_{0}]$ ($k=0$) or $\mathbb{E}[\hat{P}_{k}-\hat{P}_{k-1}]$ ($k\geq 1$); 
    \item $\text{Var}(\bar{Z}_k)\leq c_2 N_k^{-1} h_k^\beta$ and $c_2$ independent of time $T_k$;
    \item $C_k\leq c_3 N_k h_k^{-1}T_k$, where $C_k$ denotes the computational cost of $\bar{Z}_k$, and $c_3$ independent of time $T_k$,
 \end{enumerate}
 then for every $0<\epsilon<e^{-1}$ one can choose $K\geq 0$ and positive integers
$N_k$ such that $\bar{Z}=\sum_{k=0}^{K}\bar{Z}_k$ satisfies
$\mathbb{E}[|\bar{Z}-Q|^2]\leq\epsilon^2$, with the following computational cost bounds:

 \begin{equation*}
    \mathcal{C}\leq\left\{
\begin{array}{ll}
 c_4 \epsilon^{-2}|\log(\epsilon)|, & \beta>1; \\
c_4 \epsilon^{-2}|\log(\epsilon)|^3, & \beta=1; \\
c_4 \epsilon^{-2-(1-\beta)/\rho}|\log(\epsilon)|, & 0<\beta<1.
\end{array}
\right.
 \end{equation*}
One may take $
K
=
\max\left\{
0,\,
\left\lceil
\frac{\log\!\left(\sqrt{2}\,c_1 h_0^\rho/\epsilon\right)}
{\rho\log 2}
\right\rceil
\right\}$
 
 and 
  \begin{equation*}
    N_k=\left\{
\begin{array}{ll}
 \lceil 2\epsilon^{-2} c_2 (1-2^{-(\beta-1)/2})^{-1}h_k^{(\beta+1)/2}\rceil, & \beta>1; \\
\lceil 2\epsilon^{-2} (K+1)c_2 h_k\rceil, & \beta=1; \\
\lceil 2\epsilon^{-2} c_2 h_K^{(\beta-1)/2} (1-2^{(\beta-1)/2})^{-1}h_k^{(\beta+1)/2}\rceil, & 0<\beta<1.
\end{array}
\right.
 \end{equation*}

 \end{theorem}
 The same conclusion holds for the common-grid rounded horizons of Section~\ref{sec:polygonalmlmc}, provided the stated bias, variance and cost conditions hold for those horizons. Here $c_1,c_2,c_3$ are uniform in the terminal times, while the cost per sample
grows like $T_k h_k^{-1}$. The displayed allocation gives sufficient complexity
bounds; it is not claimed to be cost-optimal for time-dependent sample costs.

\begin{rmk}
    We compare the complexity of $\bar{Z}$ constructed in Theorem \ref{thm:complexity1} to that of a standard MC estimator, denoted by $\bar{\bar Z}:=N^{-1}\sum_{i=1}^N g\big(X^{(i)}_{h_K}(T_K)\big)$, up to the same time $T_K$ on the finest stepsize $h_K$ at the same accuracy level, where $N$ is to be determined. As discussed in \cite{giles2008}, there exist constants $c_5, c_6>0$ such that $\text{Var}(\bar{\bar Z})<c_5 N^{-1}$ and the computational cost of $\bar{\bar Z}$ is bounded by $c_6 N T_K h_K^{-1}$. One may verify that we may set $N=\lceil 2c_5\epsilon^{-2} \rceil$ to achieve an accuracy level $\epsilon^2$. In this case,  the computational complexity of level $ \mathcal{O}\big(\epsilon^{-2-1/\rho}|\log(\epsilon)|\big)$ is required if one takes into consideration the bound of $h_K^{-1}< \mathcal{O}(\epsilon^{-1/\rho})$ shown in the proof of Theorem \ref{thm:complexity1}, see Appendix \ref{append:A}. 
\end{rmk}

\subsection{A MLMC estimator for polygonal Euler}\label{sec:polygonalmlmc}
In this subsection, we specialise the construction of Section~\ref{sec:mlmcinfinite} to the pEuler
scheme \eqref{eqn:polygonalEuler}, retaining the preceding notation. Assume
$X_0 \in L^{p_0}$ with $p_0 \geq \frac{q}{\alpha} + 2(q+1),$
take $h_k = h_0 2^{-k}$ with $h_0 \leq h^*$, and choose
\[
T_k
=
\frac{\tau}{2L}
\bigl(k\log 2 - \log h_0\bigr),
\qquad
\tau > 1,
\]
exactly as in \eqref{eq:terminal-time} and Theorem \ref{thm:complexity1}. Then $h_k \downarrow 0$ and
$T_k \uparrow \infty$. For the implementation, horizons are aligned as described
below.

The estimator is simulated up to the finest terminal time. To align the implementation
with the nested grids, replace $T_k$ by
$\widetilde{T}_k
=
h_0
\left\lceil
\frac{T_k}{h_0}
\right\rceil $
for every level. Then $
0 \leq \widetilde{T}_k - T_k < h_0,$
so the exponential bounds and $O(k+1)$ cost remain valid with changed constants.
In the following implementation formulas and Algorithm~\ref{alg:MLMC}, write $T_k$ for these
aligned times.

The coupling follows Section~\ref{sec:mlmcinfinite}. Fix $k \geq 1$ and
$h_{k-1} = 2h_k$. The shared interval contains an even number of fine steps,
and the initial fine-only interval is also on the grid:
\[
J_k
=
\frac{T_{k-1}}{h_k}
\in 2\mathbb{N}_0,
\qquad
n_k
=
\frac{T_k - T_{k-1}}{h_k}
\in \mathbb{N}_0.
\]
The same aligned $T_k$ must define both the standalone level and its appearances
in coupled corrections.

Thus, $n_k$ is the number of fine steps used to evolve the fine trajectory over $[0,T_k-T_{k-1}]$, while $J_k$ is the number of fine steps on the shared interval $[T_k-T_{k-1},T_k]$, corresponding to $J_k/2$ coarse steps.

Recall the notation $\xi_j^h$ for standard normal and the one-step solver $\Phi$ defined in \eqref{eqn:onestep}. For the $i$th realisation, we define by induction, for $j\in \{0,1,\ldots, J_k/2-1 \}$,
$$X^{0,T_k-T_{k-1}+2(j+1)h_k}_{h_{k}}(X_0,\omega^{(i)})=\Phi_{h_{k},\big(\xi^{h_k}_{2j+1+n_k}\big)^{(i)}}\Big(\Phi_{h_k,\big(\xi^{h_k}_{2j+n_k}\big)^{(i)}}\big(X^{0,T_k-T_{k-1}+2jh_k}_{h_{k}}(X_0,\omega^{(i)})\big)\Big),$$
which corresponds to the evaluation on $\Pi^{h_{k-1}}$ of the numerical trajectory at the finer stepsize $h_k$, and 
$$X^{T_k-T_{k-1},T_k-T_{k-1}+(j+1)h_{k-1}}_{h_{k-1}}(X_0,\omega^{(i)})=\Phi_{h_{k-1},\big(\bar{\xi}^{h_{k-1}}_{j}\big)^{(i)}}\big(X^{T_k-T_{k-1},T_k-T_{k-1}+jh_{k-1}}_{h_{k-1}}(X_0,\omega^{(i)})\big)$$
the evaluation on $\Pi^{h_{k-1}}$ of the numerical trajectory at the coarser stepsize $h_{k-1}$. Note that 
\[
\frac{
\xi_{2j+n_k}^{h_k} + \xi_{2j+1+n_k}^{h_k}
}{
\sqrt{2}
}
\sim N(0,I_d),
\]
we can use it for the random source $\bar{\xi}^{h_{k-1}}_{j}$ (see the coarse-increment construction in Algorithm \ref{alg:MLMC}). 

For each level $k$ and sample $\ell$, draw an independent copy
$X_0^{(k,\ell)}$ of $X_0$, independently of the Brownian increments.
For $k\geq1$, use this same copy for the initial fine trajectory and
for the coarse trajectory started at $T_k-T_{k-1}$.
Initial values and driving noises are independent across levels and samples.
The formulas above suppress the indices on the within-pair initial copy.
\begin{algorithm}
\caption{The pEuler-based MLMC estimator for $\pi(g)$ of SDE \eqref{eqn:SDEspecial}.}
\label{alg:MLMC}
\begin{algorithmic}[1]
\State \textbf{input:}  $b$, the drift function; $\sigma$, the scalar diffusion; $X_0\in L^{p_0}(\Omega, \mathbb{R}^d)$, the random initial condition;
\State \hspace{1.1cm} $K$, the finest level index;
\State \hspace{1.1cm} $h_k$, the stepsize of each level $k\in  \{0,1,\ldots, K\}$;
\State \hspace{1.1cm} $T_k$, time horizon length of each level $k\in  \{0,1,\ldots, K\}$;
\State \hspace{1.1cm} $N_k$, sample size of each level $k\in  \{0,1,\ldots, K\}$.
\State \textbf{output:} $\bar Z$, the approximation of $\pi(g)$.
\State \textbf{initialization}: $\bar Z=0$ and $\bar Z_k=0$ for $k\in\{0,1,\ldots,K\}$.
\For {$\ell=1,\cdots, N_0$ (the number of iterations)}
\State set $n_0 = T_0/h_0 \in \mathbb{N}$ (aligned horizon);
\State draw $X_0^{(0,\ell)}$ and independent standard normal samples $\big\{\big(\xi^{h_0}_j\big)^{(\ell)}\big\}_{j=0}^{n_0-1}$;
\State starting from $X^{(0,\ell)}_0$, successively apply
$\Phi_{h_0,(\xi^{h_0}_j)^{(\ell)}}(\cdot)$ defined in \eqref{eqn:dynamics} for $j=0,\dots,n_0-1$ to obtain
$X^{0,T_0}_{h_0}(X^{(0,\ell)}_0,\omega^{(\ell)})$;
\State set $\bar Z _0=\bar Z _0+ \frac{1}{N_0}g\Big(X^{0,T_0}_{h_0}(X^{(0,\ell)}_0,\omega^{(\ell)})\Big)$;
\EndFor \\
set $\bar Z=\bar Z+\bar Z_0$;
\For {$k=1,\cdots, K$ (the number of levels)}
\State \textbf{initialization}: $J_k$;
\State set $n_k = \frac{T_k - T_{k-1}}{h_k} \in \mathbb{N}_0$; 
\State set $J_k = \frac{T_{k-1}}{h_k} \in 2\mathbb{N}_0$
for the aligned shared interval; 
\For {$\ell=1,\cdots, N_k$ (the number of iterations)}
\State draw $X_0^{(k,\ell)}$ and independent standard normal samples $\big\{\big(\xi^{h_k}_i\big)^{(\ell)}\big\}_{i=0}^{n_k+J_k-1}$;
\State starting from $X_0^{(k,\ell)}$, successively apply
$\Phi_{h_k,(\xi^{h_k}_i)^{(\ell)}}(\cdot)$ defined in \eqref{eqn:dynamics} for $i=0,\dots,n_k+J_k-1$
to obtain $X^{0,T_k}_{h_k}(X_0^{(k,\ell)},\omega^{(\ell)})$;
\State set $\big(\bar{\xi}^{h_{k-1}}_j\big)^{(\ell)}=\frac{1}{\sqrt{2}}\Big(\big({\xi}^{h_k}_{n_k+2j}\big)^{(\ell)}+\big({\xi}^{h_k}_{n_k+2j+1}\big)^{(\ell)}\Big)$ for $j\in \{0,1,\ldots,J_k/2-1\}$;
\State starting from $X_0^{(k,\ell)}$, successively apply
$\Phi_{h_{k-1},(\bar\xi^{h_{k-1}}_j)^{(\ell)}}(\cdot)$ defined in \eqref{eqn:dynamics} for
$j=0,\dots,J_k/2-1$ to obtain
$X^{T_k-T_{k-1},T_k}_{h_{k-1}}(X_0^{(k,\ell)},\omega^{(\ell)})$;
\State set $\bar Z _k=\bar Z _k+ \frac{1}{N_k}\Big(g\Big(X^{0,T_k}_{h_k}(X_0^{(k,\ell)},\omega^{(\ell)})\Big)-g\Big(X^{T_k-T_{k-1},T_k}_{h_{k-1}}(X_0^{(k,\ell)},\omega^{(\ell)})\Big)\Big)$,
\EndFor \\
set $\bar Z=\bar Z+\bar Z_k$;
\EndFor
\State \textbf{return}: $\bar Z$.
\end{algorithmic}
\end{algorithm}

We are now in a position to verify that the pEuler-based MLMC estimator satisfies the assumptions of Theorem~\ref{thm:complexity1}, and hence to derive the corresponding complexity bound.
\begin{cor}\label{cor:complexity}
Let Assumptions \ref{ass:strong_monotone}--\ref{ass:initial} hold with $p_0 \geq \frac{q}{\alpha} + 2(q+1),$
and let $g$ be globally Lipschitz. Take
$h_k = h_0 2^{-k}$ with $h_0 \leq h^*$ and $T_k$ as in \eqref{eq:terminal-time},
or its common-grid rounding above. Set $\widehat{P}_k = g\bigl(X_{h_k}(T_k)\bigr).$
For the independent estimators \eqref{eqn:Zbar}, the conditions of Theorem~\ref{thm:complexity1} hold
with target $Q=\pi(g)$, $\rho=1/2$, $\beta=1$, and positive constants
$c_1,c_2,c_3$:

\begin{enumerate}
    \item $|\pi(g)-\mathbb{E}[\widehat{P}_k]|
\leq c_1 h_k^{1/2}.$
    \item $\bar Z _k$ is unbiased for $\mathbb{E}[\hat{P}_{0}]$ ($k = 0$) or  $\mathbb{E}[\hat{P}_{k}-\hat{P}_{k-1}]$ ($k \geq 1$); 
    \item $\text{Var}(\bar Z _k)\leq c_2 N_k^{-1} h_k^\beta$;
    \item $C_k\leq c_3 N_k h_k^{-1}T_k$, where $C_k$ the computational complexity of $\bar Z _k$,
 \end{enumerate}
\end{cor}
If, in addition, Assumption~\ref{ass:jacobian_growth} holds, then
Theorem~\ref{thm:convergenceratestronger} yields the variance exponent
$\beta=\bar p\wedge\tau$, where $\bar p$ is defined in that theorem.


\begin{proof}
Unbiasedness follows from equality of the coarse marginal laws; the cost follows
by counting steps. By Proposition~\ref{prop:exponential} and Theorem \ref{thm:convergencerate},
\[
\begin{aligned}
\left|\pi(g)-\mathbb{E}[\widehat{P}_k]\right|
&\leq
\left|\pi(g)-\mathbb{E}[g(X(T_k))]\right|
+
\left|\mathbb{E}\!\left[g(X(T_k))-g(X_{h_k}(T_k))\right]\right|
\\
&\leq
C\left(e^{-LT_k}+h_k^{1/2}\right)
\leq
C h_k^{1/2},
\end{aligned}
\]
since $\tau>1$. This is a Lipschitz bias bound obtained from strong error; no
separate weak order-one theorem is assumed.

The bias estimate uses $e^{-LT_k}\leq h_k^{\tau/2},$
also after upward rounding. For $k\geq 1$, Theorem \ref{thm:convergencerate} and Lemma \ref{lem:variance} give
\[
N_k \operatorname{Var}(\bar{Z}_k)
\leq
\mathbb{E}\left|
\widehat{P}_k-\widehat{P}_{k-1}^{\,k-1,k}
\right|^2
\leq
C h_k.
\]
At level zero, a finite variance follows from the moment bound and is absorbed
into $c_2$. 
Under Assumption~\ref{ass:jacobian_growth}, Theorem~\ref{thm:convergenceratestronger} and the same argument give
$\beta=\bar{p}\wedge\tau$; the special value $2\wedge\tau$ requires $p_0\geq \frac{2q}{\alpha}+2(q+1).$
\end{proof}

\subsection{An extension of MLMC estimator to non-global Lipschitz functional}\label{ssec:mlmc_polynomial}
In this subsection, inspired by the strategy of Giles, Higham and Mao~\cite{giles2009analysing}, we consider MLMC estimator over infinite horizon considered in Section \ref{sec:mlmcinfinite} under the relaxed condition on 
$g:\mathbb{R}^d\to\mathbb{R}$: 
\begin{equation}\label{eqn:gpolynomial}
 |g(x)-g(y)|
 \leq
 C_g\bigl(1+|x|^r+|y|^r\bigr)|x-y|,
 \qquad x,y\in\mathbb{R}^d, 
\end{equation}
for some $r\geq 0$. We further assume there exist some conjugate exponents $s,s'>1$ with
$1/s+1/s'=1$ such that $r$ satisfies
\begin{equation}\label{eqn:rcond}
 2rs\leq p_0,
 \qquad
 r+1\leq p_0,
 \qquad
 2s'<\frac{p_0}{q+1},
\end{equation}
where $q$ is the polynomial-growth exponent appearing in
Assumption~\ref{ass:polynomial_growth}.

The following Lemma addresses the well-posedness of $\pi(g)$ under the local Lipschitz condition \eqref{eqn:gpolynomial} and part of \eqref{eqn:rcond}, with the proof delayed to Appendix \ref{append:A}.

\begin{lemma}\label{lem:inv_exist}
Let Assumptions~\ref{ass:strong_monotone} and
\ref{ass:polynomial_growth} hold, and assume that
$X_0\in L^{p_0}(\Omega,\mathbb{R}^d)$ for some $p_0\geq2$.
Then the solution $X$ of \eqref{eqn:SDEspecial}, with $X(0)=X_0$, satisfies
\begin{equation*}
    \sup_{t\geq0}\mathbb{E}\bigl[|X(t)|^{p_0}\bigr]<\infty.
\end{equation*}

Moreover, its invariant measure $\pi$ satisfies
\begin{equation*}
    \int_{\mathbb{R}^d}|x|^{p_0}\,\pi(\mathrm{d}x)<\infty.
\end{equation*}

Consequently, $\pi(g)$ is well-defined for $g$ satisfying
\eqref{eqn:gpolynomial} if $r+1\leq p_0$.
\end{lemma}

The setting of this subsection is identical to that of
Sections~\ref{sec:mlmcinfinite} and~\ref{sec:polygonalmlmc}, including the
level-dependent terminal times, the coupling construction, and the definition
of the pEuler-based MLMC estimator. We therefore retain the notation introduced
there and do not repeat the full construction. The only change is in the
assumption on the test function $g$. This requires
replacing the direct Lipschitz estimates by arguments based on
H\"older's inequality, temporal-uniform moment bounds, and the
uniform-in-time strong convergence of the pEuler scheme.

In what follows, we first prove the analogue of Lemma~\ref{lem:variance} for
locally Lipschitz $g$. We then state the corresponding MLMC
complexity result, which mirrors Theorem~\ref{thm:complexity1} with modified
bias and variance rates. The proofs of Lemma \ref{lem:gpoly_variance} and Corollary \ref{cor:gpoly_mlmc} are deferred to Appendix \ref{append:A}.

\begin{lemma}\label{lem:gpoly_variance}
Assume the hypotheses of Lemma~\ref{lem:inv_exist}, \eqref{eqn:gpolynomial}, and a time-homogeneous numerical scheme with the
shifted coupling of Lemma~\ref{lem:variance}. Let $s,s'>1$ be conjugate exponents with
$2s' \leq p_0$. Suppose, for some
$m \in [2rs,p_0]$
and $\nu_{s'}>0$, that

\begin{equation}
 \sup_{h\leq h^\ast}\sup_{t\geq 0}
 \mathbb{E}\bigl[|X_h(t)|^m\bigr]
 <\infty\quad \text{and}\quad
 \sup_{t\geq 0}
 \mathbb{E}\bigl[|X_h(t)-X(t)|^{2s'}\bigr]
 \leq C h^{\nu_{s'}}.
\end{equation}
 Choosing terminal time sequence $T_k$ defined in \eqref{eq:terminal-time} as
 $T_k=\frac{\tau}{2L}\bigl(k\log 2-\log h_0\bigr)$ with $\tau>1$,
and take $h_k=h_0 2^{-k}$ with $0<h_0<1$ and $h_0\leq h^*$.
Then there exists a constant $C>0$, independent of $k$, such that for every $k\geq1$
\begin{equation*}
\mathbb{E}[\hat{P}_k-\hat{P}_{k-1}]=\mathbb{E}[\hat{P}_k-\hat{P}_{k-1}^{k-1,k}] \quad\text{and}\quad
 \operatorname{Var}
 \bigl(\widehat P_k-\widehat P^{k-1,k}_{k-1}\bigr)
 \leq
 C h_k^{\beta}
\end{equation*}
with
\begin{equation}\label{eqn:beta}
    \beta=\frac{\nu_{s'}\wedge s'\tau}{s'}, 
\end{equation}
  where $\hat{P}_k=g\big(X_{h_k}(T_k)\big)$, $\hat{P}_{k-1}^{k-1,k}=g\big(X^{T_k-T_{k-1},T_k}_{h_{k-1}}(X_0)\big)$  as the approximation over $[T_k-T_{k-1},T_k]$ with initial condition $X_0$ at $T_k-T_{k-1}$.
\end{lemma}

\begin{cor}[MLMC complexity for polynomial-growth test functions]\label{cor:gpoly_mlmc}
Assume the setting of Theorem~\ref{thm:complexity1} and consider $g$ satisfying condition \eqref{eqn:gpolynomial} for some $r>0$.
Assume further that the moment and strong convergence estimates of the pEuler
scheme are available in sufficiently high order so that
\begin{equation}
 \bigl|\pi(g)-\mathbb{E}[\widehat P_k]\bigr|
 \leq
 c_1 h_k^{\rho_g}
\end{equation}
and
\begin{equation}
 \operatorname{Var}
 \bigl(
 \widehat P_k-\widehat P^{k-1,k}_{k-1}
 \bigr)
 \leq
 c_2 h_k^{\beta_g}
\end{equation}
hold for some $\rho_g \geq 1/2$ and $\beta_g>0$. For every $0<\epsilon<e^{-1}$, one can choose $K\geq0$ and positive integers $N_k$ so that
$\bar{Z}=\sum_{k=0}^{K}\bar{Z}_k$
satisfies
$\mathbb{E}\left|\bar{Z}-\pi(g)\right|^2 \leq \epsilon^2$
with computational complexity

\begin{equation*}
 C\leq
 \begin{cases}
 c_4\varepsilon^{-2}|\log(\varepsilon)|,
 & \beta_g>1,\\[2mm]
 c_4\varepsilon^{-2}|\log(\varepsilon)|^3,
 & \beta_g=1,\\[2mm]
 c_4\varepsilon^{-2-(1-\beta_g)/\rho_g}|\log(\varepsilon)|,
 & 0<\beta_g<1 .
 \end{cases}
\end{equation*}
\end{cor}

Finally, we obtain the analogue of
Corollary~\ref{cor:complexity}, showing that the pEuler-based MLMC estimator
can still be used under these relaxed assumptions on $g$.

\begin{cor}
Let Assumptions~\ref{ass:strong_monotone}--~\ref{ass:initial} hold and let $g$ satisfy \eqref{eqn:gpolynomial}. Choose the levels
and terminal times as in Corollary \ref{cor:complexity}. In addition to \eqref{eqn:rcond}, assume that
the conjugate exponents can be chosen such that
\[
2s' \leq p_{\mathrm{crit}}(\alpha)
=
\frac{2\alpha p_0}
{q+2\alpha(q+1)}.
\]
Then $\pi(g)$ is well-defined and the estimator \eqref{eqn:Zbar} satisfies
Corollary \ref{cor:gpoly_mlmc} with $\rho_g=1/2$ and $\beta_g=1$.

\end{cor}
\begin{proof}
It remains to verify the bias and variance assumptions of
Corollary \ref{cor:gpoly_mlmc}. For the bias estimate, we decompose
\begin{equation*}
 \bigl|\pi(g)-\mathbb{E}[\widehat P_k]\bigr|
 \leq
 \bigl|\pi(g)-\mathbb{E}[g(X(T_k))]\bigr|
 +
 \bigl|\mathbb{E}[g(X(T_k))]-\mathbb{E}[g(X_{h_k}(T_k))]\bigr|.
\end{equation*}
We first consider the truncation error. Let $Y_0$ be a random variable with law
$\pi$, independent of the Brownian motion. Since $\pi$ is invariant,
$X^{0,T_k}(Y_0)$ also has law $\pi$. Hence
\begin{equation*}
 \pi(g)-\mathbb{E}[g(X^{0,T_k}(X_0))]
 =
 \mathbb{E}
 \bigl[
 g(X^{0,T_k}(Y_0))-g(X^{0,T_k}(X_0))
 \bigr].
\end{equation*}
Using the local Lipschitz condition on $g$ in \eqref{eqn:gpolynomial}, we obtain
\begin{align*}
 &\bigl|\pi(g)-\mathbb{E}[g(X^{0,T_k}(X_0))]\bigr|        \\
 &\leq
 C
 \mathbb{E}
 \bigl[
 \bigl(
 1+|X^{0,T_k}(Y_0)|^r+|X^{0,T_k}(X_0)|^r
 \bigr)
 |X^{0,T_k}(Y_0)-X^{0,T_k}(X_0)|
 \bigr]\\
 &\leq
 C
 \Bigl(
 \mathbb{E}
 \bigl[
 \bigl(
 1+|X^{0,T_k}(Y_0)|^r+|X^{0,T_k}(X_0)|^r
 \bigr)^s
 \bigr]
 \Bigr)^{1/s}        \\
 &\qquad \times
 \Bigl(
 \mathbb{E}
 \bigl[
 |X^{0,T_k}(Y_0)-X^{0,T_k}(X_0)|^{s'}
 \bigr]
 \Bigr)^{1/s'},
\end{align*}
where we apply H\"older's inequality with conjugate exponents $s$ and $s'$.
The first factor is uniformly bounded by the moment bounds for the exact solution
and for the invariant measure. For the second factor, the synchronous contraction
under Assumption~\ref{ass:strong_monotone} yields
\begin{equation*}
 |X^{0,T_k}(Y_0)-X^{0,T_k}(X_0)|
 \leq
 e^{-LT_k}|Y_0-X_0|.
\end{equation*}
Therefore,
\begin{equation*}
 \bigl|\pi(g)-\mathbb{E}[g(X(T_k))]\bigr|
 \leq
 C e^{-LT_k}.
\end{equation*}

Next, for the numerical discretisation error, by the same polynomial-growth
condition on $g$,
\begin{equation*}
\begin{aligned}
 &\bigl|\mathbb{E}[g(X(T_k))]-\mathbb{E}[g(X_{h_k}(T_k))]\bigr|        \\
 &\leq
 C
 \Bigl(
 \mathbb{E}
 \bigl[
 \bigl(
 1+|X(T_k)|^r+|X_{h_k}(T_k)|^r
 \bigr)^s
 \bigr]
 \Bigr)^{1/s}   
 \Bigl(
 \mathbb{E}
 \bigl[
 |X(T_k)-X_{h_k}(T_k)|^{s'}
 \bigr]
 \Bigr)^{1/s'} .
\end{aligned}
\end{equation*}
The first factor is uniformly bounded by the temporal-uniform moment bounds of
the exact solution and the pEuler scheme by \eqref{eqn:exact_uniform_moment} and Theorem \ref{thm:uniformspecial} under the condition $2rs\leq p_0$. The second factor is controlled by the
uniform-in-time strong convergence estimate of the pEuler scheme in Theorem \ref{thm:convergencerate}. Hence, if
\begin{equation*}
 \sup_{t\geq 0}
 \mathbb{E}
 \bigl[
 |X(t)-X_h(t)|^{s'}
 \bigr]
 \leq
 C h^{s'/2},
\end{equation*}
then
\begin{equation*}
 \bigl|\mathbb{E}[g(X(T_k))]-\mathbb{E}[g(X_{h_k}(T_k))]\bigr|
 \leq
 C h_k^{1/2} .
\end{equation*}
Combining the truncation and discretisation estimates gives
\begin{equation*}
 \bigl|\pi(g)-\mathbb{E}[\widehat P_k]\bigr|
 \leq
 C e^{-LT_k}
 +
 C h_k^{1/2} .
\end{equation*}
By the choice of $T_k$, we have $e^{-LT_k}\leq 
 h_k^{\tau/2}$.
Thus
\begin{equation*}
 \bigl|\pi(g)-\mathbb{E}[\widehat P_k]\bigr|
 \leq
 C h_k^{\rho_g},
 \qquad
 \rho_g
 =
 \frac{\tau}{2}\wedge \frac{1}{2}=1/2 .
\end{equation*}
Finally, the additional condition
$2s' \leq p_{\mathrm{crit}}(\alpha)$ gives $
\sup_t
\mathbb{E}\left|X_h(t)-X(t)\right|^{2s'}
\leq
C h^{s'}$
by Theorem \ref{thm:convergencerate}. Lemma \ref{lem:gpoly_variance} therefore yields $\beta_g=1$.
The $L^{s'}$ bias bound follows by embedding from $L^{2s'}$.

\end{proof}

\section{Numerical experiments}\label{sec:exp}
This Section investigates the performance of the proposed pEuler scheme for SDEs with super-linear coefficients. We consider the following one-dimensional SDE as an example:
\begin{equation}\label{eq:sde_exam0}
\mathrm{d} X_t = 4\left(1- X_t -\frac{1}{10}X_t^3\right) \mathrm{d} t + \sqrt{2}\,\mathrm{d} W_t, \quad X_0 = x.
\end{equation}
Note that the drift function of \eqref{eq:sde_exam0} satisfies the strong monotonicity \eqref{eqn:strongmonotone} with constant $L=4$.  That is, by defining $b(x) = 1-x-0.1x^3$, as we have
\begin{align*}
    \langle 4b(x) - 4b(y), x-y\rangle=-4(x-y)^2-0.4(x-y)^2(x^2+xy+y^2)\leq -4(x-y)^2,
\end{align*}
it satisfies that 
$$
\langle 4b(x) - 4b(y), x-y\rangle \leq - 4|x-y|^2, \quad x,y\in \mR.
$$

For simplicity and to capture a larger region of nonlinearity of the drift as discussed in Figure \ref{fig:drift}, we consider instead the following SDE
\begin{equation}\label{eq:sde_exam1}
\mathrm{d} X_t = b(X_t)\mathrm{d} t + \sigma\,\mathrm{d} W_t, \quad X_0 = x,
\end{equation}
where $\sigma=1/\sqrt{2}$, and construct the corresponding pEuler scheme and its MLMC estimator based on Algorithm \ref{alg:MLMC}. It is known that both \eqref{eq:sde_exam0} and \eqref{eq:sde_exam1} converge to the same invariance measure $\pi $ and
it is easy to check the drift in \eqref{eq:sde_exam1} satisfies the strong monotonicity \eqref{eqn:strongmonotone} with constant $L=1$. 
Besides, $b(\cdot)$ satisfies a polynomial growth condition defined in \eqref{eqn:polynomialgrowth} with $q=3$, i.e., there exists a constant $H>0$ such that 
$$
|b(x) - b(y)| \leq H (|x|^2 + |y|^2 +1) |x-y|,
$$
for $x,y\in \mR$. Therefore, all the assumptions to ensure that the pEuler scheme converges to the invariant measure of \eqref{eq:sde_exam1} are satisfied. In addition, 
 $b(\cdot)$ satisfies the stronger condition defined in \eqref{eqn:jacobian} with $q=3$, i.e., there exists a constant $L_D>0$ such that 
$$
|\mathcal{J}b(x) - \mathcal{J}b(y)| =\frac{3}{10}|x^2-y^2|\leq L_D (|x| + |y| +1) |x-y|,
$$
for $x,y\in \mR$. Therefore, we may expect the order of convergence of pEuler to be one in this case based on Theorem \ref{thm:convergenceratestronger}. On the other hand, we may expect a complexity cost $\mathcal{O}(\epsilon^{-2}|\log(\epsilon)|)$ from its MLMC estimator at a fixed MSE level $\epsilon^2$, as $\beta>1$ in Theorem \ref{thm:complexity1}.  

Let $f(x):= b(0)- b(x) - Lx =  0.1x^3$  and $  s_h^\alpha=\inf\Big\{r>0\ :\ \sup_{|x|=r}|f(x)|\ \geq\ h^{-\alpha}\Big\}$. For each valid $h$, $s_h$ can be calculated by solving the following algebraic equation:
$$
| 0.1x^3| = h^{-\alpha} \to |x| = 10^{1/3}h^{-\alpha/3}.
$$

\subsection{The strong convergence}
We examine terminal strong errors for \eqref{eq:sde_exam1} at $T=10$, $X_0=0$, using
$1{,}000$ coupled sample paths and $
h = 2^{-n}, n=6,\ldots,11.$
The root-mean-square error is computed as
\[
\left(
\frac{1}{1000}
\sum_{i=1}^{1000}
\left|
X_h^{(i)}(T)-X_{\mathrm{ref}}^{(i)}(T)
\right|^2
\right)^{1/2}.
\]
The reference solution is obtained using the backward Euler scheme with a step size of $h_{\mathrm{ref}} = 2^{-14}$. The fine and coarse trajectories are coupled through the same underlying Brownian motion. Coarse-grid Brownian increments are constructed by aggregating the corresponding fine-grid increments.

\begin{figure}[h]
    \centering
    \includegraphics[width=0.3\textwidth]{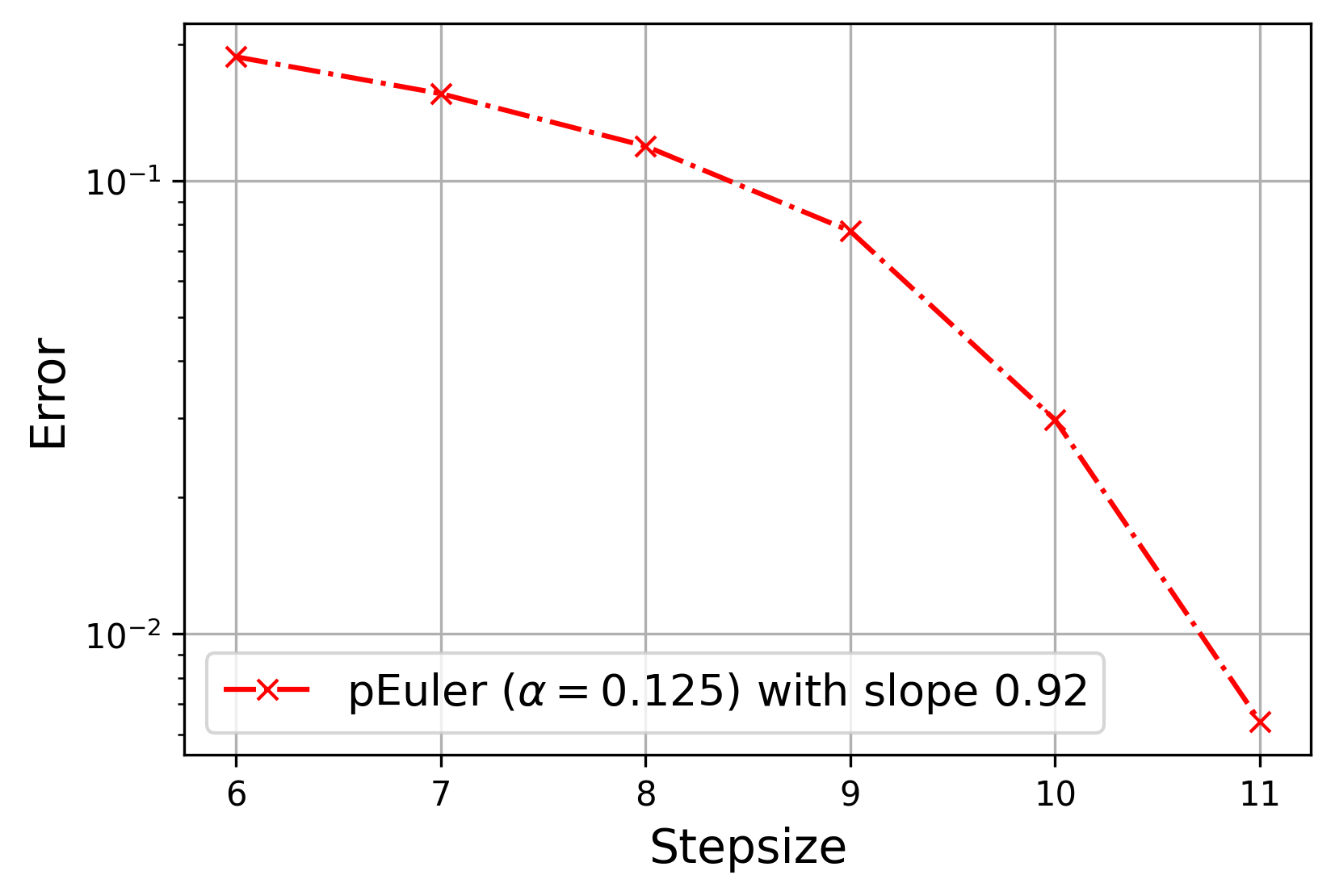}
    \includegraphics[width=0.3\textwidth]{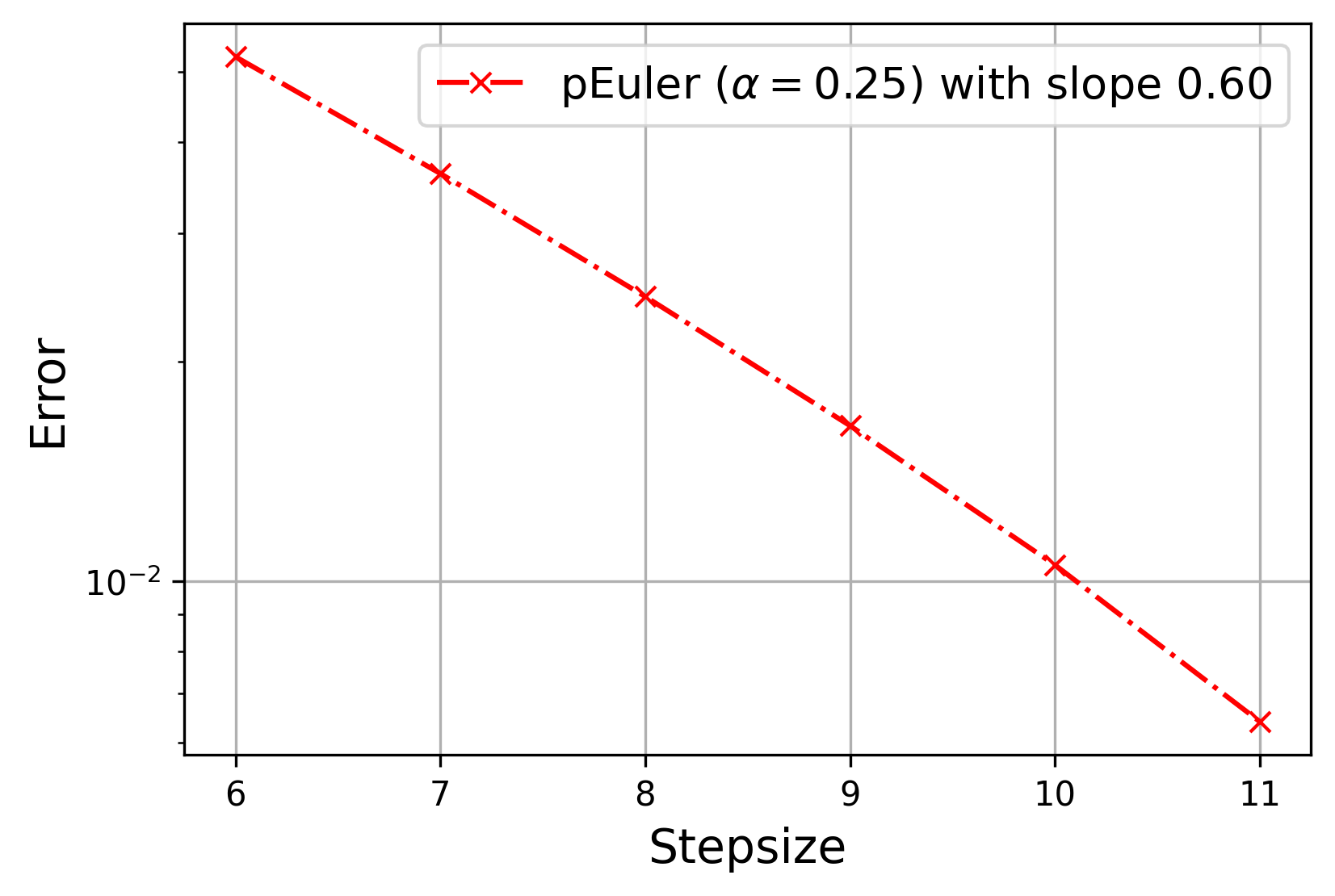}
    \includegraphics[width=0.3\textwidth]{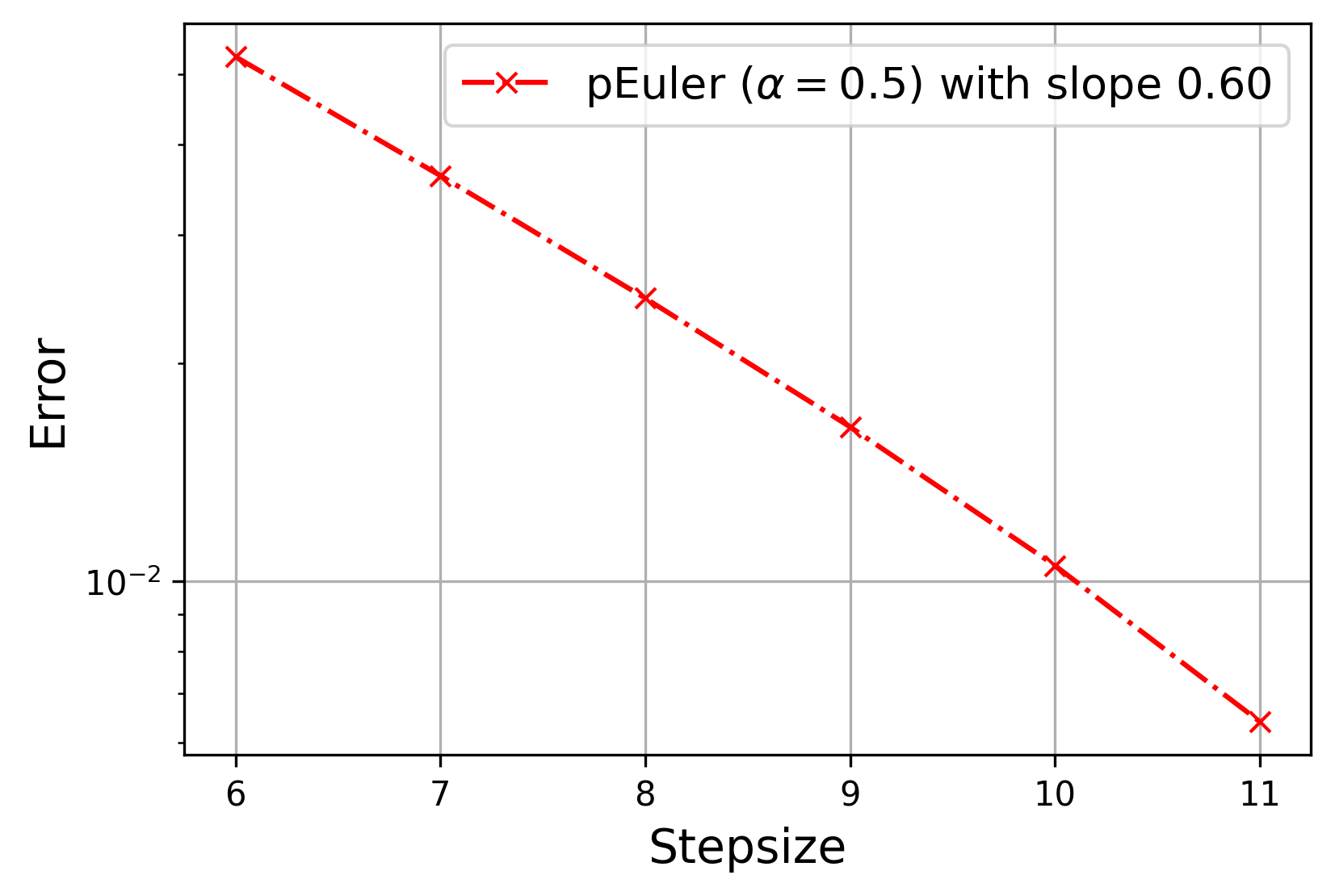}
    \caption{The convergence rates of the polygonal Euler (pEuler) scheme for SDE \eqref{eq:sde_exam1} over $t\in [0,10]$.  }
    \label{fig:exp2}
\end{figure}

Figure~\ref{fig:exp2} illustrates the strong convergence behaviour of the pEuler scheme for different values of $\alpha$. The cases $\alpha=1/2$ and step sizes outside \eqref{eqn:condN} are empirical
comparisons, not numerical verification of the theorem under its stated restrictions.

\subsection{The convergence to invariant measure}

\begin{figure}[hbt!]
    \centering
    \begin{subfigure}{0.42\textwidth}
        \includegraphics[width=\textwidth]{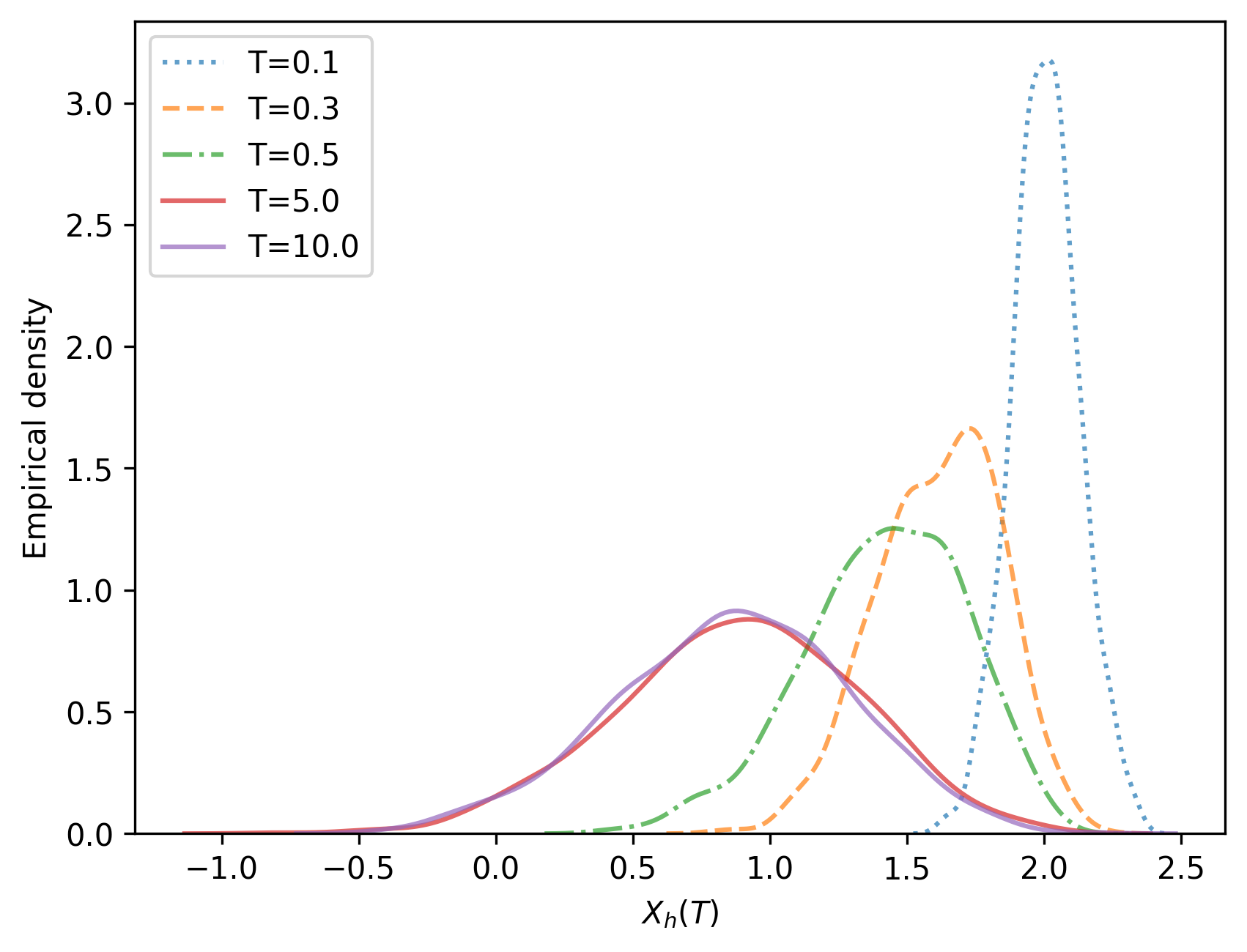}
        \caption{Varying $T$.}
        \label{fig:exp1-1}
    \end{subfigure}\quad
    \begin{subfigure}{0.42\textwidth}
        \includegraphics[width=\textwidth]{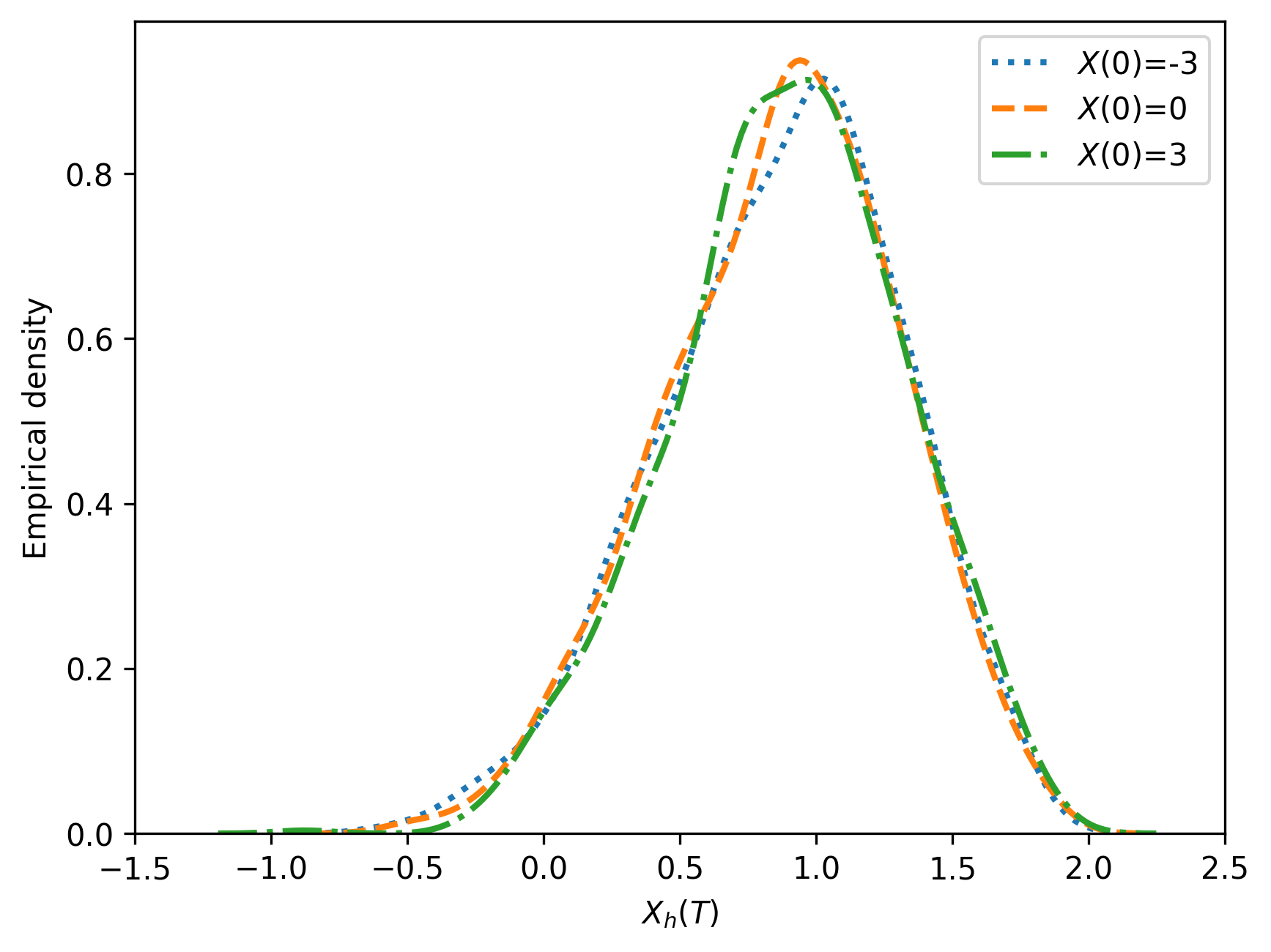}
        \caption{Varying $X(0)$.}
        \label{fig:exp1-2}
    \end{subfigure}
\caption{The distribution-level convergence of pEuler ($\alpha=1/4$) of \eqref{eq:sde_exam1}.}
\label{fig:mlmcperformance}
\end{figure}

We also numerically examine, through two experiments, that the pEuler scheme admits the invariant measure, consistent with Corollary \ref{cor:invariant}. In the first experiment, we fix $h=2^{-10}$ and the initial value $X(0)$ to be $3$ and vary terminal time $T$. On 1,000 samples  empirical distributions for $X_h(T)$ can be obtained at different time points $T\in \{0.1, 0.3, 0.5, 5.0, 10.0\}$. Figure~\ref{fig:exp1-1} shows that empirical distributions are getting closer to each other as $T$ gets larger, indicating the existence of the invariant measure of the pEuler method.


A similar convergence pattern can be observed when different initial values are given. We consider three different initial values $X_0 = \{-3, 0, 3\}$ and run \eqref{eqn:discretepolygonal} to generate empirical distributions at sufficiently large $T$, say $30$. Figure~\ref{fig:exp1-2} illustrates that three empirical distributions have the almost same shape, which implies the uniqueness of the invariant measure and the convergence to the invariant measure regardless of the initial conditions.

\subsection{The performance of the MLMC estimator}
In this subsection, we examine the performance of the pEuler-based MLMC estimator in both globally Lipschitz and non-globally Lipschitz settings, and compare it with the MLMC estimator associated with the tamed-adaptive Euler--Maruyama (TAEM) method \cite{nguyen2024multi}.

We construct the MLMC estimator based on Algorithm \ref{alg:MLMC} and Theorem \ref{thm:complexity1} and the one for TAEM, denoted by \emph{pEuler-MLMC} and \emph{TAEM-MLMC} respectively in the context. Note that due to the coupling effect discussed in Section \ref{sec:mlmcinfinite}, the complexity cost of pEuler-MLMC is $\mathcal{O}(\epsilon^{-2}|\log(\epsilon)|)$, lower than $\mathcal{O} (\epsilon^{-2}|\log(\epsilon)|^3)$ for TAEM-MLMC at a fixed accuracy level $\epsilon$.  

\subsubsection{Reference Values for the Test Functionals}
\label{sec:ref-solution}

We consider approximating $\pi(g)$ for the globally Lipschitz functional $g(x)=|x|$ and $\pi(g_{\mathrm{loc}})$ for the non-globally Lipschitz functional $g_{\mathrm{loc}}(x)=x^2$. Note that, for any $x,y\in\mathbb{R}$,
\begin{equation*}
    |g_{\mathrm{loc}}(x)-g_{\mathrm{loc}}(y)|
    =
    |x^2-y^2|
    =
    |x+y||x-y|
    \leq
    (|x|+|y|)|x-y|.
\end{equation*}
Therefore, $g_{\mathrm{loc}}$ satisfies \eqref{eqn:gpolynomial} with $r=1$ and a suitable constant $C_g>0$, and is consistent with the locally Lipschitz framework considered in Section~\ref{ssec:mlmc_polynomial}.

The reference values are computed from the invariant density of \eqref{eq:sde_exam1}. For a one-dimensional SDE with drift $b(x)$ and constant diffusion coefficient $\sigma$, the stationary density is given by
\begin{equation}
p_{\mathrm{s}}(x)
= \frac{1}{Z}
  \exp\!\left(
    \frac{2}{\sigma^{2}}\int^{x} b(y)\,\mathrm{d}y
  \right),
\quad
Z = \int_{\mathbb{R}}
  \exp\!\left(
    \frac{2}{\sigma^{2}}\int^{x} b(y)\,\mathrm{d}y
  \right)\!\mathrm{d}x.
\label{eq:stationary_general}
\end{equation}
In the present example, $\frac{2}{\sigma^2}=4$ and
\begin{equation*}
    \int^{x} b(y)\,\mathrm{d}y
    =
    x-\frac{1}{2}x^2-\frac{1}{40}x^4,
\end{equation*}
so that
\begin{equation}
\pi(g)
= \frac{\displaystyle
    \int_{\mathbb{R}}
      |x|\,e^{\,4x - 2x^{2} - 0.1x^{4}}\,\mathrm{d}x}
  {\displaystyle
    \int_{\mathbb{R}}
      e^{\,4x - 2x^{2} - 0.1x^{4}}\,\mathrm{d}x}
\approx 0.89143.
\label{eq:EabsX}
\end{equation}
Similarly, for $g_{\mathrm{loc}}(x)=x^2$, we obtain
\begin{equation}
    \pi(g_{\mathrm{loc}})
    =
    \frac{\displaystyle
    \int_{\mathbb{R}}
      x^2 e^{\,4x - 2x^{2} - 0.1x^{4}}\,\mathrm{d}x}
    {\displaystyle
    \int_{\mathbb{R}}
      e^{\,4x - 2x^{2} - 0.1x^{4}}\,\mathrm{d}x}
    \approx 0.97286.
\label{eq:Ex2}
\end{equation}
\subsubsection{Benchmark: TAEM-based MLMC}
The Tamed-Adaptive Euler–Maruyama (TAEM) was originally designed for Markovian switching Lévy-driven SDEs with super-linearly growing drift and diffusion coefficients, where classical Euler–Maruyama schemes fail to converge. To handle divergence caused by superlinear drift of \eqref{eq:sde_exam1}, 
the TAEM scheme adapts its stepsize according to the local state magnitude:
\begin{align}
t_{k+1} &= t_k + \Delta(X_k)h, \nonumber\\
X_{k+1} &= X_k 
+ b(X_k)(t_{k+1}-t_k) 
+ \sigma\,\Delta W_k,
\end{align}
where $b(x)$ is a super-linear drift defined in \eqref{eq:sde_exam1}, $\sigma = 1/\sqrt{2}$, $\Delta W_k = W_{t_{k+1}}- W_{t_{k}}$,
and
\[
\Delta(x) \;=\; 
\frac{h_0}{
\bigl(1 + \!\lvert b(x)\rvert^{2} 
          + \!\lvert \sigma\rvert 
          + \lvert x\rvert^{\,2}\bigr)^{2}
\;
}
\]
with $h_0$ being a positive constant.

Furthermore, ~\cite{nguyen2024multi} developed an MLMC estimator built upon the TAEM scheme, sharing a similar motivation but a slightly different spirit from our formulation in Section~\ref{sec:polygonalmlmc}. Their estimator enforces the same terminal time across all levels, which simplifies the implementation, whereas our method refines level-dependent terminal times within an equivalent error decomposition framework. In particular, ~\cite[Theorem 3.5]{nguyen2024multi} provides explicit expressions for the simulation time $T$, 
the finest discretization level $K$, and the number of samples $N_k$ per level:
\begin{equation}
T =
\Biggl\lceil 
\frac{1}{\alpha}
\log\!\left(\frac{\epsilon^2}{6L_1^2}\right)
\Biggr\rceil,\quad
K =
\Biggl\lceil
\frac{2|\log(\epsilon)| + \log(6L_0K_\phi^2)}{\log M}
\Biggr\rceil,\quad
N_k =
\Biggl\lceil
\frac{3L_2(K+1)}{\epsilon^2 M^k}
\Biggr\rceil ,
\end{equation}
where $M$ denotes the refinement factor 
between successive levels, and $L_\phi$ is the Lipschitz constant of the test function~$\phi$. The complexity is $\mathcal{O} (\epsilon^{-2}|\log(\epsilon)|^3)$ given the accuracy level $\epsilon$ as shown in ~\cite[Theorem 4.7]{nguyen2024multi}. In our experiment, the constants $L_0$, $L_1$, and $L_2$ were selected following the procedure in~\cite{nguyen2024multi}: $L_2$ is obtained from the inter-level variance of the coupled estimators, 
$L_0$ is deduced via Lemma~3.4 of ~\cite{nguyen2024multi}, 
and $L_1$ is estimated from the exponential decay of the transient bias toward the invariant distribution.
\subsubsection{The globally-Lipschitz functional}

All numerical experiments were conducted on a Linux server equipped with two Intel Xeon Gold 6240R processors (2.40 GHz), providing 48 physical cores and 692 GiB of RAM. All simulations were performed on CPUs with OpenBLAS and OpenMP restricted to a single thread.

In Table~\ref{table:timecost1}, we compare the computational
time $\pm$ standard deviation of the MLMC and MC estimators
based on the polygonal Euler scheme ($\alpha=1/4$) over
20 independent runs at different target accuracy levels.
We also present the corresponding results for TAEM.
At an MSE level of $0.5$, the computational times of all four
estimators are negligible at the reported precision.
As the target MSE level decreases, the computational advantage
of the MLMC estimators becomes increasingly pronounced.
Starting from an MSE level of $0.01$, pEuler-MLMC consistently
outperforms its MC counterpart, with the speedup increasing
from approximately $1.8$ to $26.0$ as the target MSE level
decreases from $0.01$ to $0.0025$.
The TAEM estimators exhibit a similar trend.
Comparing the two MLMC estimators, pEuler-MLMC achieves
lower computational costs at all nontrivial target MSE levels.
In particular, at an MSE level of $0.0025$, pEuler-MLMC
is approximately $2.8$ times as fast as TAEM-MLMC,
demonstrating its computational efficiency under increasingly
stringent accuracy requirements.

\begin{table}[H]
    \centering
        \caption{Computational time (seconds; mean $\pm$ standard deviation)
over 20 independent runs for the pEuler- and TAEM-based MLMC
and MC estimators approximating $\pi(g)$ for
SDE~\eqref{eq:sde_exam1}. Bold indicates the lowest mean
computational time at each target MSE level. }
    \begin{tabular}{lcccc} \hline\hline
        MSE level   & pEuler-MLMC & pEuler-MC & TAEM-MLMC & TAEM-MC \\
        \hline
         $0.5$& $0.000 \pm 0.000$ & $0.000 \pm 0.000$ & $0.000 \pm  0.000 $  &  $0.000 \pm 0.000 $ \\
         $0.01$  & $\mathbf{1.447 \pm  0.011} $ & $2.594 \pm  0.011$& $1.909 \pm  0.039 $& $37.963\pm 0.262$\\
         $0.005$ &$\mathbf{7.556 \pm  0.042} $ &$46.909 \pm  0.087$& $15.433 \pm 0.881$& $788.241 \pm  99.318 $  \\
         $0.0025$ &$\mathbf{37.707\pm  0.128 }$ &$980.155 \pm  5.611 $&$105.537 \pm  1.442$ & $14515.006 \pm  2813.646$\\
    \hline
    \hline
    \end{tabular}

\label{table:timecost1}
\end{table}

\begin{figure}[hbt!]
    \centering
   
    \begin{subfigure}{0.42\textwidth}
        \includegraphics[width=\textwidth]{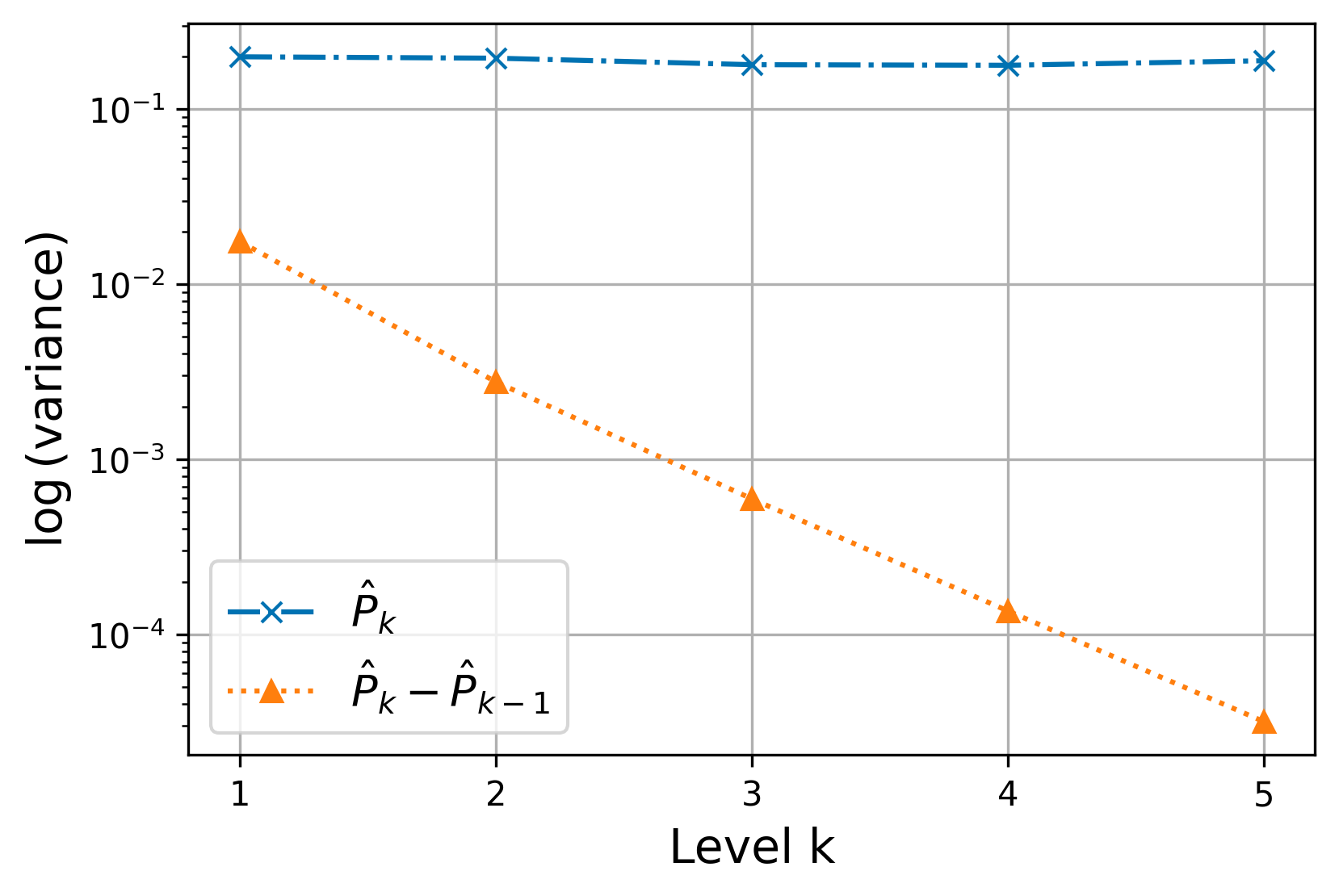}
        \caption{Variance of $\hat{P}_k$ and $\hat{P}_k-\hat{P}_{k-1}$ for pEuler-MLMC ($\alpha=1/4$) at different level $k$.}
        \label{fig:var_level}
     \end{subfigure}\quad 
        \begin{subfigure}{0.42\textwidth}
        \includegraphics[width=\textwidth]{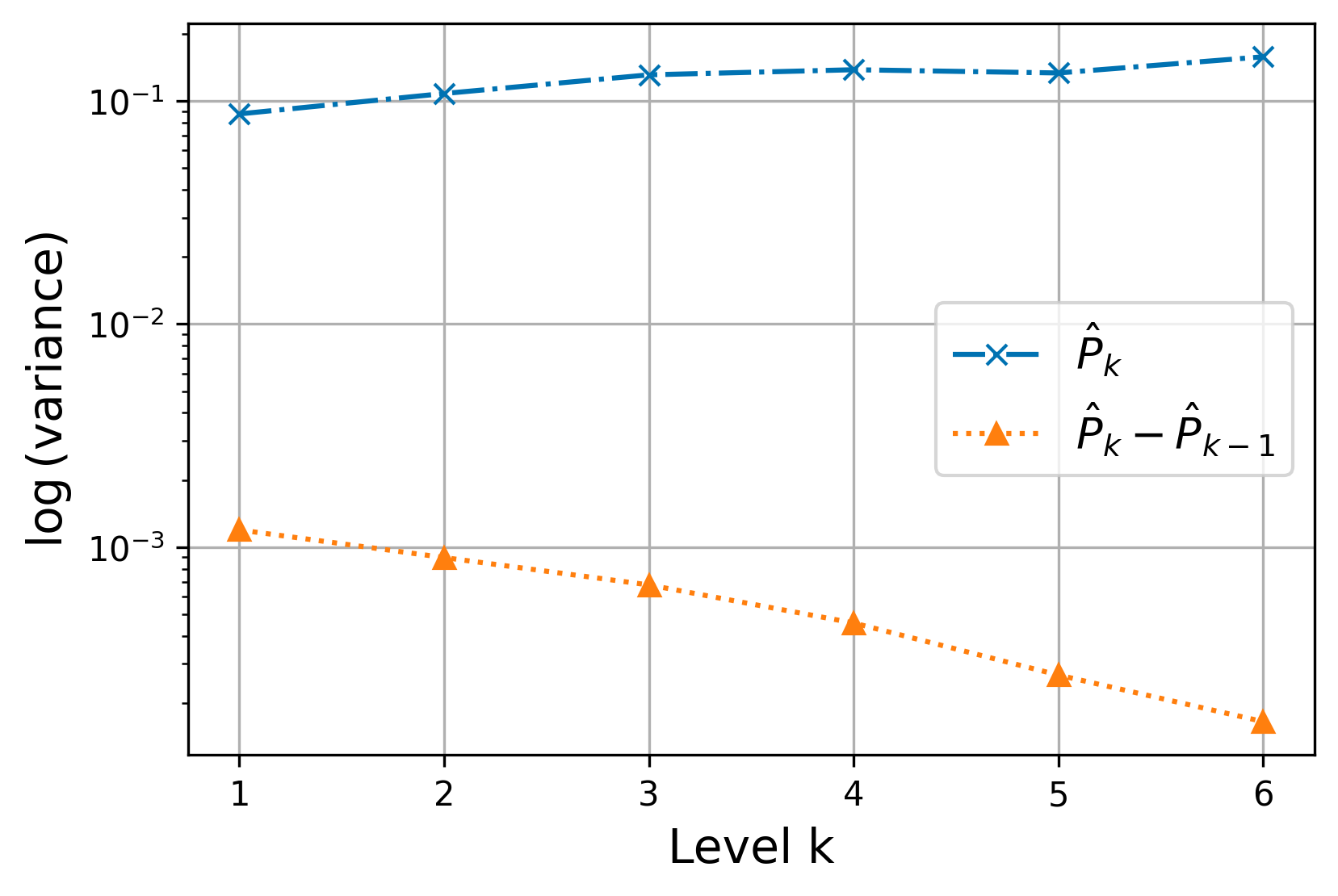}
        \caption{Variance of $\hat{P}_k$ and $\hat{P}_k-\hat{P}_{k-1}$ for the TAEM-MLMC at different level $k$.}
        \label{fig:levelnum}
    
    \end{subfigure}
\caption{Comparison of variance decay with MLMC level: pEuler-MLMC vs. TAEM-MLMC for \eqref{eq:sde_exam1}, under the globally
Lipschitz functional \(g(x)=|x|\).}
\label{fig:mlmcperformance2}
\end{figure}

We, in Figure \ref{fig:mlmcperformance2}, report the variance decay across levels of $\hat{P}_k$ and $\hat{P}_k - \hat{P}_{k-1}$ for the pEuler-MLMC ($\alpha = 1/4$) and TAEM-MLMC respectively. It can be observed that the variance of the MLMC level differences decays much more rapidly for the pEuler scheme than for TAEM, indicating a more effective fine–coarse coupling discussed in Section \ref{sec:mlmcinfinite}. As a result, pEuler–MLMC achieves substantially lower variance at every level, leading to a more efficient MLMC estimator overall. 

Besides, for pEuler-MLMC, we examine the rate the variance of $\hat{P}_k-\hat{P}_{k-1}$ decreases with stepsize $h_k$ for different $\alpha\in \{1/16, 1/8,1/4,1/3,2/5\}$. To achieve this, we fix  $K=12$ for sufficiently large $T_K$ and let the number of samples be $10^3$ for each level. The values for $T_k$ are given in Theorem \ref{thm:complexity1}, indifferent between different $\alpha$. For each $\alpha$, variances of $\hat{P}_k-\hat{P}_{k-1}$ for each $k=1,\ldots, K$ are computed and fitted with a linear function via linear regression to obtain a slope that indicates the decreasing rate. It can be observed from Table \ref{table:1} that the slopes coincide with $\beta>1$ in Corollary \ref{cor:complexity}.

\begin{table}[h!]
\centering
\caption{The slope for the decrease of the variance of $\hat{P}_k-\hat{P}_{k-1}$ with stepsize $h_k$ for different $\alpha$.}
\begin{tabular}{l| c c c c c} 
\hline\hline
 $\alpha$& $1/16$ & $1/8$ & $1/4$ & $1/3$ & $2/5$\\ [0.5ex] 
 \hline
  Slope & 1.02 & 1.04 & 1.03 
 & 1.02 & 1.03 \\ 
\hline\hline
\end{tabular}

\label{table:1}
\end{table}

\begin{figure}[H]
    \centering
    \begin{subfigure}{0.42\textwidth}
        \includegraphics[width=\textwidth]{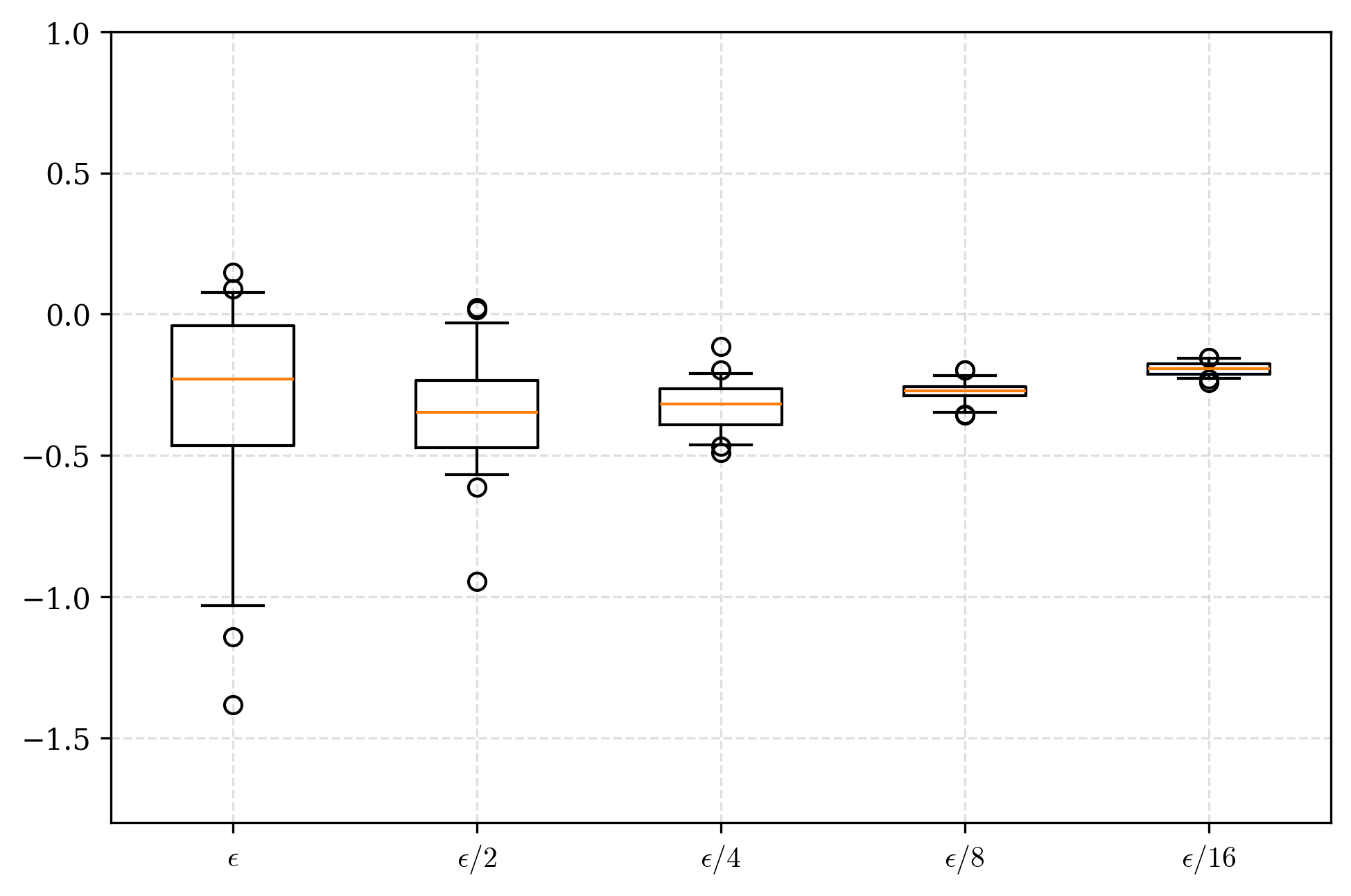}
        \caption{pEuler-MLMC}
        \label{fig:log2Yhat_pEuler}
    \end{subfigure}\quad
    \begin{subfigure}{0.42\textwidth}
        \includegraphics[width=\textwidth]{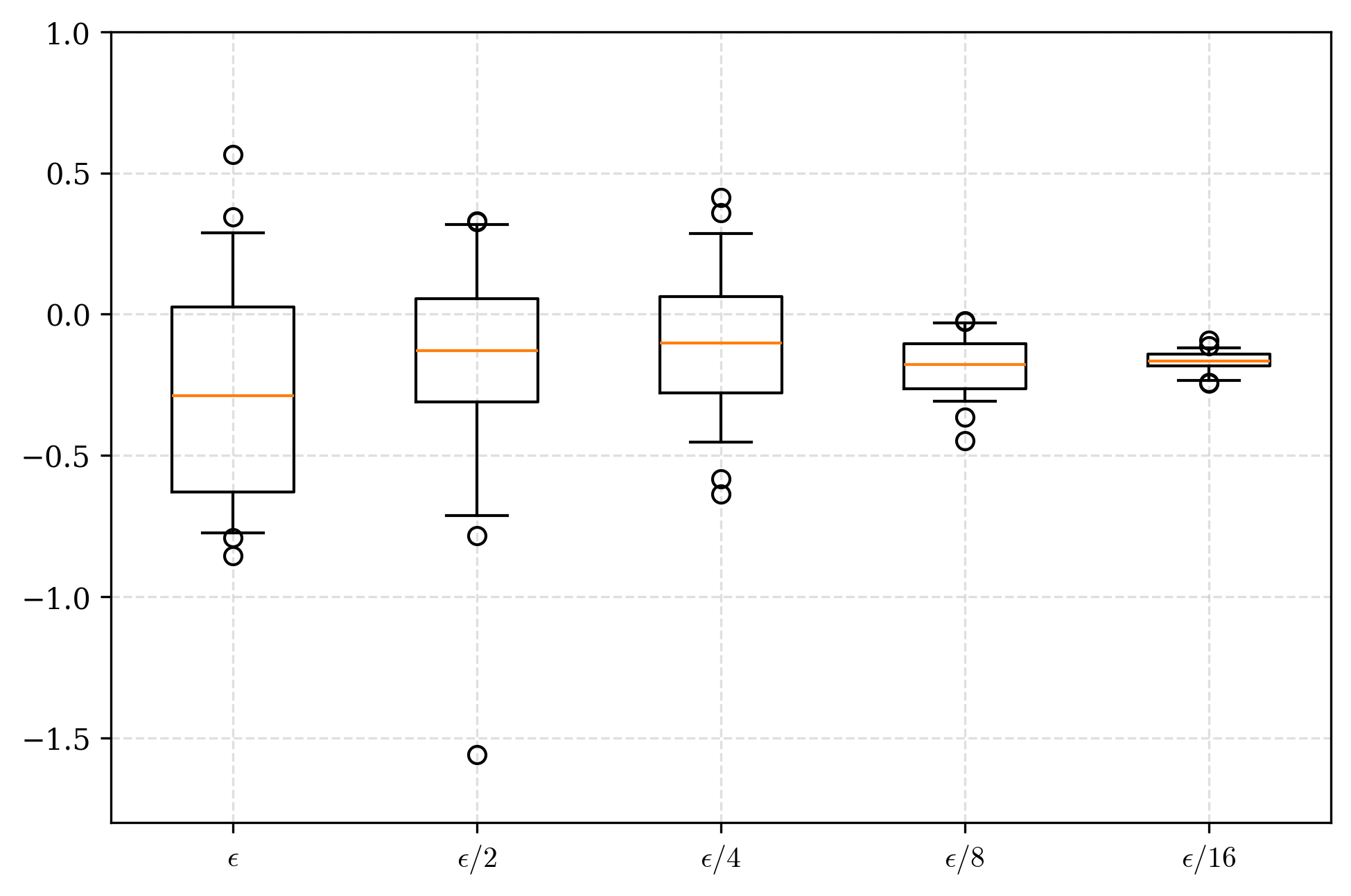}
        \caption{TAEM-MLMC}
        \label{fig:log2Yhat_TAEM}
    \end{subfigure}
\caption{Variance of $\log_{2}(\widehat{P})$ under different accuracy tolerances 
$\{\epsilon,\epsilon/2,\epsilon/4,\epsilon/8,\epsilon/16\}$ with a fixed sample size $N=32$, 
comparing pEuler-MLMC and TAEM-MLMC under the globally
Lipschitz functional \(g(x)=|x|\).}
\label{fig:variance of payoff}
\end{figure}

Moreover, following the experiment setting described in \cite{nguyen2024multi}, we evaluate the dispersion of $\log_{2}(\widehat{P})$ at corresponding accuracy levels 
$\epsilon$, $\epsilon/2$, $\epsilon/4$, $\epsilon/8$, and $\epsilon/16$, with $\epsilon=0.5$ and a fixed sampling budget $N_\epsilon=32$. The boxplots in Figure \ref{fig:variance of payoff} clearly show that the variance of the estimator under the pEuler-MLMC scheme decreases more consistently as the tolerance tightens. In particular, pEuler-MLMC exhibits narrower boxes and fewer extreme outliers across all $\epsilon$-levels, indicating that the estimator distribution becomes more concentrated around its mean as the resolution increases.
\begin{figure}[H]
    \centering   
        \includegraphics[width=0.75\textwidth]{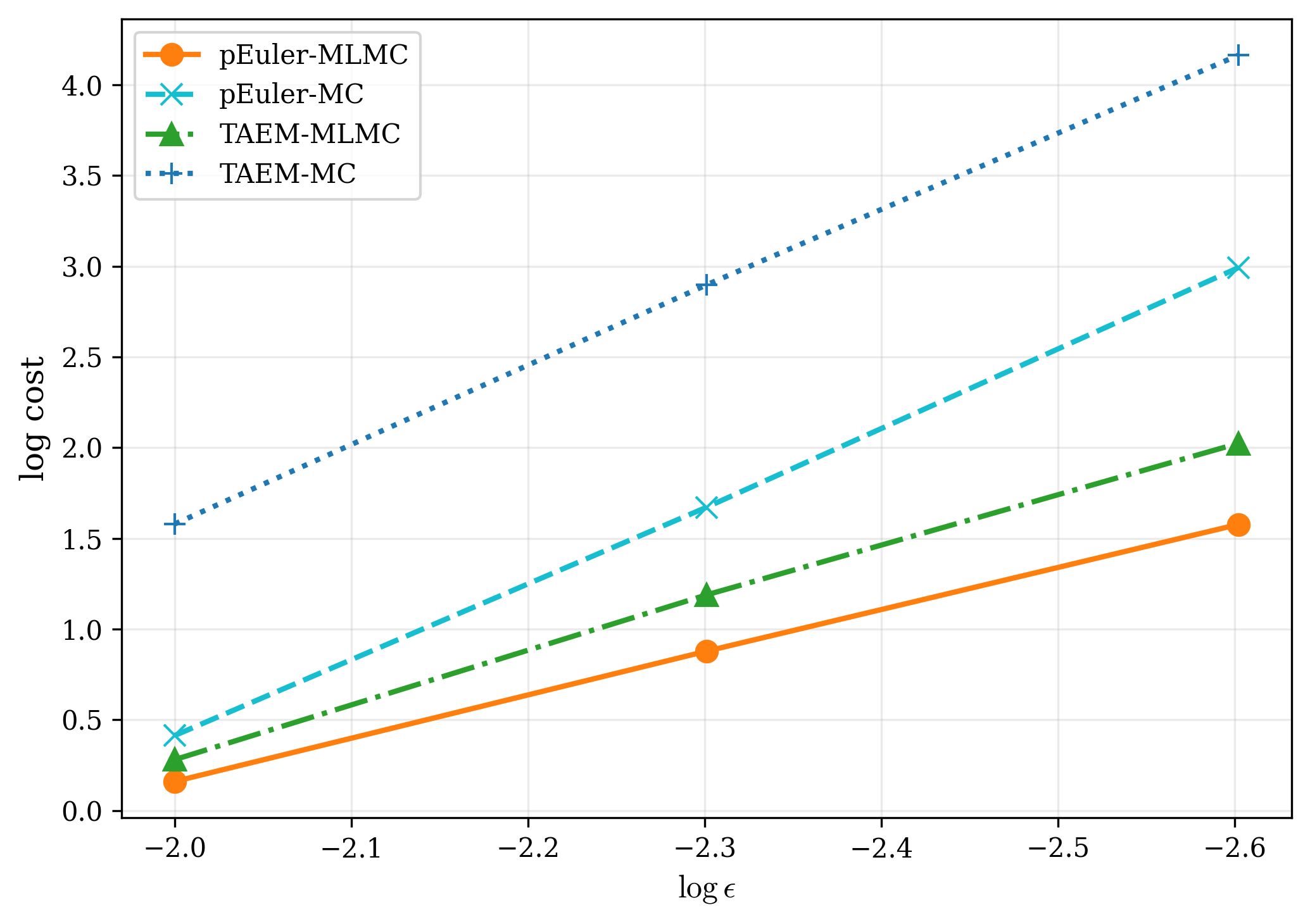}

\caption{The computational cost scaling with MSE tolerance $\epsilon$ for different estimators (pEuler-MLMC, pEuler-MC, TAEM-MLMC and TAEM-MC) under the globally
Lipschitz functional \(g(x)=|x|\).}
\label{fig:log-log time cost}
\end{figure}
To summarise, in Figure~\ref{fig:log-log time cost}, we compare 
the computational cost required by different schemes to achieve a given target mean–square error 
(MSE) tolerance. Across all tolerances considered, polygonal Euler–based MLMC method consistently delivers the lowest or near-lowest wall-clock time among the four tested 
methods. In particular, for stricter accuracy levels (e.g., $\text{MSE} \le 0.01$), pEuler-MLMC 
achieves a substantially lower computational cost than both TAEM-MLMC and the corresponding MC 
variants. This demonstrates that the MLMC construction, when combined with the polygonal 
Euler discretisation, offers a highly efficient route to approximating functionals of the invariant 
measure.

\subsubsection{The non-globally Lipschitz functional}

\begin{figure}[hbt!]
    \centering
   
    \begin{subfigure}{0.42\textwidth}
        \includegraphics[width=\textwidth]{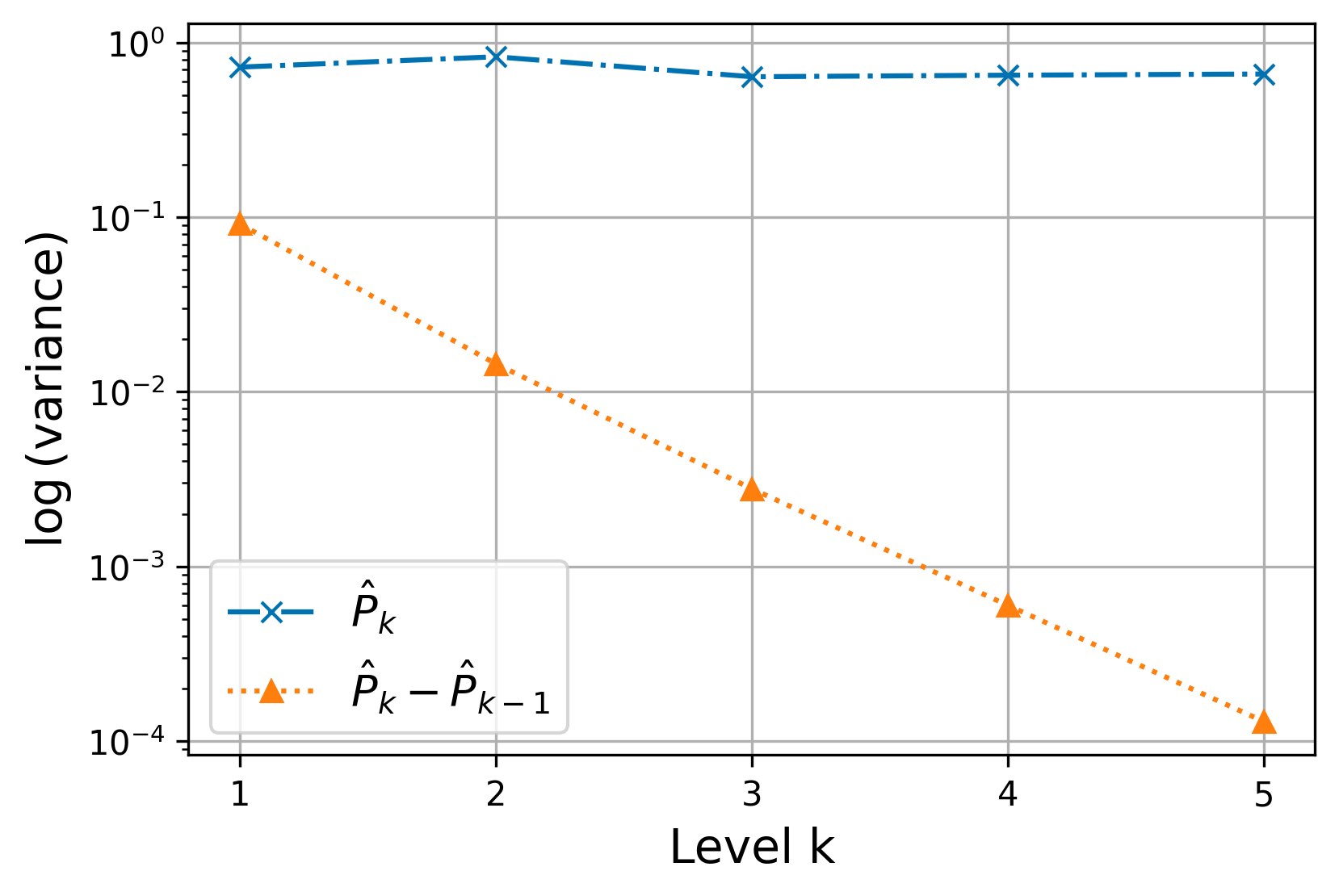}
        \caption{Variance of $\hat{P}_k$ and $\hat{P}_k-\hat{P}_{k-1}$ for pEuler-MLMC ($\alpha=1/4$) at different level $k$.}
        \label{fig:locvar_level}
     \end{subfigure}\quad 
        \begin{subfigure}{0.42\textwidth}
        \includegraphics[width=\textwidth]{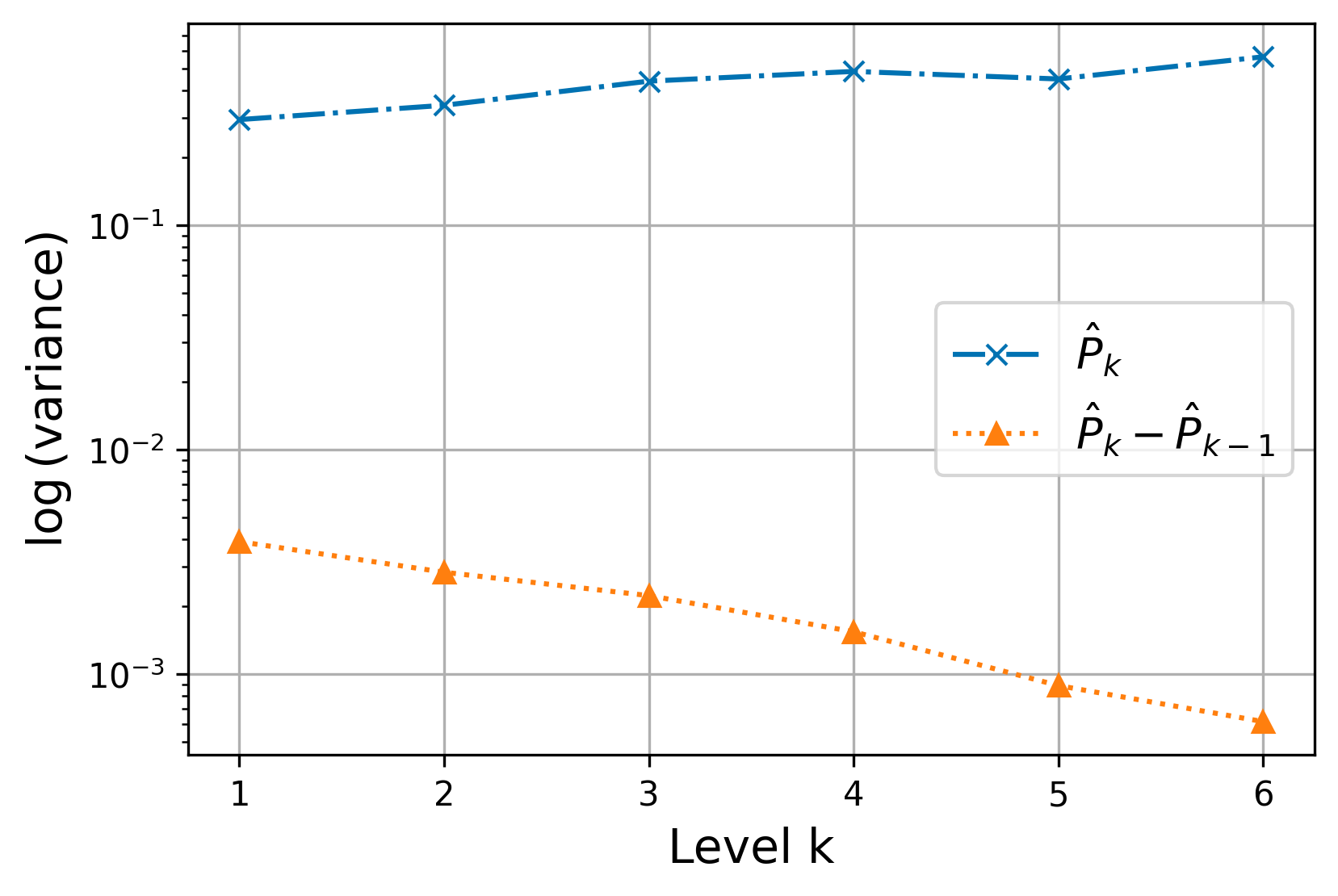}
        \caption{Variance of $\hat{P}_k$ and $\hat{P}_k-\hat{P}_{k-1}$ for the TAEM-MLMC at different level $k$.}    
    \end{subfigure}
\caption{Comparison of variance decay with MLMC level: pEuler-MLMC vs. TAEM-MLMC for \eqref{eq:sde_exam1}, under the locally
Lipschitz functional \(g_\mathrm{loc}(x)=x^2\).}
\label{fig:mlmcperformance3}
\end{figure}

Except for the choice of the functional, all other experimental settings are kept the same as those in the globally Lipschitz case. In Figure~\ref{fig:mlmcperformance3}, we compare the variance decay across MLMC levels for pEuler-MLMC and TAEM-MLMC under the locally Lipschitz functional $g_{\mathrm{loc}}(x)=x^2$. For both methods, the variance of the level difference $\hat{P}_k-\hat{P}_{k-1}$ decreases as the level $k$ increases, confirming that the MLMC construction remains effective in the non-globally Lipschitz setting. More importantly, the decay is substantially faster for pEuler-MLMC than for TAEM-MLMC. In particular, the level-difference variance of pEuler-MLMC decreases from approximately $10^{-1}$ to nearly $10^{-4}$, whereas the corresponding variance of TAEM-MLMC decreases more moderately and remains at a higher level. This indicates that the pEuler discretisation provides a more effective fine--coarse coupling, leading to smaller MLMC correction variances and hence a more efficient estimator.

\begin{figure}[H]
    \centering
    \begin{subfigure}{0.42\textwidth}
        \includegraphics[width=\textwidth]{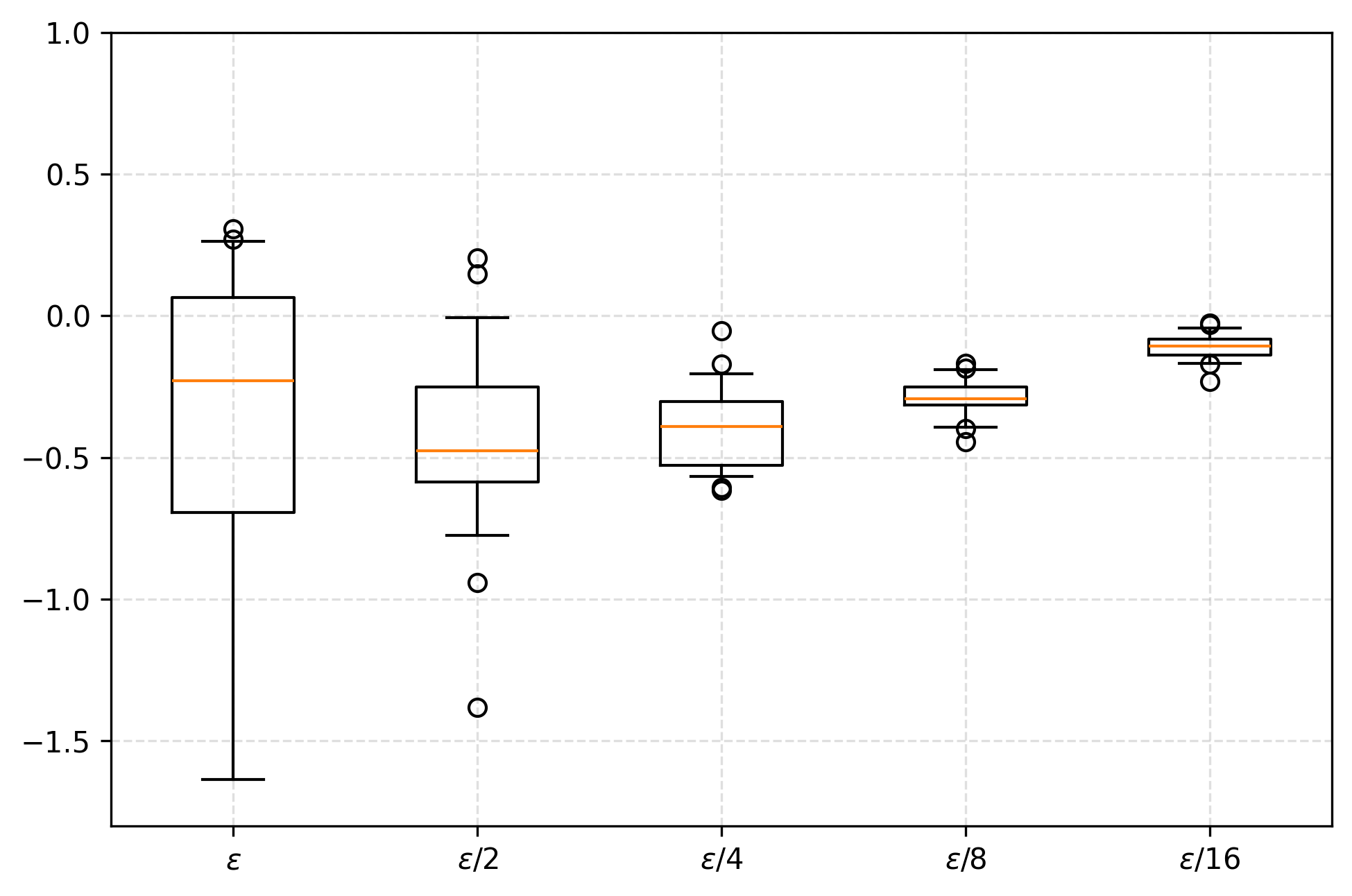}
        \caption{pEuler-MLMC}
    \end{subfigure}\quad
    \begin{subfigure}{0.42\textwidth}
        \includegraphics[width=\textwidth]{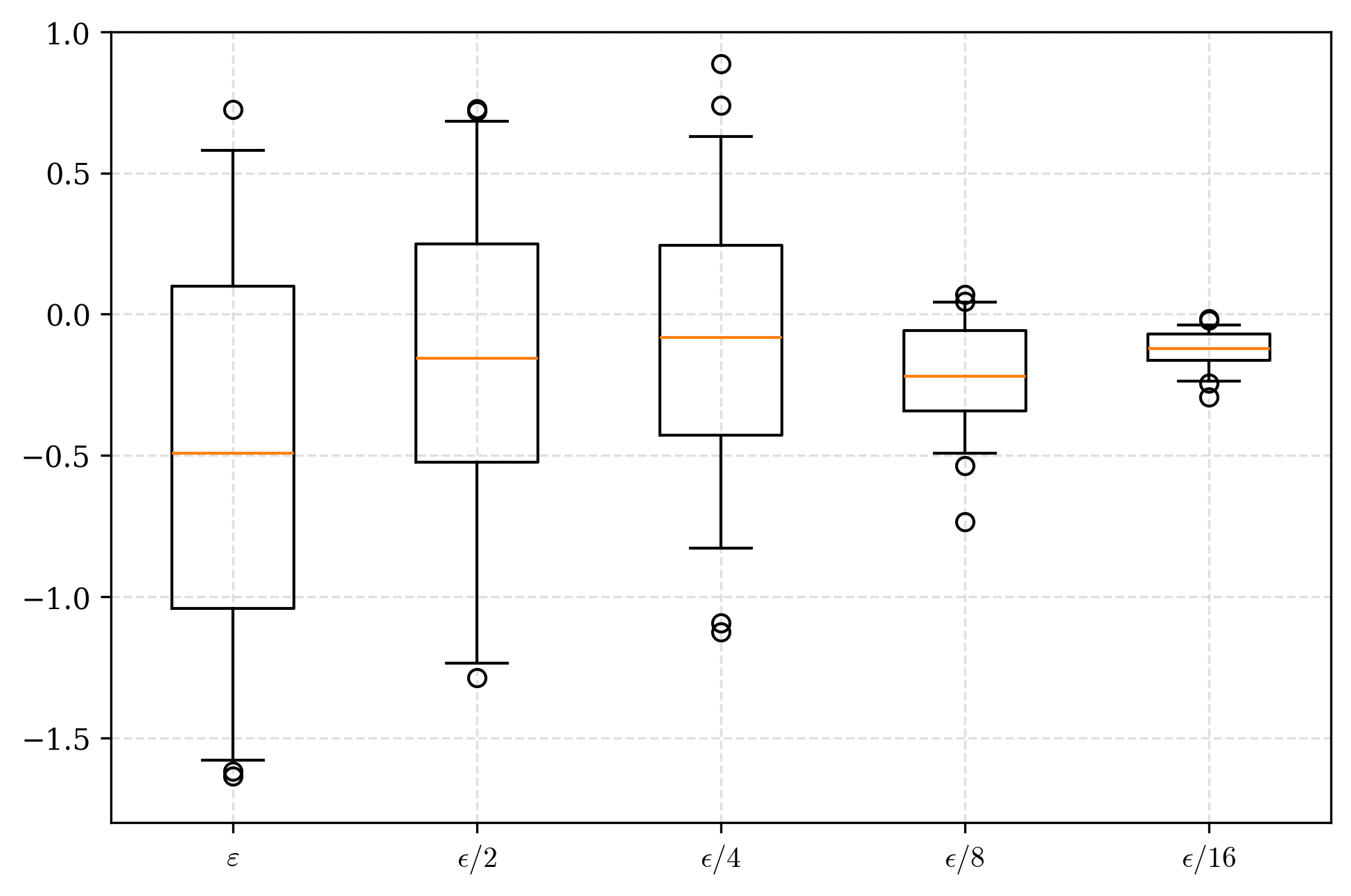}
        \caption{TAEM-MLMC}
    \end{subfigure}
\caption{Variance of $\log_{2}(\widehat{P})$ under different accuracy tolerances 
$\{\epsilon,\epsilon/2,\epsilon/4,\epsilon/8,\epsilon/16\}$ with a fixed sample size $N=32$, 
comparing pEuler-MLMC and TAEM-MLMC, for $g_{\mathrm{loc}}(x)=x^2$.}
\label{fig:variance of payoff_local}
\end{figure}

Figure~\ref{fig:variance of payoff_local} further compares the dispersion of $\log_2(\hat{P})$ under different accuracy tolerances from $\epsilon$ to $\epsilon/16$ with a fixed sample size $N=32$.
For both estimators, the boxplots become narrower as the tolerance decreases, showing that the
estimator distribution becomes more concentrated when the approximation resolution is refined.
Nevertheless, pEuler-MLMC consistently exhibits narrower interquartile ranges and fewer extreme
outliers than TAEM-MLMC, especially at the coarser tolerances. This suggests that, under the
locally Lipschitz functional $g_{\mathrm{loc}}(x)=x^2$, pEuler-MLMC not only reduces the
computational cost but also yields a more stable estimator distribution.

\begin{table}[H]
    \centering
        \caption{Time costs (sec) $\pm$ standard deviation of polygonal Euler-based and TAEM-based MLMC and MC for approximating functional of the invariant measure for SDE \eqref{eq:sde_exam1} under $g_{\mathrm{loc}}(x)=x^2$.}
    \begin{tabular}{lcccc} \hline\hline
        MSE level   & pEuler-MLMC & pEuler-MC  & TAEM-MLMC & TAEM-MC\\
        \hline
         $0.5$ & $0.001 \pm 0.000$ & $ 0.001 \pm 0.000$ & $ \mathbf{0.000 \pm 0.000}  $ & $ \mathbf{0.000 \pm 0.000} $\\
         $0.01$  & $ \mathbf{1.452 \pm  0.030 }$ & $ 3.798 \pm  0.012 $ & $3.196 \pm 0.061   $& $ 95.561 \pm  0.690 $\\
         $0.005$   & $\mathbf{7.803 \pm  0.026} $& $72.803 \pm  0.084  $& $ 23.749 \pm  0.478 $ & $ 1871.594 \pm  69.663 $\\
         $0.0025$  & $\mathbf{41.428 \pm  0.134} $& $ 1311.573 \pm  9.388 $ & $ 162.143 \pm  7.169 $& $ 34519.124 \pm  1094.403 $\\

    \hline
    \hline
    \end{tabular}

\label{table:timecost2}
\end{table}

Finally, Table~\ref{table:timecost2} reports the computational
time $\pm$ standard deviation of the pEuler-MLMC, pEuler-MC,
TAEM-MLMC, and TAEM-MC estimators at different target MSE
levels. At the coarsest accuracy level, all four methods
require negligible computational time, with both TAEM
estimators recording the lowest time at the reported precision.
At an MSE level of $0.01$, pEuler-MLMC already outperforms
pEuler-MC, requiring $1.452$ seconds compared with $3.798$
seconds. As the target MSE decreases, the computational
advantage of pEuler-MLMC becomes increasingly pronounced.
At the finest MSE level of $0.0025$, pEuler-MLMC remains
the most efficient method, requiring only $41.428$ seconds,
whereas pEuler-MC, TAEM-MLMC, and TAEM-MC require
$1311.573$, $162.143$, and $34519.124$ seconds, respectively.
These results correspond to speedup factors of approximately
$31.7$, $3.9$, and $833.2$, respectively, highlighting the
substantial computational advantage of the proposed
pEuler-MLMC estimator at more stringent accuracy levels.

\section*{Acknowledgement}
The authors would like to thank the Isaac Newton Institute for Mathematical Sciences, Cambridge, for support during the INI satellite programme ‘Diffusions in Machine Learning: foundations, generative models and non-convex optimisation’ that took place at The Alan Turing Institute, London in July 2024.

\section*{Code Availability}

The code used to reproduce the numerical experiments and figures in this paper is publicly available in the following 
\href{https://github.com/iooiooiooiooi/Long-time-behavior-of-strongly-monotonic-pEuler-schemes-and-associated-MLMC-estimates}{GitHub repository}.

\bibliographystyle{plain}

\bibliography{sample}
\appendix
\section{The proofs in Section \ref{sec:strongweak}.}\label{appendix Sec3}
\begin{proof}[Proof of Lemma \ref{lem:uniform_local_increment}]
By the polynomial local Lipschitz condition \eqref{eqn:polynomialgrowth}
on $b$, for any $t\geq0$,
\[
\begin{split}
    |b(X_h(t))-b(X_h(\kappa_h(t)))|^p
    &\leq
    C\bigl(1+|X_h(\kappa_h(t))|^{p(q-1)}\bigr)
    |X_h(t)-X_h(\kappa_h(t))|^p  \\
    &\quad
    +C|X_h(t)-X_h(\kappa_h(t))|^{qp}.
\end{split}
\]
Moreover, \eqref{eqn:polygonalEuler}, \eqref{eqm:bnbounded} and the Gaussian increment moments, together with $\alpha<1/2$ and $h<1$, show that the one-step increment of the polygonal Euler scheme satisfies
\[
    \mathbb{E}\big[
    |X_h(t)-X_h(\kappa_h(t))|^r
    \mid X_h(\kappa_h(t))
    \big]
    \leq
    C h^{r/2}
    \bigl(1+|X_h(\kappa_h(t))|^r\bigr),
\]
for the relevant exponents $r=p$ and $r=qp$. Therefore,
\[
    \mathbb{E}\big[
    |b(X_h(t))-b(X_h(\kappa_h(t)))|^p
    \big]
    \leq
    C h^{p/2}
    \bigl(
    1+\mathbb{E}|X_h(\kappa_h(t))|^{qp}
    \bigr).
\]
Since $qp\leq p_0$, Theorem~\ref{thm:uniformspecial} gives
\[
    \sup_{t\geq0}\mathbb{E}|X_h(\kappa_h(t))|^{qp}<\infty .
\]
Consequently,
\[
    \sup_{t\geq0}
    \mathbb{E}\big[
    |b(X_h(t))-b(X_h(\kappa_h(t)))|^p
    \big]
    \leq C h^{p/2},
\]
where $C$ is independent of the terminal time.
\end{proof}
\begin{proof}[Proof of Lemma~\ref{lem:uniform_taylor_increment}]
Set
\[
    y:=X_h(\kappa_h(t)),\qquad
    \Delta_h(t):=X_h(t)-X_h(\kappa_h(t)).
\]
Then
\[
    X_h(t)=y+\Delta_h(t).
\]
By the fundamental theorem of calculus,
\[
\begin{split}
&b(X_h(t))-b(X_h(\kappa_h(t)))
-\mathcal{J}b(X_h(\kappa_h(t)))\Delta_h(t) \\
&\quad =
\int_0^1
\Big(
\mathcal{J}b(y+\theta\Delta_h(t))-\mathcal{J}b(y)
\Big)\Delta_h(t)\,\mathrm{d}\theta .
\end{split}
\]
Using \eqref{eqn:jacobian1}, we obtain
\[
\begin{split}
&\left|
b(X_h(t))-b(X_h(\kappa_h(t)))
-\mathcal{J}b(X_h(\kappa_h(t)))\Delta_h(t)
\right| \\
&\quad\leq
L_D\int_0^1
\bigl(1+|y+\theta\Delta_h(t)|+|y|\bigr)^{q-1}
\theta|\Delta_h(t)|^2\,\mathrm{d}\theta  \\
&\quad\leq
C\bigl(1+|y|+|\Delta_h(t)|\bigr)^{q-1}
|\Delta_h(t)|^2 .
\end{split}
\]
Therefore,
\[
\begin{split}
&\left|
b(X_h(t))-b(X_h(\kappa_h(t)))
-\mathcal{J}b(X_h(\kappa_h(t)))\Delta_h(t)
\right|^p \\
&\quad\leq
C\bigl(1+|X_h(\kappa_h(t))|^{p(q-1)}\bigr)
|\Delta_h(t)|^{2p}
+
C|\Delta_h(t)|^{p(q+1)} .
\end{split}
\]
Taking expectations and using the one-step increment estimate for the
polygonal Euler scheme, with exponents $2p$ and $p(q+1)$, gives
\[
\begin{split}
&\mathbb{E}\left[
\left|
b(X_h(t))-b(X_h(\kappa_h(t)))
-\mathcal{J}b(X_h(\kappa_h(t)))\Delta_h(t)
\right|^p
\right]\leq
C h^p
\left(
1+\mathbb{E}|X_h(\kappa_h(t))|^{p(q+1)}
\right).
\end{split}
\]
Since $p(q+1)\leq p_0$, Theorem~\ref{thm:uniformspecial} yields
\[
    \sup_{t\geq0}
    \mathbb{E}|X_h(\kappa_h(t))|^{p(q+1)}
    <\infty .
\]
Consequently,
\[
\sup_{t\geq0}
\mathbb{E}\big[
|b(X_h(t))-b(X_h(\kappa_h(t)))
-\mathcal{J}b(X_h(\kappa_h(t)))(X_h(t)-X_h(\kappa_h(t)))|^p
\big]
\leq
C h^p,
\]
where $C$ is independent of $h$, $t$ and the terminal time.
\end{proof}

\section{The proofs in Section \ref{sec:mlmc}. }\label{append:A}

\begin{proof}[Proof of Proposition~\ref{prop:direct_coupling_tradeoff}]
Under the direct coupling, the two exact solutions agree up to $T_{k-1}$
by pathwise uniqueness. Their payoff difference is therefore $D_k$,
although the fine and coarse numerical paths may differ on $[0,T_{k-1}]$.

Take $Y(0)\sim\pi$ independent of $X(0)$ and the driving Brownian motion,
and drive $Y$ with the same Brownian motion as $X$.
Since the noise is additive, Assumption~\ref{ass:strong_monotone} gives
\begin{equation*}
    |X(t)-Y(t)|\leq e^{-Lt}|X(0)-Y(0)|,
    \qquad t\geq0,\quad\text{almost surely}.
\end{equation*}
By stationarity and continuity of the paths of $Y$,
\begin{equation*}
    \bigl(Y(T_{k_j-1}),Y(T_{k_j})\bigr)
    \stackrel{d}{=}
    \bigl(Y(0),Y(\Delta T_{k_j})\bigr)
    \xrightarrow{d}
    \bigl(Y(0),Y(\delta)\bigr).
\end{equation*}
Since $T_{k_j-1}\to\infty$, the contraction estimate and Slutsky's theorem
give the same joint limit for $\bigl(X(T_{k_j-1}),X(T_{k_j})\bigr)$.
By continuity of $g$,
\begin{equation*}
    D_{k_j}\xrightarrow{d}g(Y(\delta))-g(Y(0)).
\end{equation*}
Uniform integrability of $\{|D_{k_j}|^2\}_{j\geq1}$ implies convergence
of the first and second moments. Hence
$\operatorname{Var}(D_{k_j})\to v_\delta$.

Set $\widehat D_k:=\widehat P_k-\widehat P_{k-1}$.
Since centring is an orthogonal projection in $L^2$, the reverse triangle
inequality and the assumed payoff consistency give
\begin{align*}
    \left|\sqrt{\operatorname{Var}(\widehat D_{k_j})}
          -\sqrt{\operatorname{Var}(D_{k_j})}\right|
    &\leq \|\widehat D_{k_j}-D_{k_j}\|_2\\
    &\leq \|\widehat P_{k_j}-g(X(T_{k_j}))\|_2
          +\|\widehat P_{k_j-1}-g(X(T_{k_j-1}))\|_2
          \longrightarrow 0.
\end{align*}
It follows that $\operatorname{Var}(\widehat D_{k_j})\to v_\delta>0$
by \eqref{eqn:nondegenerate}. Since $h_{k_j}^\beta\to0$ for every
$\beta>0$, this rules out
$\operatorname{Var}(\widehat D_k)\leq C h_k^\beta$ for all sufficiently large $k$.
\end{proof}
\begin{rmk}[Direct coupling for arbitrary diverging terminal times]
Let $X$, $\pi$, $g$ and $h_k$ be as in
Proposition~\ref{prop:direct_coupling_tradeoff}, and suppose that
$\operatorname{Var}_\pi(g)>0$.
Consider any deterministic sequence $T_k\uparrow\infty$.
Let $\widehat P_k\in L^2$ for all $k$. Realise these payoffs with the
same initial value and Brownian path, so that each adjacent pair has the
direct coupling. Suppose that
\begin{equation*}
    \widehat P_k-g(X(T_k))\xrightarrow{\mathbb P}0
    \qquad\text{as }k\to\infty.
\end{equation*}
Then no estimate
$\operatorname{Var}(\widehat P_k-\widehat P_{k-1})\leq C h_k^\beta$
can hold for all sufficiently large $k$ with $\beta>0$ and $C$ independent
of $k$, even if $\Delta T_k\to0$.

Indeed, suppose such an estimate holds. For $m>n$ with $n$ sufficiently
large, the triangle inequality for centred random variables gives
\begin{align*}
    \sqrt{\operatorname{Var}(\widehat P_m-\widehat P_n)}
    &\leq \sum_{\ell=n+1}^{m}
        \sqrt{\operatorname{Var}(\widehat P_\ell-\widehat P_{\ell-1})}\\
    &\leq \sqrt{C}\sum_{\ell=n+1}^{\infty}h_\ell^{\beta/2}
     =\frac{\sqrt{C}\,h_{n+1}^{\beta/2}}{1-2^{-\beta/2}}
     \longrightarrow 0.
\end{align*}
This convergence is uniform in $m>n$.

Choose $m=m(n)>n$ so that $T_m-T_n\geq n$.
At time $T_n$, start an auxiliary solution $Y_n$ from a random variable
$\xi_n\sim\pi$ independent of $X(0)$ and the Brownian motion.
Drive $Y_n$ with the same Brownian increments as $X$ after $T_n$.
Then $Y_n(T_m)$ has law $\pi$ and is independent of $X(T_n)$.
As in the proof of Proposition~\ref{prop:direct_coupling_tradeoff},
$X(T_n)$ converges in distribution to $\pi$. In particular, the laws
of $X(T_n)$ are tight. By synchronous contraction,
\begin{equation*}
    |X(T_m)-Y_n(T_m)|
    \leq e^{-L(T_m-T_n)}|X(T_n)-\xi_n|
    \xrightarrow{\mathbb P}0.
\end{equation*}
It follows that $(X(T_n),X(T_m))$ converges in distribution to a pair
$(U,V)$ of independent random variables with law $\pi$. By continuity
of $g$ and payoff consistency,
\begin{equation*}
    Z_n:=\widehat P_m-\widehat P_n
    \xrightarrow{d} Z:=g(V)-g(U).
\end{equation*}
Let $Z_n'$ and $Z'$ be independent copies of $Z_n$ and $Z$, respectively.
Then $(Z_n,Z_n')\xrightarrow{d}(Z,Z')$. Applying the Portmanteau theorem
to the non-negative continuous function $(x,y)\mapsto |x-y|^2/2$ gives
\begin{equation*}
    \liminf_{n\to\infty}\operatorname{Var}(Z_n)
    =\liminf_{n\to\infty}\frac12\mathbb{E}|Z_n-Z_n'|^2
    \geq\frac12\mathbb{E}|Z-Z'|^2
    =2\operatorname{Var}_\pi(g)>0.
\end{equation*}
This contradicts the uniform estimate above.
\end{rmk}
 \begin{proof}[The proof of Lemma \ref{lem:variance}] 
By the assumed time-homogeneity of the numerical transition rule, with its grid
started at the initial time and driven by stationary Brownian increments, its
transition law depends only on elapsed time. Thus,

\begin{equation}
X^{0,T_{k-1}}_{h_{k-1}}(X_0)\stackrel{d}{=}X^{T_k-T_{k-1},\,T_k}_{h_{k-1}}(X_0),
\end{equation}
and therefore
\begin{equation}
\mathbb{E}\big[\hat P_k-\hat P_{k-1}^{k-1,k}\big]
=
\mathbb{E}\big[\hat P_k-\hat P_{k-1}\big].
\end{equation}
Write $L_g=\operatorname{Lip}(g)$. We also have
      \begin{align*}
      &\text{Var}(\hat P_k-\hat P_{k-1}^{k-1,k})\leq  \mathbb{E}[|\hat P_k-\hat P_{k-1}^{k-1,k}|^2]\\
      &\quad =\mathbb{E}\big[\big|g\big(X^{0,T_k}_{h_{k}}(X_0,\omega)\big)-g\big(X^{T_k-T_{k-1},T_k}_{h_{k-1}}(X_0,\omega)\big)\big|^2\big]\\
      &\quad \leq L_g^2 \mathbb{E}\big[\big|X^{0,T_k}_{h_{k}}(X_0,\omega)-X^{T_k-T_{k-1},T_k}_{h_{k-1}}(X_0,\omega)\big|^2\big]\\
      &\quad \leq 3 L_g^2\Big( \mathbb{E}\big[\big|X^{0,T_k}_{h_{k}}(X_0,\omega)-X^{0,T_k}(X_0,\omega)\big|^2\big]\\
      &\qquad\qquad+  \mathbb{E}\big[\big|X^{T_k-T_{k-1},T_k}_{h_{k-1}}(X_0,\omega)-X^{T_k-T_{k-1},T_k}(X_0,\omega)\big|^2\big]\\
      &\qquad\qquad+ \mathbb{E}\big[\big|X^{0,T_k}(X_0,\omega)-X^{T_k-T_{k-1},T_k}(X_0,\omega)\big|^2\big]\Big)\\
      &\quad \leq C\big(h_k^{2\nu}+\mathbb{E}\big[\big|X^{T_k-T_{k-1},T_k}\big(X^{0,T_k-T_{k-1}}(X_0,\omega),\omega\big)-X^{T_k-T_{k-1},T_k}(X_0,\omega)\big|^2\big]\big)\\
      &\quad\leq C \big(h_k^{2\nu}+\mathbb{E}[|X^{0,T_k-T_{k-1}}(X_0)-X_0|^2]e^{-2LT_{k-1}}\big)\\
      &\quad \leq C h_k^{2\nu\wedge \tau},
   \end{align*}

where Proposition \ref{prop:exponential} and $e^{-2LT_{k-1}}
=h_0^\tau 2^{-(k-1)\tau}
=h_{k-1}^\tau
=2^\tau h_k^\tau $give the last bound, together with the uniform exact-solution second moment in \eqref{eqn:exact_uniform_moment}. Upward common-grid rounding can only reduce the contraction
factor.

    \end{proof}

{\begin{proof}[The proof of Theorem \ref{thm:complexity1}]
We use the bias--variance argument of \cite[Theorem~3.1]{giles2008}, with
$Q=\pi(g)$. The chosen $K\geq 0$ satisfies
\begin{equation}
c_1 h_K^\rho \leq \epsilon/\sqrt{2};
\qquad
c_1 h_K^\rho > 2^{-\rho}\epsilon/\sqrt{2}
\quad \text{if } K\geq 1.
\end{equation}
Thus $|Q-\mathbb{E}[\bar{Z}]|^2 \leq \epsilon^2/2.$
Including the case $K=0$,
\begin{equation}
h_K^{-1}
\leq
h_0^{-1}
+
2\left(\sqrt{2}c_1/\epsilon\right)^{1/\rho}.
\label{eqn:h_k}
\end{equation}
Since the grids are geometric and $\rho\geq 1/2$,
\begin{equation}
\sum_{k=0}^{K} h_k^{-1}
<
2h_K^{-1}
\leq
C\epsilon^{-2}.
\label{eqn:sum_h_k}
\end{equation}
There is a positive constant $C_5$, independent of $\epsilon$, such that
\begin{equation}
K+1 \leq C_5 |\log \epsilon|.
\label{eqn:c5}
\end{equation}
For example, take $C_5
=
2+
\frac{1+\left|\log\!\left(\sqrt{2}c_1 h_0^\rho\right)\right|}
{\rho\log 2}.$
The time schedule obeys
\[
T_k \leq C_T(k+1),
\qquad
C_T
=
\frac{\tau}{2L}
\max\{\log 2,|\log h_0|\}.
\]
For rounded horizons, replace $C_T$ by $C_T+h_0$.

Write $a=\frac{\beta-1}{2},$
and $S_K=\sum_{k=0}^{K} h_k^a.$
The sample counts in the theorem have the form
\[
N_k
=
\left\lceil
2\epsilon^{-2}c_2\bar{S}_K h_k^{(\beta+1)/2}
\right\rceil,
\]
where $\bar{S}_K$ is an upper bound for $S_K$. Therefore
\[
\operatorname{Var}(\bar{Z})
\leq
\sum_{k=0}^{K}\frac{c_2 h_k^\beta}{N_k}
\leq
\frac{\epsilon^2}{2\bar{S}_K}S_K
\leq
\frac{\epsilon^2}{2}.
\]
Combining this with the squared-bias bound proves the stated MSE guarantee.

The ceiling in $N_k$ gives the following single cost bound:
\begin{align*}
C
&\leq
c_3 \sum_{k=0}^{K} N_k h_k^{-1} T_k
\\
&\leq
c_3 C_T (K+1)
\left(
2\epsilon^{-2} c_2 \bar{S}_K S_K
+
\sum_{k=0}^{K} h_k^{-1}
\right).
\end{align*}

We now evaluate $S_K$ in the three regimes. These are finite geometric-series
estimates; constants may depend on $h_0,\rho,\beta,\tau,L$, but not on
$\epsilon$ or $K$.

\textbf{Case 1: $\beta=1$.}
Here $a=0$, so $S_K=K+1$ and $\bar{S}_K=K+1$. By \eqref{eqn:sum_h_k}--\eqref{eqn:c5},
\[
C
\leq
C(K+1)
\left(
\epsilon^{-2}(K+1)^2+\epsilon^{-2}
\right)
\leq
C\epsilon^{-2}|\log\epsilon|^3.
\]

\textbf{Case 2: $\beta>1$.}
Here $a>0$, and
\begin{equation}
S_K
=
h_0^a\sum_{k=0}^{K}2^{-ak}
\leq
\frac{h_0^a}{1-2^{-a}}
\leq
\frac{1}{1-2^{-a}},
\end{equation}
because $h_0<1$. The theorem uses $\bar{S}_K=(1-2^{-a})^{-1}.$
Thus, by \eqref{eqn:sum_h_k}--\eqref{eqn:c5},
\begin{equation*}
\mathcal{C}
\leq C(K+1)(\epsilon^{-2}+\epsilon^{-2})
\leq C\epsilon^{-2}|\log\epsilon|,
\end{equation*}
which proves the asserted complexity bound for $\beta>1$.

\textbf{Case 3: $0<\beta<1$.}
Set $d_\beta=\frac{1-\beta}{2}>0.$
Reversing the geometric sum gives
\[
S_K
=
h_K^{-d_\beta}
\sum_{j=0}^{K}2^{-d_\beta j}
\leq
\frac{h_K^{-d_\beta}}
{1-2^{-d_\beta}}.
\]
Hence $
\bar{S}_K
=
h_K^{(\beta-1)/2}
\left(1-2^{(\beta-1)/2}\right)^{-1}$
is the bound used in the theorem. 

For the cost in Case 3,
\begin{align*}
C
&\leq
C(K+1)
\left(
\epsilon^{-2} h_K^{\beta-1}
+
\sum_{k=0}^{K} h_k^{-1}
\right)
\nonumber\\
&\leq
C|\log \epsilon|
\left(
\epsilon^{-2-(1-\beta)/\rho}
+
\epsilon^{-2}
\right)
\nonumber\\
&\leq
C\epsilon^{-2-(1-\beta)/\rho}
|\log \epsilon|.
\end{align*}
Here \eqref{eqn:h_k} bounds $h_K^{-(1-\beta)}$, and
\eqref{eqn:sum_h_k}--\eqref{eqn:c5} handle the remaining factors. This proves the third
stated complexity bound, including its logarithmic factor, and completes the
proof of Theorem \ref{thm:complexity1}.
\end{proof}

}

\begin{proof}[The proof of Lemma~\ref{lem:inv_exist}]
By Assumption~\ref{ass:strong_monotone} and Young's inequality,
\begin{equation*}
 \langle x,b(x)\rangle
 =
 \langle x,b(x)-b(0)\rangle+\langle x,b(0)\rangle
 \leq
 -L|x|^2+|b(0)||x|
 \leq
 -\frac{L}{2}|x|^2+\frac{|b(0)|^2}{2L}.
\end{equation*}
Set
\begin{equation*}
 V(x):=\bigl(1+|x|^2\bigr)^{p_0/2}.
\end{equation*}
Then there exists a constant $C_{p_0}>0$ such that
\begin{equation*}
 |\nabla V(x)|
 \leq
 C_{p_0}\bigl(1+|x|^2\bigr)^{(p_0-1)/2},
\end{equation*}
and
\begin{equation*}
 \|D^2V(x)\|
 \leq
 C_{p_0}\bigl(1+|x|^2\bigr)^{p_0/2-1}.
\end{equation*}

Since the diffusion coefficient in \eqref{eqn:SDEspecial} is
$\sigma I_d$, its generator is
\begin{equation*}
 \mathcal{A}\phi(x)
 =\langle b(x),\nabla\phi(x)\rangle
  +\frac{\sigma^2}{2}\operatorname{Tr}\bigl[D^2\phi(x)\bigr].
\end{equation*}
The constants below may depend on $p_0,d,L,\sigma$ and $b(0)$,
but not on $t$ or the localization index. Using the estimates above, we obtain
\begin{equation*}
 \langle \nabla V(x),b(x)\rangle
 =
 p_0\bigl(1+|x|^2\bigr)^{p_0/2-1}\langle x,b(x)\rangle.
\end{equation*}
Hence
\begin{equation*}
 \langle \nabla V(x),b(x)\rangle
 \leq
 -\frac{p_0L}{2}
 |x|^2\bigl(1+|x|^2\bigr)^{p_0/2-1}
 +C\bigl(1+|x|^2\bigr)^{p_0/2-1}.
\end{equation*}
Since
\begin{equation*}
 |x|^2\bigl(1+|x|^2\bigr)^{p_0/2-1}
 =
 \bigl(1+|x|^2\bigr)^{p_0/2}
 -\bigl(1+|x|^2\bigr)^{p_0/2-1},
\end{equation*}

we have
\begin{equation*}
 \langle\nabla V(x),b(x)\rangle
 \leq
 -\frac{p_0L}{2}V(x)
 +C_{p_0}\bigl(1+|x|^2\bigr)^{p_0/2-1}.
\end{equation*}
For every $\delta>0$, there exists $C_{p_0,\delta}>0$ such that
\begin{equation*}
 \bigl(1+|x|^2\bigr)^{p_0/2-1}
 \leq
 \delta V(x)+C_{p_0,\delta}.
\end{equation*}
This holds also for $p_0=2$, when the left-hand side equals one.
Choosing $\delta$ sufficiently small and absorbing the lower-order term
yields constants $c_{p_0},C_{p_0}>0$ such that
\begin{equation*}
 \langle \nabla V(x),b(x)\rangle
 \leq
 -c_{p_0}V(x)+C_{p_0}.
\end{equation*}
Moreover,

\begin{equation*}
 \frac{\sigma^2}{2}\operatorname{Tr}\bigl[D^2V(x)\bigr]
 \leq
 C_{p_0}\bigl(1+|x|^2\bigr)^{p_0/2-1}
 \leq
 \frac{c_{p_0}}{2}V(x)+C_{p_0},
\end{equation*}

where the constant $C_{p_0}$ may change from line to line. Combining these
estimates, we obtain

\begin{equation*}
 \mathcal{A}V(x)
 \leq
 -\lambda_{p_0}V(x)+C_{p_0},
 \qquad \lambda_{p_0}:=\frac{c_{p_0}}{2}>0.
\end{equation*}

To justify taking expectations without assuming higher moments,
let
\begin{equation*}
 \tau_n:=\inf\{t\geq0:|X(t)|\geq n\},\qquad n\in\mathbb{N},
\end{equation*}
with $\inf\emptyset=+\infty$.
Applying It\^o's formula to
$e^{\lambda_{p_0}(t\wedge\tau_n)}V(X(t\wedge\tau_n))$
and taking expectations gives
\begin{align*}
 &\mathbb{E}\!\left[
   e^{\lambda_{p_0}(t\wedge\tau_n)}V(X(t\wedge\tau_n))
  \right] \\
 &\quad=
   \mathbb{E}[V(X_0)]
   +\mathbb{E}\int_0^{t\wedge\tau_n}
     e^{\lambda_{p_0}s}
     \bigl(\lambda_{p_0}V+\mathcal{A}V\bigr)(X(s))\,\mathrm{d}s \\
 &\quad\leq
   \mathbb{E}[V(X_0)]
   +C_{p_0}\mathbb{E}\int_0^{t\wedge\tau_n}
      e^{\lambda_{p_0}s}\,\mathrm{d}s \\
 &\quad\leq
   \mathbb{E}[V(X_0)]
   +\frac{C_{p_0}}{\lambda_{p_0}}
      \bigl(e^{\lambda_{p_0}t}-1\bigr).
\end{align*}
The stopped stochastic integral is square-integrable and has zero
expectation: before $\tau_n$, its integrand is bounded for each fixed
$n$ and $t$.
The solution is non-explosive under the stated assumptions, as recalled
in the set-up, so $\tau_n\uparrow\infty$ almost surely.
Fatou's lemma, followed by division by $e^{\lambda_{p_0}t}$, therefore yields

\begin{equation*}
 \mathbb{E}[V(X(t))]
 \leq
 e^{-\lambda_{p_0}t}\mathbb{E}[V(X_0)]
 +\frac{C_{p_0}}{\lambda_{p_0}}
  \bigl(1-e^{-\lambda_{p_0}t}\bigr).
\end{equation*}
Consequently,
\begin{equation*}
 \sup_{t\geq0}\mathbb{E}[V(X(t))]<\infty.
\end{equation*}
Since
\begin{equation*}
 |x|^{p_0}\leq V(x)\leq C(1+|x|^{p_0}),
\end{equation*}
we conclude that
\begin{equation*}
 \sup_{t\geq0}\mathbb{E}\bigl[|X(t)|^{p_0}\bigr]<\infty.
\end{equation*}

Next let us show that $\pi$ has finite $p_0$-th moment. Let
$\mu_t=\mathcal{L}(X(t))$. Since $\mu_t$ converges weakly to $\pi$, for every
$R>0$,
\begin{equation*}
 \int_{\mathbb{R}^d}
 \bigl(|x|^{p_0}\wedge R\bigr)\,\pi(\mathrm{d}x)
 =
 \lim_{t\to\infty}
 \mathbb{E}\bigl[|X(t)|^{p_0}\wedge R\bigr].
\end{equation*}
Thus,
\begin{equation*}
 \int_{\mathbb{R}^d}
 \bigl(|x|^{p_0}\wedge R\bigr)\,\pi(\mathrm{d}x)
 \leq
 \sup_{t\geq0}\mathbb{E}\bigl[|X(t)|^{p_0}\bigr].
\end{equation*}
Letting $R\to\infty$ and applying the monotone convergence theorem gives
\begin{equation*}
 \int_{\mathbb{R}^d}|x|^{p_0}\,\pi(\mathrm{d}x)
 \leq
 \sup_{t\geq0}\mathbb{E}\bigl[|X(t)|^{p_0}\bigr]
 <\infty.
\end{equation*}

It remains to show that $\pi(g)$ is well-defined when $p_0\geq r+1$.
Taking $y=0$ in the growth condition on $g$ in \eqref{eqn:gpolynomial},
we obtain: with a possibly enlarged constant $C>0$ (also
covering $r=0$),
\begin{equation*}
 |g(x)-g(0)|
 \leq C\bigl(1+|x|^r\bigr)|x|.
\end{equation*}

Hence there exists a constant $C>0$ such that
\begin{equation*}
 |g(x)|
 \leq |g(0)|+C|x|+C|x|^{r+1}
 \leq C\bigl(1+|x|^{r+1}\bigr).
\end{equation*}

Therefore,
\begin{align*}
 \int_{\mathbb{R}^d}|g(x)|\,\pi(\mathrm{d}x)
 &\leq
 C\int_{\mathbb{R}^d}\bigl(1+|x|^{r+1}\bigr)\,\pi(\mathrm{d}x) \\
 &=
 C\left(1+\int_{\mathbb{R}^d}|x|^{r+1}\,\pi(\mathrm{d}x)\right).
\end{align*}
Since $r+1\leq p_0$,
\begin{equation*}
 \int_{\mathbb{R}^d}|x|^{r+1}\,\pi(\mathrm{d}x)
 \leq
 1+\int_{\mathbb{R}^d}|x|^{p_0}\,\pi(\mathrm{d}x)
 <\infty.
\end{equation*}
This completes the proof.
\end{proof}

{

\begin{proof}[The proof of Lemma \ref{lem:gpoly_variance}]
For notational simplicity, set
\begin{equation*}
 U_k := X^{0,T_k}_{h_k}(X_0),
 \qquad
 V_k := X^{T_k-T_{k-1},T_k}_{h_{k-1}}(X_0).
\end{equation*}
Then
\begin{equation*}
 \widehat P_k=g(U_k),
 \qquad
 \widehat P^{k-1,k}_{k-1}=g(V_k).
\end{equation*}
Since $\operatorname{Var}(Y)\leq \mathbb{E}[|Y|^2]$, it is enough to estimate $ \mathbb{E}\bigl[
 |g(U_k)-g(V_k)|^2
 \bigr]$. Using the polynomial-growth local Lipschitz condition on $g$, we obtain
\begin{align*}
 \mathbb{E}\bigl[
 |g(U_k)-g(V_k)|^2
 \bigr]
 &\leq
 C_g^2
 \mathbb{E}\bigl[
 \bigl(1+|U_k|^r+|V_k|^r\bigr)^2
 |U_k-V_k|^2
 \bigr]\\
  &\leq
 C
 \Bigl(
 \mathbb{E}
 \bigl[
 \bigl(1+|U_k|^r+|V_k|^r\bigr)^{2s}
 \bigr]
 \Bigr)^{1/s}  
 \Bigl(
 \mathbb{E}
 \bigl[
 |U_k-V_k|^{2s'}
 \bigr]
 \Bigr)^{1/s'},
\end{align*}
where we apply Hölder's inequality with conjugate exponents $s$ and $s'$ to get the last line. 
By the temporal-uniform moment bounds and the condition $m\geq 2rs$, the first
factor is bounded uniformly in $k$. Hence
\begin{equation*}
 \mathbb{E}\bigl[
 |g(U_k)-g(V_k)|^2
 \bigr]
 \leq
 C
 \Bigl(
 \mathbb{E}
 \bigl[
 |U_k-V_k|^{2s'}
 \bigr]
 \Bigr)^{1/s'} .
\end{equation*}
Introduce the exact comparison processes
\begin{equation*}
 X_k:=X^{0,T_k}(X_0),\qquad
 Y_k:=X^{T_k-T_{k-1},T_k}(X_0).
\end{equation*}
The initial discrepancy on the shared interval satisfies
\begin{equation*}
 \sup_{k\geq1}\mathbb E
 \bigl|X^{0,T_k-T_{k-1}}(X_0)-X_0\bigr|^{2s'}<\infty,
\end{equation*}
by $2s'\leq p_0$ and Lemma~\ref{lem:inv_exist}.
Writing $U_k-V_k=(U_k-X_k)+(X_k-Y_k)+(Y_k-V_k)$,
the strong-error and synchronous contraction estimates imply

\[
\mathbb{E}|U_k - V_k|^{2s'}
\leq
C\left(
h_k^{\nu_{s'}}
+
e^{-2s'LT_{k-1}}
\right)
\leq
C h_k^{\nu_{s'} \wedge s'\tau}.
\]

Therefore
$\mathbb{E}|g(U_k)-g(V_k)|^2
\leq
C h_k^{(\nu_{s'} \wedge s'\tau)/s'},$
which is \eqref{eqn:beta}. The expectation identity follows from time-homogeneity of the numerical
transition rule and stationarity of Brownian increments, exactly as in
Lemma~\ref{lem:variance}. The same variance bound holds for the common-grid
rounded horizons, since $e^{-2s'LT_{k-1}}\leq h_{k-1}^{s'\tau}$.

\end{proof}

\begin{proof}[Proof of Corollary \ref{cor:gpoly_mlmc}]
By unbiasedness of the level corrections and independence across levels,
\[
\mathbb{E}\left[\left|\bar{Z}-\pi(g)\right|^2\right]
=
\left|\mathbb{E}[\widehat{P}_K-\pi(g)]\right|^2
+
\sum_{k=0}^{K}\operatorname{Var}(\bar{Z}_k).
\]

Choose
\[
K
=
\max\left\{
0,\,
\left\lceil
\frac{
\log\!\left(\sqrt{2}c_1 h_0^{\rho_g}/\epsilon\right)
}{
\rho_g \log 2
}
\right\rceil
\right\}.
\]

Then the squared bias is at most $\epsilon^2/2$.
Applying the allocation argument of Theorem~\ref{thm:complexity1} with
$\rho=\rho_g\geq 1/2$ and $\beta=\beta_g$ bounds the total variance by
$\epsilon^2/2$.
Since the cost is bounded by
$c_3\sum_k N_k h_k^{-1}T_k$
and $T_k=O(k+1)$, the three complexity estimates follow from that theorem.
\end{proof}

}

\end{document}